\documentclass[11pt,a4paper,reqno]{amsart}
\usepackage[margin=2cm]{geometry}
\usepackage{amsmath,amsthm}
\usepackage{fontspec,unicode-math}
\DeclareMathAlphabet{\amsbb}{U}{msb}{m}{n}
\AtBeginDocument{\let\mathbb\amsbb}
\usepackage{microtype,enumitem,booktabs,array,etoolbox,fancyhdr,graphicx}
\usepackage{tikz-cd,needspace}
\tikzcdset{arrow style=tikz}
\usepackage[unicode,hidelinks]{hyperref}
\setlist[enumerate]{itemsep=3pt,font=\upshape}
\newtheorem*{namedthm}{\namedthmname}
\newcounter{namedthm}
\makeatletter
\newenvironment{named}[1]
 {\def\namedthmname{#1}\refstepcounter{namedthm}%
  \namedthm\def\@currentlabel{#1}}
 {\endnamedthm}
\makeatother
\theoremstyle{plain}
\newtheorem{theorem}{Theorem}[section]
\newtheorem{lemma}[theorem]{Lemma}
\newtheorem{proposition}[theorem]{Proposition}
\newtheorem{corollary}[theorem]{Corollary}
\theoremstyle{definition}
\newtheorem{remark}[theorem]{Remark}
\newtheorem{example}[theorem]{Example}
\numberwithin{equation}{section}
\newcommand{\A}{\mathbb A}
\newcommand{\C}{\mathbb C}
\newcommand{\Z}{\mathbb Z}
\newcommand{\Gm}{\mathbb G_m}
\newcommand{\Nis}{\mathrm{Nis}}
\newcommand{\Sm}{\mathrm{Sm}}
\newcommand{\HI}{\mathrm{HI}}
\DeclareMathOperator{\B}{B}
\DeclareMathOperator{\iu}{i}
\DeclareMathOperator{\Hom}{Hom}
\DeclareMathOperator{\im}{im}
\DeclareMathOperator{\id}{id}

\DeclareMathOperator{\Map}{Map}
\DeclareMathOperator{\fib}{fib}
\newcommand{\kk}{\mathbf K}
\newcommand{\hh}{\mathbf H}
\newcommand{\PP}{\mathbb P}
\newcommand{\Loc}{L_{\A^1}}
\newcommand{\SL}{\mathrm{SL}}
\newcommand{\rh}{\mathbf R\underline{\Hom}}
\title[UNSTABLE HOMOTOPY SHEAVES OF MOTIVIC SPHERES]{Unstable homotopy sheaves of motivic spheres of simplicial dimension one}
\author{Peng Du}
\address{School of Mathematical Sciences, Zhejiang Normal University,
Jinhua 321004, Zhejiang, China}
\email{pengdudp@gmail.com}
\date{}
\hypersetup{pdftitle={Unstable homotopy sheaves of motivic spheres of simplicial dimension one},pdfauthor={Peng Du}}
\newcommand{\hpi}{\symbfit{\pi}}
\begin{document}
\begin{abstract}
	Over a perfect field of characteristic different from $2$, we give an integral presentation of the $\A^1$-fundamental group sheaf of $S^{r+1,r}$ for $r\geqslant3$. Answering Morel's question, we show that this sheaf is nonabelian, of nilpotence class $2$ for even $r$ and $3$ for odd $r$. In odd weight the triple commutator identifies the third lower central subgroup with $\kk_{3r}^{\mathrm M}/3$. In characteristic $3$ we detect this subgroup by proving that cup cubes vanish below the Chow diagonal.
	
	For odd $r\geqslant3$ outside characteristic $3$, a quadratic map detects a nontrivial action of the fundamental group on the second homotopy sheaf and a direct summand $\kk_{2r+2}^{\mathrm M}/3$ killed by stabilisation. For $\SL_2$ we use quaternion norms and the slice filtration to identify the kernel of the map from the second $\A^1$-homotopy sheaf to symplectic $K$-theory with $\kk_4^{\mathrm{MW}}/6h\kk_4^{\mathrm{MW}}$, where $h$ is the hyperbolic plane.
\end{abstract}
\maketitle
\makeatletter
\renewcommand{\tocsection}[3]{%
  \indentlabel{\@ifnotempty{#2}{\makebox[2.15em][l]{\ignorespaces#1 #2.}}}#3}
\patchcmd{\@tocline}{\hfil}{\leaders\hbox{\,.\,}\hfil}{}{}
\makeatother
{\large\setcounter{tocdepth}{1}\tableofcontents}
\setlength{\abovedisplayskip}{3.6pt plus 3pt}
\setlength{\belowdisplayskip}{3.6pt plus 3pt}
\section{Introduction}

How far is the fundamental group of a motivic sphere from being abelian? Can it act nontrivially on the second homotopy sheaf? In this sequel to \cite{Du} we study single simplicial suspensions. Throughout, $k$ is a perfect field of characteristic different from $2$. For $r\geqslant1$ write
\[
 T_r=(\Gm,1)^{\wedge r},\qquad Y_r=\Loc\Sigma_sT_r=S^{r+1,r}.
\]
Here $\wedge$ denotes the smash product, $\Sigma_s$ simplicial suspension and $\Loc$ $\A^1$-localisation. Let $\mathbf S_k$ denote the category of strongly $\A^1$-invariant Nisnevich group sheaves on smooth $k$-schemes. Set
\[
 P_r=\hpi_1^{\A^1}(Y_r),\qquad A_r=\hpi_2^{\A^1}(Y_r).
\]
Morel proved that $P_r$ is free on $T_r$ in $\mathbf S_k$. For $Y_1\simeq\PP^1$ he exhibited $P_1$ as a nonabelian central extension, and for $Y_2\simeq\SL_2$ he identified $P_2$ with the Milnor--Witt sheaf $\kk_2^{\operatorname{MW}}$ \cite[Theorem~6.40, Remark~6.41 and Theorem~7.29]{Morel}. For $r>2$ he asked whether $P_r$ is abelian and how to compute it \cite[Remarks~3.38 and~6.42]{Morel}. Theorems~\hyperref[main:groups]{A} and~\hyperref[main:pres]{B} answer both questions. Already for $S^{4,3}$ the group $P_3$ has class $3$ and, outside characteristic $3$, acts nontrivially on $A_3$.

Morel also asked whether the first Hurewicz map is surjective with kernel the commutator subgroup \cite[Remark~6.36]{Morel}. For pointed $\A^1$-connected spaces over perfect fields it is surjective \cite[Theorem~3.5]{Du}, \cite[Corollary~2.4]{Wittich}. Its kernel is the internal commutator in $\mathbf S_k$, which can strictly contain the ordinary one \cite[Corollary~4.6 and Main Theorem~B]{Du}. The two agree for $\PP^1$ \cite[Proposition~4.1]{CH} and, by Corollary~\ref{cor:stalks}, for every $Y_r$.

In Nisnevich sheaves of groups put $\gamma_1G=G$ and $\gamma_{j+1}G=[\gamma_jG,G]$, sheafifying the subgroup generated by $[x,y]=xyx^{-1}y^{-1}$. Class $c$ means $\gamma_cG\ne1$ and $\gamma_{c+1}G=1$. Write $\mathbf{k}_j(\ell)=\kk_j^{\operatorname{M}}/\ell$ for Milnor $K$-theory modulo a prime $\ell$, zero for $j<0$. Write $[a]$ for the Milnor--Witt symbol of a unit $a$ and $\langle a\rangle$ for the form $ax^2$.

\Needspace{8\baselineskip}\begin{named}{\textsc{Theorem A}}\label{main:groups}
For $r\geqslant3$ the group $P_r$ is nonabelian. Put $\rho=[-1]$ and $\varepsilon=-\langle-1\rangle$. The commutator induces
\[
 \frac{\kk_{2r}^{\mathrm{MW}}}{(1+\varepsilon^r)\kk_{2r}^{\mathrm{MW}}+\rho^{r-2}\kk_{r+2}^{\mathrm{MW}}}\ \xrightarrow{\ \sim\ }\ \gamma_2 P_r/\gamma_3 P_r .
\]
In even weight $P_r$ has class $2$ and its commutator subgroup has exponent $2$. In odd weight it has class $3$ and admits commutators of infinite order over function fields. The triple commutator then gives $\kk_{3r}^{\operatorname{M}}/3\simeq\gamma_3P_r$.
\end{named}

Write $K_i=\kk_i^{\mathrm{MW}}$ and $\bar x$ for the Milnor image of $x\in K_i$. Section~\ref{sec:nilpotence} bounds the class using even permutations and Jacobi. The universal commutator is the Whitehead square. The motivic Hopf invariant one theorem \cite[Theorem~6.4.5]{BCQ} detects it even in bidegree $(7,6)$, where complex realisation misses it. Section~\ref{sec:finite} detects the triple commutator in every characteristic under consideration.

\smallskip\noindent\textbf{From symbols to a group law.}
Section~\ref{sec:present} recovers $P_r$ from the relations in $P_2$. Let $N_r$ be the free nilpotent group sheaf of class at most $3$ on $T_r$ subject to the following relations. In a left-normed commutator of $j$ generators, $1\leqslant j\leqslant3$, impose the relations of $[a][b]\in\kk_2^{\operatorname{MW}}$ in each adjacent pair of the $jr$ entries, even across blocks. For $j=1$ the word is the generator itself. The functor $\mathscr S$ of Balwe, Hogadi and Sawant \cite{BHS15} identifies the endpoints at $0$ and $1$ of each $\A^1$-path and sheafifies. Its iterates have colimit $\mathscr S^\infty$. We write $F_{-m}$ for the $m$-fold \emph{contraction} of a group sheaf $F$, where $F_0=F$ and $F_{-1}(U)=\ker(F(U\times\Gm)\xrightarrow{\mathrm{ev}_1}F(U))$.

\Needspace{6\baselineskip}\begin{named}{\textsc{Theorem B}}\label{main:pres}
For $r\geqslant2$ the canonical maps $\mathscr S(N_r)\xrightarrow{\sim}\mathscr S^\infty(N_r)\xrightarrow{\sim}P_r$ are isomorphisms. The map $N_r\to P_r$ induces an isomorphism on every field $F/k$ and is an isomorphism of sheaves if $k$ is infinite. Unit symbols generate $P_r$ on every Nisnevich stalk. The ordinary lower central factors $C_j=\gamma_jP_r/\gamma_{j+1}P_r$ are strictly $\A^1$-invariant. The Hurewicz map induces $C_1=(P_r)_{\mathrm{ab}}\simeq\kk_r^{\operatorname{MW}}$. For $m>0$ the abelianisation of $(P_r)_{-m}$ commutes with one further contraction if and only if $(P_r)_{-m}$ is abelian.
\end{named}

By \cite[Theorem~2.5]{ABH}, $\mathscr S^\infty$ preserves finite products and gives the universal $\A^1$-invariant quotient. We prove that $\mathscr S^\infty(N_r)$ is strongly $\A^1$-invariant and identify it with $P_r$ by freeness (Theorem~\ref{thm:presentation}). The commutator calculation then shows that one application of $\mathscr S$ suffices (Theorem~\ref{thm:raw}). For $r\geqslant3$ Theorem~\ref{thm:central} recovers the group law from $C_1$ by one central extension in even weight and two in odd weight. Abelianisation has no section even in sheaves of sets. In odd weight multiplication by $6$ lifts setwise but no nonzero multiple lifts homomorphically (Theorem~\ref{thm:lifts}).

\smallskip\noindent\textbf{Contractions and field values.} Section~\ref{sec:contract} studies the groups $(P_r)_{-m}$. Their internal and ordinary commutators agree (Theorem~\ref{thm:symbol-H}), giving a criterion for maximal nilpotent quotients via \cite[Theorem~4.13]{Du} (Corollary~\ref{cor:nilquot}). For $m>0$ the comparison in \hyperref[main:pres]{Theorem~B} splits in sheaves of sets only if it is an isomorphism (Theorem~\ref{thm:comparison}). For $r\geqslant2$ degree identifies the unpointed homotopy automorphisms of $Y_r$ with the units of the Grothendieck--Witt ring $\mathrm{GW}(k)$ (Theorem~\ref{thm:degree}).

\smallskip\noindent\textbf{Which relations do commutators satisfy?}
The argument of \cite[Lemma~9.6]{Du} shows that the second $\A^1$-homology of the classifying space $\B K_r$ represents alternating pairings with strictly $\A^1$-invariant target. By the relative homology description in Remark~\ref{rem:relgroup}, the relations imposed by $P_r$ are the image of $\hh_2^{\A^1}(Y_r)$. Theorem~\ref{thm:descent} identifies this image exactly. The new relation comes from two symbols with $r-2$ common entries, since their two remaining entries range through one abelian image of $P_2$.

In Section~\ref{sec:finite} a quadratic refinement rules out further relations modulo $2$. The key point is that appending $r-2$ units to weight-two classes generates second homology modulo $2$ on fields (Proposition~\ref{prop:mod-two}). In odd weight a power operation detects the remaining integral classes. To identify the triple bracket in characteristic $3$ we use Bachmann and Hopkins \cite{BH} to prove vanishing of cup cubes below the Chow diagonal (Proposition~\ref{prop:below}). Theorem~\ref{thm:detect} computes every Witt layer. For $0<m<r-2$ the contraction is abelian exactly when $\{-1\}^m=0$ in Milnor theory, modulo $2$ for even $r$ and integrally for odd $r$. Higher contractions are abelian (Theorem~\ref{thm:sharp}).

\smallskip\noindent\textbf{An application to finite group theory.}
How many variables does it take to detect the full class of $P_r$? Over algebraically closed and real closed fields the least transcendence degree is $3r$ for odd $r\geqslant3$, and $2r$ and $r+3$, respectively, for even $r\geqslant4$ (Corollary~\ref{cor:threshold}). For function fields $F/k$, Section~\ref{sec:quotients} asks how small a finite quotient $H$ of $P_r(F)$ can be while retaining that class.

In even weight the minimum can depend on whether $k$ is formally real. For instance at $r=6$ it is $2^{421}$ over a real closed field and $2^{925}$ over an algebraically closed field. In odd weight imposing $x^3=1$ preserves $\gamma_3P_r$ (Theorem~\ref{thm:oddpowers}). For $S^{4,3}$ one surviving triple commutator of symbols involves nine units. Pairing the $\binom93=84$ triples with their complements forces $3^{84}$ to divide the order of each of the first two lower central factors. The coordinate flag valuation and an explicit group law on exterior powers realise the minimum $3^{84+84+1}=3^{169}$ over $k(t_1,\ldots,t_9)$ (Theorem~\ref{thm:minimum}). We classify the groups at equality. Of the $1039$ types, $559$ have central cubes and their share weighted by $1/|\operatorname{Aut}(H)|$ is $3^{-84}$ (Corollary~\ref{cor:multiplicity} and Proposition~\ref{prop:mass}).

\smallskip\noindent\textbf{The action on the second homotopy sheaf.}
Theorem~\ref{thm:second} describes $A_r$ by cycles on a graph of symbols. For odd $r\geqslant3$ outside characteristic $3$, Theorem~\ref{thm:two-families} splits off $\mathbf{k}_{r+2}(3)\oplus\mathbf{k}_{2r+2}(3)$ from $A_r$. The Hopf construction on $\SL_2$ represents $\nu$ \cite[p.~1069]{RSO2}, giving the first family via the commutator on $\SL_2$. The mixed term of a quadratic map on $S^1\times S^2$ detects the second. Compatible stable projections (Proposition~\ref{prop:moore-three}) give an equivariant quotient on which $g\in P_r$ acts by $(v,w)\mapsto(v,w+\bar g v)$, with $\bar g$ its Milnor class modulo $3$. For $Y_3$ a summand $\underline{\Z/3}$ of $\hpi_{10,8}^{\A^1}(Y_3)$ dies under stabilisation (Example~\ref{ex:three}).

\smallskip\noindent\textbf{Integral extensions in weight two.}
For $Y_2\simeq\SL_2$, Asok and Fasel \cite[Theorem~3.3 and Lemma~7.2]{AFsp} describe the kernel of the map from $A_2$ to symplectic $K$-theory and identify its Milnor quotient after three contractions. We determine the kernel before contraction, including in characteristic $3$. Let $h=1+\langle-1\rangle$ be the hyperbolic plane and $\mathbf{GW}_i^j$ the $i$-th Grothendieck--Witt sheaf for the $j$-shifted duality.

\Needspace{5\baselineskip}\begin{named}{\textsc{Theorem C}}\label{main:positive}
For every $m\geqslant0$ there is a natural exact sequence
\[
 0\longrightarrow \kk_{4-m}^{\mathrm{MW}}/6h\kk_{4-m}^{\mathrm{MW}}\longrightarrow
 \hpi_{2+m,m}^{\A^1}(Y_2)\longrightarrow
 \mathbf{GW}_{3-m}^{2-m}\longrightarrow0.
\]
The sequence is nonsplit in abelian sheaves for $m=0,1,2$. For $m=1,2$ its extension class has order $2$. For $m=0,1,2$ and any integer $d\geqslant1$, additive sections on fields of transcendence degree at most $d$ over $k$ can be chosen compatibly with all $k$-embeddings if and only if $\operatorname{cd}_2 k+d\leqslant 3-m$. For $m=3$ the quotient is $\underline{\Z/2}$ and the sequence splits. For $m\geqslant4$ the quotient vanishes.
\end{named}

Proposition~\ref{prop:positive} computes the image of $\varphi\colon\mathbf{GW}_4^2\to K_4$ after one contraction by residues on the conic $X^2+Y^2+Z^2=0$ over $\mathbb Q$. Before contraction the possible extra relations factor through the uniquely divisible integral motivic cohomology sheaf $\mathcal H^{0,2}$ by a slice calculation and the universal quaternion norm (Proposition~\ref{prop:conservative}). Hence they vanish in $K_4/6hK_4$. This gives $\im\varphi=6hK_4$ and Milnor quotient $\kk_4^{\operatorname{M}}/12$ for the kernel (Theorem~\ref{thm:zero-contraction}).

Section~\ref{sec:splittings} uses the identification of the commutator with the symplectic boundary up to a unit (Lemma~\ref{lem:sl-comm}) and the relation $\eta^2\eta_{\mathrm{top}}=12\nu$ between the motivic, simplicial and quaternionic Hopf elements to determine the two middle extensions (Theorems~\ref{thm:hopfsplit} and~\ref{thm:middle}). A section at $m=0$ would contract to a section at $m=1$.

Compatibility with embeddings is essential (Theorem~\ref{thm:equivariant}). Over $\mathbb F_5$ the sequences for $m=1,2$ split on each extension field, yet only the first splits naturally through transcendence degree $1$. Over $L(t)$ for $L$ finite, the second splits equivariantly for all $L$-automorphisms but never for all $L$-self-embeddings (Proposition~\ref{prop:finite-line}). The Hopf map identifies $A_2$ with $A_1$, so the same calculation applies to $\PP^1$ (Corollary~\ref{cor:hopflower}).

The companion paper \emph{Motivic Kan--Thurston maps, perfect groups and algebraic tori} \textup{(forthcoming)} uses the same lifting property for acyclic models. The proofs here are independent of that construction.
\section{Nilpotence and Whitehead products}\label{sec:nilpotence}
As in the introduction, let $k$ be a perfect field of characteristic different from $2$. We call objects of $\mathbf S_k$ \emph{strong groups} and strictly $\A^1$-invariant abelian sheaves \emph{strict sheaves}. Nisnevich cohomology is then $\A^1$-invariant in degrees $0,1$ and in all degrees, respectively. Ordinary epimorphisms are epimorphisms of Nisnevich sheaves. By a function field we mean a finitely generated extension of $k$. We do not require extensions $F/k$ to be perfect. We evaluate sheaves on $F$ by filtered colimits over smooth models of finitely generated subextensions.

We work with hypercomplete Nisnevich sheaves of spaces on the category $\Sm_k$ of smooth $k$-schemes. A space $E$ is \emph{local} if $E(U)\xrightarrow{\sim}E(U\times\A^1)$ for every $U\in\Sm_k$. Fibres ($\fib$), cofibres ($\operatorname{cofib}$), limits and geometric realisations are derived. Write $\B G$ for the Nisnevich classifying space and $\hpi_i^{\A^1}(X)=\hpi_i^{\Nis}(\Loc X)$ for the $i$-th Nisnevich homotopy sheaf after localisation. We reserve $\pi_i$ for ordinary homotopy groups. A local space is connected if $\hpi_0^{\A^1}(X)=*$. Maps inducing homomorphisms on fundamental groups are pointed.

A group sheaf $G$ is strong exactly when $\B G$ is local. The fundamental group of a pointed local space is strong, its higher homotopy sheaves are strict and strong abelian sheaves are strict. A fibre sequence over a connected local base has local total space if its fibre is local. In particular the Postnikov stages of a connected local space are local \cite[Theorems~1.6--1.7, Corollary~1.8 and Lemma~1.9]{Bach}. Strong groups are closed under finite limits and extensions. Ordinary images in $\mathbf S_k$ and quotients by strong normal subgroups are strong \cite[Theorems~3.3 and~4.5]{Du}. The category $\HI(k)$ of strict sheaves is abelian with exact inclusion into Nisnevich abelian sheaves \cite[Theorem~3.1.12 and Lemmas~3.1.14, 3.1.16]{AFH}.
Put $T_0=S^0$, $Y_0=\Loc\Sigma_s T_0$ and $P_0=\underline{\Z}$, where underlining a group denotes its constant sheaf. In the motivic homotopy category put $S^{a,b}=S_s^{a-b}\wedge T_b$ for $a\geqslant b\geqslant0$, with $S_s^j$ the simplicial $j$-sphere. We use $[-,-]_*$ for pointed motivic homotopy classes.

\Needspace{7\baselineskip}\begin{lemma}\label{lem:sphere}
For a pointed connected $\A^1$-local space $Z$ there are natural bijections
\[
 [Y_r,Z]_*\simeq(\hpi_1^{\A^1}(Z))_{-r}(k)\simeq\Hom(\hpi_1^{\A^1}(Y_r),\hpi_1^{\A^1}(Z)).
\]
The composite sends $[f]$ to $\hpi_1^{\A^1}(f)$. Contraction preserves ordinary epimorphisms of strong groups, which are surjective on $k$-sections.
\end{lemma}
\begin{proof}
By \cite[Corollary~4.10]{Du} for the split torus, $\pi_1(Z(\Gm^r))=\hpi_1^{\A^1}(Z)(\Gm^r)$ at the constant point, since Nisnevich covers of $k$ split. Passing to the smash takes successive fibres of evaluation at $1$, hence kernels on $\pi_1$ since each evaluation splits. Suspension adjunction gives the first bijection. Apply it also to $\B\hpi_1^{\A^1}(Z)$ and use Postnikov adjunction for the composite.

For $J\twoheadrightarrow P$, the torsor of lifts of a section in $P(U\times\Gm)$ is trivial Nisnevich locally on $U$ by the same corollary applied to $\B\ker(J\to P)$. Normalise lifts at $1$ and iterate, using that contractions are strong by the internal mapping argument below.
\end{proof}
Denote the adjunction unit by $s_r\colon T_r\to P_r$. For every strong group $G$ we have
\begin{equation}\label{eq:freedom}
 \Hom(P_r,G)\simeq\Hom_*(T_r,G)
\end{equation}
where on the right we take pointed maps of sheaves of sets. Indeed, apply Lemma~\ref{lem:sphere} to $\B G$. For $r\geqslant1$ and abelian strong targets the corresponding free object is $\kk_r^{\operatorname{MW}}$ with its symbol \cite[Theorem~3.37]{Morel}.
\subsection{Permutations of units}
For a pointed sheaf $S$ and a strong group $G$, the sheaf of pointed maps from $S$ to $G$ is strong. Indeed it is the fundamental group of the derived pointed mapping object $\rh_*(S,\B G)$ at the constant map. This space is local since localisation preserves finite products \cite[\S2, Lemma~2.15\textup{(1)}]{MV}, and \cite[Theorem~1.6]{Bach} applies without a connectivity hypothesis. For unpointed maps adjoin a disjoint base point to form $S_+$.

\begin{lemma}\label{lem:evenperm}
For $m\geqslant2$ a pointed map $w\colon T_m\to G$ into a strong group is invariant under even permutations.
\end{lemma}
\begin{proof}
Regard $w$ as a two-variable operation with values in the strong group of pointed maps from the smash of the other $m-2$ factors. By \eqref{eq:freedom} and $P_2=\kk_2^{\operatorname{MW}}$ with its symbol \cite[Theorem~6.40]{Morel}, this operation factors through the symbol by a group homomorphism. For two slots $i,j$ and a tuple $t$ of units we consequently have
\[
 w((ij)t)=w(t_{i\leftarrow-1})\,w(t_{i\leftarrow-t_i})^{-1}.
\]
Here $t_{i\leftarrow a}$ means replacement of the $i$-th entry by $a$. Indeed in the two displayed slots the identity reads
$[b][a]=-\langle-1\rangle[a][b]=[-1][b]-[-a][b]$
by the Milnor--Witt relations \cite[Lemma~3.7]{Morel}. It can be checked on fields by unramifiedness. The right hand side of the formula for $w$ is independent of the partner $j$. Thus two transpositions sharing an index have the same effect on $w$. Their products generate the alternating group.
\end{proof}

We use left-normed brackets unless otherwise indicated.

\begin{theorem}\label{thm:weightbound}
For $r\geqslant2$ the group $P_r$ has class at most $3$ and $\gamma_3P_r$ is killed by $3$. For even $r$ its class is at most $2$ and $\gamma_2P_r$ is killed by $2$. For odd $r\geqslant3$ some commutators have infinite order over a rational function field.
\end{theorem}
\begin{proof}
Let $H$ be generated by $s$ symbols over a smooth scheme. Each bracket word in $j$ symbols, before substitution, is a pointed operation on $T_{jr}$. It vanishes when two blocks coincide. Indeed permute them to sibling leaves of the bracket tree, adjusting parity by swapping equal entries, and apply Lemma~\ref{lem:evenperm}. Hence $\gamma_{s+1}H=1$. Here simple commutators of length $j$ in generators normally generate $\gamma_jH$, since killing them makes those of length $j-1$ central, giving the assertion by induction.

In the graded Lie ring with $\operatorname{gr}_jH=\gamma_jH/\gamma_{j+1}H$, cyclic permutation of three blocks fixes their bracket. Jacobi gives $3\operatorname{gr}_3 H=0$. Put $u=[a,b,c,d]$ for generator classes. Swapping the first pair and the last pair simultaneously fixes $u$, so $[a,b,d,c]=-u$. Thus
$[[a,b],[c,d]]=[a,b,c,d]-[a,b,d,c]=2u$.
Exchanging the two pairs is even, making $2u$ its own negative. As $3u=0$ also, $\gamma_4H=\gamma_5H$, hence $\gamma_4H=1$ by nilpotence. For even $r$ a block swap is even, so $2\operatorname{gr}_2H=0$ and $\operatorname{gr}_3H=0$.

Let $P_r\twoheadrightarrow D$ be an ordinary epimorphism with $D$ strong. If all length-$(n+1)$ symbol brackets vanish, the universal length-$n$ bracket $h$ on $U=\Gm^{nr}$ is central. Indeed the homomorphisms $D\rightrightarrows\underline{\Map}(U,D)$ given by $x$ and $hxh^{-1}$ agree on symbols, so coincide by \eqref{eq:freedom}. The centre itself is the equaliser of $D\rightrightarrows\underline{\Map}(D,D)$ sending $x$ to the constant $x$ and to $y\mapsto yxy^{-1}$, hence is strict. Since $D/Z(D)$ is strong, induction gives $\gamma_{n+1}D=1$, with $n=0$ by freeness. The top bracket is now multilinear into the centre, so its power identities extend one variable at a time by the same internal mapping argument.

Write $\{a_1,\ldots,a_j\}$ for the Milnor image of $[a_1]\cdots[a_j]$. For odd $r$ give $\kk_r^{\operatorname{M}}\times\kk_{2r}^{\operatorname{M}}$ the law
\begin{equation}\label{eq:milnorgroup}
 (x,z)(y,t)=(x+y,z+t+xy).
\end{equation}
Bilinearity gives associativity. This central extension is strong. The pair consisting of the Milnor symbol and zero defines a homomorphism from $P_r$ by \eqref{eq:freedom}. The commutator of two generic symbols maps in the second coordinate to $2\{t_1,\ldots,t_{2r}\}$ by graded commutativity. Iterated residues give $2$ up to sign.
\end{proof}

\subsection{The commutator as an attaching map}

\begin{lemma}\label{lem:attach}
For $a,b\geqslant1$ there is a motivic homotopy cofibre sequence
\[
 Y_{a+b}\xrightarrow{w}Y_a\vee Y_b\longrightarrow Y_a\times Y_b .
\]
Given maps $f\colon Y_a\to Z$, $g\colon Y_b\to Z$ to a connected $\A^1$-local space, the composite $Y_{a+b}\xrightarrow{w}Y_a\vee Y_b\xrightarrow{(f,g)}Z$ corresponds under Lemma~\ref{lem:sphere} to
\[
 (u,v)\longmapsto [(\hpi_1^{\A^1}(f))s_a(u),(\hpi_1^{\A^1}(g))s_b(v)] .
\]
In particular the two maps extend across the product exactly when this expression is trivial.
\end{lemma}
\begin{proof}
For pointed sets $S,T$ send $(u,v)$ to $[u,v]$ in the reduced free groups $F(S\wedge T)\to F(S\vee T)$. This is natural even for letters mapping to the base point. Via the generator loops $\Sigma_s S\simeq\B F(S)$, the cofibre attaches one square per commutator to the wedge of graphs, giving their product by the two projections.

Apply this construction sectionwise to $T_a,T_b$ and sheafify, using $T_a\wedge T_b\simeq T_{a+b}$. Localisation preserves colimits and finite products. Adjunction gives the displayed bracket. Lemma~\ref{lem:sphere} detects nullity and the cofibre property gives the extension criterion.
\end{proof}

For $a=b=r$ the fold $\nabla\colon Y_r\vee Y_r\to Y_r$ gives the \emph{Whitehead square} $[\mathrm{id}_{Y_r},\mathrm{id}_{Y_r}]=\nabla\circ w$. By Lemma~\ref{lem:attach} it corresponds to the \emph{universal commutator} $\kappa_r\colon T_{2r}\to P_r$, $(u,v)\mapsto[s_r(u),s_r(v)]$.\par\begin{theorem}\label{thm:noncomm}
For $r\geqslant3$ the group $P_r$ is nonabelian. The element $\kappa_r\in(P_r)_{-2r}(k)$ has infinite order for odd $r$ and order $2$ for even $r$. In even weight $P_r$ has class $2$.
\end{theorem}
\begin{proof}
If $\kappa_r=1$, Lemma~\ref{lem:attach} extends the fold across $Y_r\times Y_r$, giving a homotopy unital multiplication. On the line $(r+1,r)$ only $(1,0)$ and $(3,2)$ occur in the list of possible motivic $H$-spaces \cite[Theorem~6.4.5]{BCQ}. In particular $(7,6)$ is excluded although its complex realisation admits a multiplication. Theorem~\ref{thm:weightbound} now gives the even case. For odd $r$ its proof detects infinite order by evaluating $\kappa_r$ on the generic units.
\end{proof}

\begin{remark}\label{rem:equivalence}
By the Eckmann--Hilton argument, a homotopy unital multiplication makes $\hpi_1^{\A^1}$ abelian. Thus $P_r$ is abelian exactly when the Whitehead square vanishes, or equivalently when $Y_r$ admits such a multiplication. This includes $Y_0\simeq\B\underline{\Z}$ and $Y_2\simeq\SL_2$.
\end{remark}

\begin{theorem}\label{thm:triple}
For odd $r\geqslant3$ the group $P_r$ has class $3$. The universal triple commutator $(u,v,z)\mapsto[\kappa_r(u,v),s_r(z)]$ has order $3$ in $(P_r)_{-3r}(k)$.
\end{theorem}
\begin{proof}
Theorem~\ref{thm:weightbound} gives the upper bound. By Lemma~\ref{lem:odd-milnor} below the triple commutator of the three blocks of indeterminates corresponds to $\{t_1,\ldots,t_{3r}\}$ in Milnor theory modulo $3$. Its iterated residue is $\pm1$. The calculation of the third factor there uses only the upper bound and the symbol epimorphism of Proposition~\ref{prop:layers}.
\end{proof}

Over $\C$ let $\iota=\id_{S^{r+1}}$. The map representing the triple commutator realises, up to sign, to $[[\iota,\iota],\iota]\in\pi_{3r+1}(S^{r+1})$, the Whitehead product of the Whitehead square $[\iota,\iota]\in\pi_{2r+1}(S^{r+1})$ with $\iota$. For odd $r>1$ the iterated product has order $3$ even after $3$-completion \cite[Chapter~III, \S1, Facts~1.1]{Baues}, \cite[VI, Example~5.2]{BK}.

\section{Integral presentations and central factors}\label{sec:present}
\subsection{Relations in two entries}
We use the degree $-1$ generator $\eta$ of Milnor--Witt theory, so $\langle a\rangle=1+\eta[a]$ \cite[Chapter~3]{Morel}. For $m\geqslant2$ and smooth $U$, start with the free abelian group on tuples $(a_1,\ldots,a_m)\in\Gm(U)^m$. Set a generator equal to zero if any entry is $1$. For each adjacent pair fix the tuples of units $\mathbf u,\mathbf v$ before and after it and impose, for all $n_i\in\Z$,
\[\sum_i n_i[a_i][b_i]=0\ \text{in }K_2(U)\quad\Longrightarrow\quad\sum_i n_i(\mathbf u,a_i,b_i,\mathbf v)=0.\]
Let $D_m$ be the Nisnevich sheafification of this presheaf of quotients. Multiplication gives $D_m\to K_m$, $(a_1,\ldots,a_m)\mapsto[a_1]\cdots[a_m]$.

\begin{lemma}\label{lem:pairs}
For a Nisnevich stalk $R$ with infinite residue field, $D_m(R)\to K_m(R)$ is an isomorphism.
\end{lemma}
\begin{proof}
The regular local ring $R$ contains an infinite field, since for finite $k$ a lift of a transcendental residue embeds $k(t)$ in $R$. Thus \cite[Definition~5.1 and Theorem~6.3]{GSZ} identifies unramified groups with the graded Milnor--Witt presentation. Residue kernels commute with passage to the stalk by finite support, and each relation in $K_2(R)$ spreads to a pointed neighbourhood.

For a nonempty consecutive string $B$ of entries define the formal sum of one-letter symbols
\[
 \Delta(B)=\sum_{\varnothing\ne I\subseteq B}(-1)^{|B|-|I|}
                  \Big(\prod_{i\in I}a_i\Big).
\]
Here $I$ ranges over subsets of positions in $B$. By the twisted product relation $\Delta(B)$ represents $\eta^{|B|-1}\prod_{i\in B}[a_i]$. To read $\eta^q[a_1]\cdots[a_{m+q}]$ in $D_m(R)$, divide the word into $m$ nonempty consecutive blocks and expand their $\Delta$'s by multilinearity. Moving a cut preserves the two-slot product in $K_2(R)$, and such moves connect all divisions.

After moving $\eta$ to the left, check each relation in two consecutive blocks, keeping all others fixed. For a Steinberg pair take the blocks meeting it, adjoining a neighbour if needed. For $[ab]=[a]+[b]+\eta[a][b]$ replace $ab$ by $a,b$ within its block and include a neighbour. For $\eta^2[-1]+2\eta=0$ the shorter word has at least $m+1$ letters, so one can put two letters next to the insertion point in one block, insert $-1$ there and include a neighbour. In each case the two-slot expansions agree in $K_2(R)$. Pure symbols are fixed, giving the inverse.
\end{proof}

\subsection{Path quotients and the presentation}\label{sec:chain}
For a Nisnevich sheaf of sets $W$, recall the sheaf of $\A^1$-chain connected components \cite[Definition~2.9 and Remark~2.10]{BHS15}, \cite[Definition~2.4]{ABH}.
\[
 \mathscr S(W)=a_{\Nis}\operatorname{coeq}\bigl(
 \begin{tikzcd}[arrow style=tikz,cramped,column sep=3.1em] W(-\times\A^1)\ar[r,shift left=1.2,"0^*"]\ar[r,shift right=1.2,"1^*"']&W\end{tikzcd}\bigr).
\]
Here $a_{\Nis}$ denotes sheafification. For the quotient maps $q_W\colon W\to\mathscr S(W)$ put $\mathscr S^\infty(W)=\operatorname{colim}_{j\geqslant0}\mathscr S^j(W)$ with transition maps $q_{\mathscr S^j(W)}$. Both functors preserve finite products and hence act on group sheaves. Indeed paths in a product project to paths in each factor, and constant paths allow us to vary one coordinate at a time. Sheafification and filtered colimits preserve finite products. The map $W\to\mathscr S^\infty(W)$ is universal among maps to $\A^1$-invariant sheaves \cite[Theorem~2.5]{ABH}. We give a one-step criterion.

\begin{lemma}\label{lem:finite}
Unit symbols generate $K_m$ on every Nisnevich stalk for $m\geqslant1$, and $\mathscr S(D_m)\simeq K_m$ for $m\geqslant2$. More generally, if $E\twoheadrightarrow H$ is an epimorphism of sheaves of sets with $\A^1$-invariant target and is an isomorphism at all stalks with infinite residue field, then $\mathscr S(E)\simeq H$.
\end{lemma}
\begin{proof}
Write $W(F)$ for the Witt ring and $I(F)$ for its fundamental ideal of even-dimensional classes. For infinite residue fields use the graded presentation \cite[Theorem~6.3]{GSZ}, also in degree $1$, and eliminate $\eta$ by $\eta[a][b]=[ab]-[a]-[b]$. Now consider a henselian stalk $R$ with finite residue field $l$ and fraction field $F$. Both the Milnor and Witt projections on $F$ preserve unramified classes. This follows from the residue formulas on products of units and on such products with one uniformiser. By Gersten exactness for improved Milnor theory and the surjection from naive Milnor theory \cite[Proposition~4.2.8\textup{(}8\textup{)} and Theorem~4.3.2]{Kerz}, the Milnor component is a sum of unit symbols on $R$. Subtract their lifts. By the pullback square over $F$ \cite[Theorem~5.4]{GSZ} it suffices to kill the remaining Witt class in $I^{m+1}(F)$.

Gersten exactness for Witt groups \cite[Theorem~6.1]{BGPW} extends the class to $W(R)$ since $R$ is equicharacteristic regular local with $2$ invertible. Its rank is even and its signed discriminant is a square over $F$, hence over $R$ by normality. The reduction over $l$ is hyperbolic. Indeed ternary forms are isotropic since two translates of nonzero multiples of the set of squares meet. Split off hyperbolic planes and use the discriminant in rank $2$. A hyperbolic basis lifts by henselianity and smoothness of the isometry scheme.

Since $H$ is invariant, $E\to H$ factors through $\mathscr S(E)$. To prove injectivity, take $x_0,x_1\in E(U)$ with the same image and let $Z$ be the closure in $X=U\times\A^1$ of the points where their pullbacks differ on Nisnevich stalks. A positive-dimensional component would have infinite residue field at its generic point. There the pullbacks agree in a Nisnevich neighbourhood, which admits a section over a dense open of the component. Thus they agree on stalks throughout that open, contradicting density of the disagreement locus.

Partition the finite set $Z$ into the points $Z_0$ over $0$ and the remaining points $Z_1$. On $X\setminus Z_1$ use the pullback of $x_0$, and on $X\setminus Z_0$ that of $x_1$. They agree on $X\setminus Z$ and glue to a single path from $x_0$ to $x_1$. Local lifting to $E$ now gives injectivity, and surjectivity is immediate. Apply this to $D_m\to K_m$ by Lemma~\ref{lem:pairs}.
\end{proof}

Fix $r\geqslant2$. In the reduced free group on $T_r$ modulo $\gamma_4$, let $x(a_1,\ldots,a_r)$ denote the generator and $w_j$ the left-normed bracket of $j$ such blocks, with $w_1=x$. To define $N_r$, for $1\leqslant j\leqslant3$ and any adjacent pair, even across blocks, impose
\begin{equation}\label{eq:word}
 \prod_{i=1}^b w_j(\ldots,a_i,b_i,\ldots)^{e_i}=1
 \quad\text{if}\quad \sum_{i=1}^b e_i[a_i][b_i]=0\ \text{in }K_2(U).
\end{equation}
Fix all other entries, allow every ordering and sheafify. For $r=3$ the middle pair of $w_2$ gives
$[x(a,b,u),x(1-u,c,d)]=1$
when $a,b,u,1-u,c,d$ are units. This Steinberg relation crosses the boundary between generators.

\begin{theorem}\label{thm:presentation}
Every $\A^1$-invariant quotient of $N_r$ is strong. The symbol map induces $\mathscr S^\infty(N_r)\simeq P_r$. Each $C_j$ is a strict quotient of $K_{jr}$ and $C_1\simeq K_r$.
\end{theorem}
\begin{proof}
Let $G$ be an invariant quotient of $N_r$. Put $G_j=G/\gamma_{j+1}G$ and descend from $G_3=G$. If $G_j$ is invariant, so is its central subgroup $B_j=\gamma_jG/\gamma_{j+1}G$ \cite[Lemma~2.1]{Du}. The length-$j$ words generate $B_j$ on stalks, so \eqref{eq:word} gives $D_{jr}\twoheadrightarrow B_j$. By Lemma~\ref{lem:finite} this factors through $K_{jr}$. Thus $B_j$ is strict by \cite[Proposition~2.8]{ABH}, the abelian case of \cite[Theorem~4.5]{Du}. For a section of $G_{j-1}$ on $U\times\A^1$ trivial at $0$, the $B_j$-torsor of lifts is trivial at $0$, hence everywhere by strictness. A lift to $G_j$ comes from $U$, so the original section is trivial. Thus $G_{j-1}$ is invariant. Extension closure now makes $G$ strong.

Take $G=\mathscr S^\infty(N_r)$. Theorem~\ref{thm:weightbound} gives the class bound for $P_r$, and the proof of Lemma~\ref{lem:evenperm} gives \eqref{eq:word} in $P_r$ even for noncentral words. Thus the symbol map induces $G\to P_r$. Freeness gives $P_r\to G$ on symbols. The composites are identities by freeness for $P_r$ and local generation for $G$. The strict abelianisation has the free abelian symbol property, so equals $K_r$.
\end{proof}

\begin{corollary}\label{cor:stalks}
For every henselian local stalk $R$ the unit symbols generate $P_r(R)$ and the Hurewicz map induces $P_r(R)/[P_r(R),P_r(R)]\simeq K_r(R)$. In particular its kernel as a sheaf is $[P_r,P_r]$.
\end{corollary}
\begin{proof}
Theorem~\ref{thm:presentation} makes $\gamma_2P_r$ strong. Thus the ordinary commutator is already the internal one, hence the Hurewicz kernel by \cite[Corollary~4.6]{Du} and \cite[Theorem~6.35]{Morel}. Stalks preserve both quotients and images.
\end{proof}
\subsection{An explicit group law}\label{sec:extensions}
Our second construction uses $\A^1$-localisation only for abelian sheaves. Let $Q$ be a group sheaf locally generated by a pointed map $t\colon T_r\to Q$. Write $F(X)$ for the reduced free abelian sheaf on a pointed sheaf $X$, with generators $e_x$. Let $L_Q$ be the abelian sheaf on formal generators $[x\mid y]$ indexed by pairs of local sections of $Q$, subject to ${[1\mid y]}={[x\mid1]}=0$ and
\[
 [x\mid y]+[xy\mid z]=[x\mid yz]+[y\mid z].
\]
Thus $[x\mid y]$ is the class of the $2$-simplex $(x,y)$ in the normalised integral bar complex of $Q$ modulo boundaries of $3$-simplices. The boundary $\partial\colon L_Q\to F(Q)$ sends it to $e_x+e_y-e_{xy}$. Form the group
\[
 \begin{aligned}
 W_t&=\{(x,a,b)\in Q\times F(T_r)\times L_Q:t_*a=e_x+\partial b\},\\
 (x,a,b)(y,c,d)&=(xy,a+c,b+d+[x\mid y]).
 \end{aligned}
\]
The cocycle identity for $(x,y)\mapsto[x\mid y]$ gives associativity. Projection onto $Q$ is epic since $u\mapsto(t(u),e_u,0)$ lifts $t$. Its kernel $R_t$ is central. For an abelian sheaf $M$, write $M[0]$ for the complex with $M$ in degree $0$ and zero elsewhere. Using Nisnevich chains without transfers, with $[n]$ on complexes denoting homological shift, define the strict sheaf $D_t=H_0(L_{\A^1}(R_t[0]))$. Write $\eta_t\colon R_t\to D_t$ for the natural map and form the pushout with its induced marking
\[
 \Phi(Q,t)=(W_t\times D_t)/\{(v,-\eta_t(v)):v\in R_t\}.
\]

The map $\eta_t$ is universal among maps to strict sheaves. More generally, over any perfect field, if the homological truncation $\tau_{<n}C$ is local then $H_n(L_{\A^1}C)$ is the universal strict recipient of $H_n(C)$, by the argument of \cite[Lemma~9.6]{Du}. Localising the truncation triangle reduces to $C=\tau_{\geqslant n}C$. Its localisation is still $n$-connective \cite[Remark~8]{MorelStable}. For strict $M$, maps from either complex to $M[n]$ are maps on $n$-th homology and agree by locality of $M[n]$.

\begin{theorem}\label{thm:central}
For $r\geqslant2$ start with $Q_1=K_r$ and $t_1(u_1,\ldots,u_r)=[u_1]\cdots[u_r]$. Set $Q_{j+1}=\Phi(Q_j,t_j)$ with its marking $t_{j+1}$. Then $Q_j\simeq P_r/\gamma_{j+1}P_r$ canonically for $1\leqslant j\leqslant3$. In particular
\[
 P_r\simeq
 \begin{cases}
 K_2 & r=2,\\
 \Phi(K_r,t_1) & r\geqslant4\text{ even},\\
 \Phi(\Phi(K_r,t_1),t_2) & r\geqslant3\text{ odd}.
 \end{cases}
\]
For $j=1,2$ and any strict sheaf $M$ with trivial action, pushout gives
\begin{equation}\label{eq:class}
 \Hom(D_{t_j},M)\ \simeq\ H^2_{\Nis}(\B Q_j;M).
\end{equation}
The identity of $D_{t_j}$ corresponds to the extension $Q_{j+1}\to Q_j$. Any two lifted markings are related by a unique automorphism of this extension fixing the kernel.
\end{theorem}
\begin{proof}
Work at a stalk. Let $F_*$ be the reduced free group on $T_r$ and $N=\ker(F_*\to Q)$. We claim that the marking induces an isomorphism
$F_*/[F_*,N]\simeq W_t$.
In any central extension of $Q$ with lifted marking $s$, choose a pointed section $\ell$ of the projection as a map of sets. The central elements
$f_u=s(u)\ell(t(u))^{-1}$ and $c_{x,y}=\ell(x)\ell(y)\ell(xy)^{-1}$
extend additively to $F(T_r)$ and $L_Q$ since $c$ is a cocycle. The formula
$(x,a,b)\mapsto\ell(x)f(a)c(b)$
respects multiplication and the marking. Applied to $F_*/[F_*,N]$ it gives a left inverse. For surjectivity take $\ell(x)=(x,\alpha_x,\beta_x)$ in $W_t$ itself, choosing words in the marking. The formula then has last coordinates
$(a,b)+(\alpha,\beta)(e_x-t_*a+\partial b)=(a,b)$.
Thus the marking generates. The stalkwise isomorphism identifies $W_t$ with the corresponding quotient of the free group sheaf, initial among central extensions with lifted marking. The stalk of $R_t$ is $N/[F_*,N]$.

Pushout along $\eta_t$ gives the same universal property for strict kernels. Now suppose $Q=Q_j=P_r/\gamma_{j+1}P_r$, starting with Theorem~\ref{thm:presentation}. Its central factors are strict, so $Q$ and every central extension by $M$ are strong. By \eqref{eq:freedom} a lifted marking gives a unique map from $P_r$ over $Q$. It kills $\gamma_{j+2}P_r$ by centrality. Thus $P_r/\gamma_{j+2}P_r$ has the same universal property as $\Phi(Q,t_j)$. This proves the induction and the formula by Theorem~\ref{thm:weightbound}.

Every extension by $M$ admits a marking by Lemma~\ref{lem:sphere}. Two markings differ by a pointed map $T_r\to M$, which factors uniquely through $Q_{\mathrm{ab}}=K_r$. Translation by the resulting homomorphism identifies the markings and fixes the kernel. Hence pushout classifies unmarked extensions as well. Their nerves are principal $\B M$-bundles over $\B Q$, classified by $H^2_{\Nis}(\B Q;M)$ since $H^{>0}_{\Nis}(k;M)=0$. Conversely, loop the fibre of a pointed map from $\B Q$ to the Eilenberg--Mac Lane space $K(M,2)$. This gives a central extension since the action is trivial. These constructions are inverse and addition gives Baer sum. No global section is needed.
\end{proof}
\begin{remark}\label{rem:relgroup}
Write $\Omega_s$ for simplicial loops and $\widetilde{\hh}_i^{\A^1}$ for reduced $\A^1$-homology sheaves. For $(Q,t)=(Q_j,t_j)$ let $\widetilde t\colon\Sigma_s T_r\to\B Q$ be adjoint to $t\colon T_r\to Q\simeq\Omega_s(\B Q)$. Then $D_t\simeq\widetilde{\hh}_2^{\A^1}(\operatorname{cofib}(\widetilde t))$. Use reduced integral chains without transfers and negate the degree-$1$ coordinate of the target. With the corresponding sign on the suspended source in degree $2$, the cone differential modulo boundaries is $(a,b)\mapsto t_*a-\partial b$ from $F(T_r)\oplus L_Q$ to $F(Q)$. It is onto by generation with kernel $R_t$, so the truncation argument with $n=2$ gives $D_t$. Since $\widetilde t$ induces the identity on first motivic homology $K_r$, the sheaf $D_t$ is the cokernel of $\widetilde{\hh}_2^{\A^1}(Y_r)\to\widetilde{\hh}_2^{\A^1}(\B Q)$. See also \cite[Theorem~3.6 and Section~4]{ABH}.
\end{remark}

\subsection{The second and third factors}
Recall $C_j=\gamma_jP_r/\gamma_{j+1}P_r$. The epimorphism $b_j\colon K_{jr}\twoheadrightarrow C_j$ of Theorem~\ref{thm:presentation} takes a concatenation of symbols to their bracket. By multilinearity modulo the next term, the bracket on $x_1,\ldots,x_j\in C_1=K_r$ is $b_j(x_1\cdots x_j)$.

\begin{proposition}\label{prop:layers}
In odd weights $r\geqslant3$ there are epimorphisms of strict sheaves
\[
 \kk_{3r}^{\operatorname{M}}/3\twoheadrightarrow C_3,\qquad
 C_2\twoheadrightarrow 2\kk_{2r}^{\operatorname{M}}.
\]
The kernel of the second map is killed by $2$. For all $r\geqslant 2$ the map $b_2$ kills $[-1]^{r-2} K_{r+2}$.
\end{proposition}
\begin{proof}
In odd weights interchange of the first two blocks acts by $-1$ on the target and by $\varepsilon=-\langle-1\rangle$ on the input. Thus $b_j((1+\varepsilon)x)=0$ for $j=2,3$. With $h=1-\varepsilon$ the hyperbolic element this gives
$2b_j(x)=b_j(hx)$.
Since $h\eta=0$, the third bracket kills the image of $\eta$ by its exponent bound. This gives the first epimorphism. The homomorphism to the group in \eqref{eq:milnorgroup} takes the second factor to Milnor theory with composite $x\mapsto 2\bar x$. If $2\bar x=0$, then $hx$ has both Milnor and Witt components zero, the latter since a hyperbolic plane vanishes in the Witt ring. Hence $hx=0$ by the pullback square over fields \cite[Theorem~5.4]{GSZ} and unramifiedness. Local lifting along $b_2$ proves the bound. Thus $b_2$ induces an isomorphism $\kk_{2r}^{\operatorname{M}}[1/2]\to C_2[1/2]$ whose inverse is half the map to Milnor theory.

For $r=2$ the last assertion follows from $P_2=K_2$. Otherwise let $u$ be a symbol of length $r-2$ and $v,w$ symbols of length two. The lifts of $uv,uw$ obtained by fixing the entries of $u$ belong to the same abelian image of $K_2$. Hence
$0=b_2(uvuw)=b_2(\rho^{r-2}uvw)$
by $[a]^2=\rho[a]$ and $\varepsilon\rho=\rho$. Local generation finishes the proof.
\end{proof}

For instance, $K_6/\rho K_5$ surjects onto $C_2$ for $r=3$.

\subsection{Lifts through the abelianisation}
Write $p\colon P_r\twoheadrightarrow K_r$ for the projection. For $r\geqslant2$ evaluation on the universal symbol identifies $\operatorname{End}(K_r)$ with $(K_r)_{-r}(k)=K_0(k)=R$, where $R=\mathrm{GW}(k)$, by \cite[Lemma~3.10 and Theorem~3.37]{Morel} and \cite[Proposition~2.9]{AFsph}. The inverse sends $a$ to multiplication by $a$. The \emph{degree} of an endomorphism $f$ of $P_r$ is the unique $a\in R$ with $p\circ f=ap$. In particular degree $1$ means $a=\langle1\rangle$.

Degree has a multiplicative section $a\mapsto\delta_a$. Evaluate the two-slot homomorphism of Lemma~\ref{lem:evenperm} for the universal symbol at $a[t_1][t_2]$, keeping the remaining slots fixed, and extend by \eqref{eq:freedom}. Postcomposing this homomorphism with $\delta_b$ amounts by uniqueness to precomposing with $b$. Thus $\delta_b\delta_a=\delta_{ba}$ and $\iota=\delta_{-1}$ inverts each symbol.

\begin{lemma}\label{lem:splitcomm}
There is a splitting of abelian sheaves $\gamma_2P_r\simeq C_2\oplus C_3$ whose first summand is the fixed subgroup of $\iota$ and contains all commutators of two symbols. On these summands $\delta_a$ acts by $n^2,n^3$, respectively, for $n=\operatorname{rk}(a)$.
\end{lemma}
\begin{proof}
The derived subgroup is abelian by the class bound. On $C_j$ any map of degree $a$ takes $b_j(z)$ to $b_j(a^jz)$ by multilinearity on blocks. For $j=3$ this is $n^3 b_3(z)$ by Proposition~\ref{prop:layers} or vanishing. For $j=2$, write $a^2-n^2=2t$ with $\operatorname{rk}(t)=0$ by diagonalising and using $\langle u\rangle^2=1$. In even weight $2C_2=0$, and in odd weight $2b_2(tz)=b_2(htz)=0$ since $ht=0$.

Thus $\iota$ induces $1$ on $C_2$ and $-1$ on $C_3$. Each lift $v$ of a section of $C_2$ is corrected uniquely to a fixed lift by adding $(\iota v-v)/2\in C_3$, since $3C_3=0$. Two symbols $x,y$ generate a group of class at most $2$ by Theorem~\ref{thm:weightbound} and its repeated-block argument, so $[x^{-1},y^{-1}]=[x,y]$. Finally $\delta_a$ commutes with $\iota$.
\end{proof}

\begin{theorem}\label{thm:lifts}
Let $r\geqslant3$, $a\in R$ and $n=\operatorname{rk}(a)$. A map of sheaves of sets $s\colon K_r\to P_r$ with $ps=a\,\id$ exists precisely when
\[
 2\mid n\qquad\text{and}\qquad nC_3=0 .
\]
The least positive rank is $2$ in even weight. In odd weight it is $6$. In particular $p$ has no section. A homomorphic lift exists precisely for even $n$ in even weight and for $n=0$ in odd weight. In these cases every endomorphism of degree $a$ factors through $p$.
\end{theorem}
\begin{proof}
Suppose $s$ exists. On $\Gm^{2r}$ write $x,y$ for the universal symbols on successive blocks and $X=\delta_a(x)$, $Y=\delta_a(y)$. The block swap $\tau$ fixes
$s(p(x)+p(y))=vXY$ with $v\in\gamma_2P_r$. Hence $v-\tau^*v=[Y,X]$ in additive notation. Project to $C_2$ and take the reduced part by applying $\prod_i(1-e_i^*)$, where $e_i$ sets coordinate $i$ equal to $1$. This commutes with permutations and leaves the right side $n^2 b_2(p(y)p(x))$ unchanged. For even $r$ the left side vanishes by Lemma~\ref{lem:evenperm}, while the universal commutator has order $2$ by Theorem~\ref{thm:noncomm}. For odd $r$ map to $2\kk_{2r}^{\operatorname{M}}$. Reduced sections are even multiples of the coordinate symbol by contraction and iterated residues at the generic point. The swap changes its sign, so $4\mid 2n^2$. Thus $n$ is even in either case.

On three blocks the cycle $x\mapsto y\mapsto z\mapsto x$ gives similarly $v-\tau^*v=[YZ,X]$ with $Z=\delta_a(z)$. Project to $C_3$ and reduce. The cycle is even. In $[YZ,X]=[Y,[Z,X]][Z,X][Y,X]$ each binary term omits a block. Thus $n^3[y,[z,x]]=0$, giving $nC_3=0$ by generation and $3C_3=0$.

Conversely let $j_2$ and $\pi$ be the inclusion and projection for the $C_2$ summand in Lemma~\ref{lem:splitcomm}. If $nC_3=0$, the inverse image of $aK_r$ centralises $\gamma_2P_r$ since its action is measured by $b_3$ on products containing $a$. Hence any $f$ of degree $a$ agrees with $\delta_a$ on commutators, as changing either lift by an element of $\gamma_2P_r$ does not affect them. Thus $f|_{\gamma_2P_r}=j_2\,n^2\pi$. Put $d(g)=\pi(g\iota(g))$. For $v\in\gamma_2P_r$ one has $d(gv)=d(g)+2\pi(v)$ by centrality modulo $\gamma_3$. Taking $f=\delta_a$ or any other such $f$, we obtain for even $n$ the lift
\[
 s(p(g))=f(g)\,j_2\bigl(-(n^2/2)d(g)\bigr).
\]
Indeed the two changes cancel on replacing $g$ by $gv$, so local choices glue. Its defect $s(x)s(y)s(x+y)^{-1}$ is $j_2((n^2/2)b_2(xy))$, since commuting $h$ past $\iota(g)$ modulo $\gamma_3$ gives $d(gh)-d(g)-d(h)=b_2(p(g)p(h))$. The minimum follows from Theorems~\ref{thm:weightbound} and~\ref{thm:triple}.

A homomorphic lift is equivalent to a degree-$a$ endomorphism killing $\gamma_2P_r$. This requires $n^2C_2=0$, which forces $n=0$ in odd weight by Proposition~\ref{prop:layers} and the infinite order of the generic Milnor symbol. In the stated cases $nC_3=n^2C_2=0$, so every such endomorphism works.
\end{proof}

\section{Contractions, field values and self-maps}\label{sec:contract}
For $i\geqslant1$ and $m\geqslant0$, write $\hpi_{i+m,m}^{\A^1}(Y_r)$ for the Nisnevich sheaf associated with $U\mapsto[S_s^i\wedge T_m\wedge U_+,Y_r]_*$. As in Lemma~\ref{lem:sphere}, \cite[Corollary~4.10]{Du} identifies it with $(\hpi_i^{\A^1}(Y_r))_{-m}$ by successive split evaluations. In particular $\hpi_{1+m,m}^{\A^1}(Y_r)=(P_r)_{-m}$.

\begin{theorem}\label{thm:contract}
Let $r\geqslant3$. Every positive contraction of $P_r$ has class at most $2$ and commutator killed by $2$. For $m\geqslant r-2$ there is an isomorphism of strict sheaves
\begin{equation}\label{eq:contract}
 \hpi_{1+m,m}^{\A^1}(Y_r)\ \simeq\
 K_{r-m}\ \oplus\ (C_2)_{-m}\ \oplus\ (C_3)_{-m}.
\end{equation}
For odd $r$, $(C_3)_{-3r}=\underline{\Z/3}$, the constant Nisnevich sheaf. For $m>3r$, $(C_3)_{-m}=0$.
\end{theorem}
\begin{proof}
Contraction preserves kernels and, by Lemma~\ref{lem:sphere}, epimorphisms of strong groups. In particular it is exact on strict sheaves.

The inverse to $(K_j)_{-m}=K_{j-m}$ multiplies by the ordered coordinate symbols \cite[Chapter~3]{Morel}. In the bracket $C_2\times K_r\to C_3$ lift the first input locally to $K_{2r}$, also after contraction. The pairing applies $b_3$ to the product. In a positive contraction the same coordinate occurs in both factors, so the product in Milnor theory contains $\{-1\}$ and vanishes modulo $3$. Hence $(\gamma_2P_r)_{-m}$ is central in $(P_r)_{-m}$ for every $m>0$.

For $1\leqslant m<r$ symbols with the $m$ coordinates appended lift local generators of $K_{r-m}$. Their commutators lie in the first summand of Lemma~\ref{lem:splitcomm}. In odd weights its image under $C_2\to 2\kk_{2r}^{\operatorname{M}}$ is zero by the repeated coordinate, so the commutator is killed by $2$. The even case follows from Theorem~\ref{thm:weightbound}.

At $m=r-2$ the family
$(a,b)\longmapsto s_r(a,b,t_1,\ldots,t_{r-2})$
induces a group homomorphism $K_2=P_2\to (P_r)_{-(r-2)}$ by freeness. The target is strong by the internal mapping argument of Section~\ref{sec:nilpotence}. Its composite with the contracted projection is the identity in the stated order of the coordinates. This splits the central extension, giving \eqref{eq:contract} at the threshold and hence after further contraction.

Finally apply $C_3\simeq\mathbf{k}_{3r}(3)$ for odd $r$ from Lemma~\ref{lem:odd-milnor}, which is independent of this theorem.
\end{proof}

For example, $\hpi_{2,1}^{\A^1}(Y_3)$ is abelian although $P_3$ has class $3$, and $\hpi_{10,9}^{\A^1}(Y_3)$ contains a summand $\underline{\Z/3}$.
\subsection{Direct summands after contraction}
\begin{corollary}\label{cor:direct}
For $r\geqslant3$ the unstable sheaf $\hpi_{1+2r,2r}^{\A^1}(Y_r)$ contains a direct summand $\underline{\Z}$ for odd $r$ and $\underline{\Z/2}$ for even $r$. The inclusions are given by the universal two-fold commutator.
\end{corollary}
\begin{proof}
In \eqref{eq:contract} use the projection from $(C_2)_{-2r}$ of Theorem~\ref{thm:descent}. The denominator involving $[-1]$ contracts to zero. The unit form gives $\kappa_r$, killed by $2$ in even weight.
\end{proof}

\begin{corollary}\label{cor:line}
For odd $r\geqslant3$ let $J_r=\ker(C_2\to 2\kk_{2r}^{\operatorname{M}})$. For every $m>0$ there is a central exact sequence
\[
 0\longrightarrow (J_r)_{-m}\longrightarrow\hpi_{1+m,m}^{\A^1}(Y_r)
 \longrightarrow K_{r-m}\oplus 2\kk_{2r-m}^{\operatorname{M}}\oplus \mathbf{k}_{3r-m}(3)
 \longrightarrow0 ,
\]
with $2J_r=0$. Here $2\kk_a^{\operatorname{M}}$ denotes the image of multiplication by $2$. In particular
\begin{equation}\label{eq:line}
 \big(\hpi_{1+m,m}^{\A^1}(Y_r)\big)_{\mathrm{ab}}[1/2]\ \simeq\
 K_{r-m}[1/2]\oplus\kk_{2r-m}^{\operatorname{M}}[1/2]\oplus \mathbf{k}_{3r-m}(3).
\end{equation}
The factor $\mathbf{k}_{3r-m}(3)$ is already a direct factor of the original group.
\end{corollary}
\begin{proof}
Contract Lemma~\ref{lem:splitcomm}, Proposition~\ref{prop:layers} and Theorem~\ref{thm:descent} using Lemma~\ref{lem:sphere}. For $m\geqslant r-2$ apply \eqref{eq:contract}. Otherwise the map $P_{r-m}\to(P_r)_{-m}$ appending coordinates sends commutators to $(J_r)_{-m}$ by the repeated-coordinate computation above. Modulo this subgroup it therefore splits the projection to $K_{r-m}$. Even before quotienting, the appended symbols and $(C_2)_{-m}$ generate a complement to $(C_3)_{-m}$. Indeed an appended word of zero abelianisation comes locally from $\gamma_2P_{r-m}$.
\end{proof}

\begin{corollary}\label{cor:shorter}
If $-1$ is a square in $k$ and $r\geqslant3$, then \eqref{eq:contract} holds for $m\geqslant2$, and also for $m=1$ if $r$ is even.
\end{corollary}
\begin{proof}
Choose $\iu\in k$ with $\iu^2=-1$. Then $[-1]=h[\iu]=2[\iu]$ and $[-1]^2=0$ since $2[-1]=0$. Thus appended symbols commute in the indicated range, giving the splitting as above.
\end{proof}

\subsection{A relation module for the second homotopy sheaf}
Write $\Z[S]$ and $\Z_{\mathrm{red}}[S]$ for the free and reduced free abelian sheaves on $S$, respectively. For $r\geqslant2$ set $P=P_r$ and let $I(P)$ be the augmentation ideal of $\Z[P]$. Define the relation module $R_r$ by
\begin{equation}\label{eq:graph}
 0\to R_r\to\Z[P]\otimes\Z_{\mathrm{red}}[T_r]
 \xrightarrow{\ \partial\ }I(P)\to0,\qquad
 \partial(g\otimes[t])=g\,s_r(t)-g.
\end{equation}
Surjectivity follows on stalks by telescoping along words in symbols (Corollary~\ref{cor:stalks}), reversing edges for inverses. The presentation in Theorem~\ref{thm:presentation} determines $R_r$. For any abelian sheaf $A$ write $L_iA=H_i(L_{\A^1}(A[0]))$. As homology sheaves of an $\A^1$-local complex, the $L_iA$ are strict \cite[Corollary~6.23]{Morel}.

\begin{theorem}\label{thm:second}
There are natural identifications
\[
 L_0R_r=0,\qquad A_r\simeq L_1R_r,\qquad
 \hpi_{2+m,m}^{\A^1}(Y_r)\simeq(L_1R_r)_{-m}\quad(m\geqslant0).
\]
For each strict sheaf $M$ one has
\[
 \Hom(\hpi_2^{\A^1}(Y_r),M)\simeq
 \operatorname{Ext}^1_{\mathrm{Ab}_{\Nis}}(R_r,M).
\]
The Ext group uses the underlying abelian sheaves, with no equivariance condition.
\end{theorem}
\begin{proof}
Pull back the universal $P$-torsor along $\Sigma_s T_r\to\B P$ adjoint to $s_r$, with total space $F$. Since $P$ is strong, \cite[Lemma~2.2]{Du} identifies $\Loc F$ with the fibre $\widetilde Y_r$ of $Y_r\to\B P$. This map induces the identity on $P$ by \eqref{eq:freedom}, so $\widetilde Y_r$ is simply connected with the higher homotopy sheaves of $Y_r$.

On stalks the covering graph of the bouquet of generator circles has vertices $g\in P$ and edges $g\to g\,s_r(t)$ labelled by $t$, with the base point label collapsed. This description is natural in pointed sets, collapsing any edge whose label becomes the base point. Its reduced chains are \eqref{eq:graph} with $I(P)$ in degree $0$, hence equivalent to $R_r[1]$.

Localising chains now gives $\widetilde C_*^{\A^1}(\widetilde Y_r)\simeq (L_{\A^1}R_r[0])[1]$. The degree-$2$ Hurewicz theorem \cite[Theorem~6.37]{Morel} and the covering sequence give the first two assertions. Contract for the third assertion. By stable connectivity and $L_0R_r=0$, maps from $L_{\A^1}(R_r[0])$ to $M[1]$ correspond to maps from $L_1R_r$ to $M$. As $M[1]$ is local these compute the ordinary Ext group.
\end{proof}

For $\SL_2$ the vertices are $K_2$ and the edge $[a,b]$ at $x$ ends at $x+[a][b]$. Section~\ref{sec:hopf} constructs explicit classes by a different method.
\subsection{Integral values on fields}\label{sec:fields}
Write $K_i^{\operatorname{M}}(F)=\kk_i^{\operatorname{M}}(F)$ for the integral Milnor $K$-group, zero for $i<0$. We use $\sigma$ for both $\{-1\}\in K_1^{\operatorname{M}}(k)$ and its reduction modulo $2$. For odd $r\geqslant3$ commutators in \eqref{eq:milnorgroup} have the form $(0,2xy)$. Thus the second coordinate modulo $2$ descends along $p$ to $\lambda\colon K_r\to \kk_{2r}^{\operatorname{M}}/2$. It vanishes on pure symbols and satisfies
\[
 \lambda(x+y)=\lambda(x)+\lambda(y)+(\bar x\bar y\bmod 2) .
\]
These rules determine $\lambda$ by local generation. For the group law below, the map $(x,z)\mapsto(z\bmod 2)-\lambda(x)$ is a homomorphism to $\kk_{2r}^{\operatorname{M}}/2$ with kernel $\mathcal V_r$ given by
\begin{equation}\label{eq:parity}
 \begin{aligned}
 \mathcal V_r&=\{(x,z)\in K_r\times \kk_{2r}^{\operatorname{M}}:z\bmod2=\lambda(x)\},\\
 (x,z)(y,t)&=(x+y,z+t+\bar x\bar y).
 \end{aligned}
\end{equation}
Pairing $p$ with the integral second coordinate in \eqref{eq:milnorgroup} gives an epimorphism $P_r\to \mathcal V_r$ with kernel $J_r\oplus C_3$, by Proposition~\ref{prop:layers} and Lemma~\ref{lem:splitcomm}. The kernel is central since the bracket $J_r\times P_r\to C_3$ is additive in the first variable and $2J_r=3C_3=0$. On fields a group section would make this kernel an abelian direct factor of $P_r(F)$ contained in its commutator subgroup, hence trivial.

We collect the facts about powers of $2$ needed here and in Section~\ref{sec:finite}. For a field $F/k$ abbreviate $I(F)^i$ to $I^i$, with $I^0=W(F)$. The corresponding sheaves are $\mathbf I^i$ and $\mathbf W$. In the next display $H^j$ denotes Galois cohomology with coefficients in $\mathbb F_2$. For $L=F[t]/(t^2+1)$ we have
\begin{equation}\label{eq:shapiro}
 H^j(L)\xrightarrow{\operatorname{cor}} H^j(F)
 \xrightarrow{\sigma\cup-} H^{j+1}(F)\xrightarrow{\operatorname{res}} H^{j+1}(L).
\end{equation}
Indeed the permutation module on the two roots is an extension of $\mathbb F_2$ by itself via the diagonal and augmentation. The coboundary of a basis vector represents $\sigma$, so the connecting map is cup product with $\sigma$. This gives exactness by Shapiro's lemma \cite[II, Propositions~1.11 and~4.2, Examples~1.27\textup{(b)} and~1.29]{MilneCFT}.

\begin{lemma}\label{lem:ann}
Let $a\geqslant1$. In positive degrees the annihilator of $\sigma^a$ in $K_*^{\operatorname M}(F)/2$ is generated by the classes of nonzero sums of $2^a$ squares. For $i\geqslant0$,
\begin{equation}\label{eq:saturate}
              2^aW(F)\cap I^{i+a}=2^a I^i.
\end{equation}
For $i\geqslant1$ one has $I^i[2]=I[2]\cdot I^{i-1}$, where $[2]$ denotes $2$-torsion, the kernel of doubling.
\end{lemma}
\begin{proof}
The degree-one assertion is the Pfister value criterion \cite{Lam} and the Milnor conjecture on quadratic forms. If $\sigma^a=0$, the $a$-fold Pfister form $2^a\langle1\rangle$ is hyperbolic by Arason--Pfister \cite{AP}. Otherwise for $a\geqslant2$ the field has characteristic zero, since $-1$ is a sum of two squares over any odd prime field. Apply \cite[Theorem~3.3]{OVV}.

For $a=1$ use \eqref{eq:shapiro} and norm residue. In the nonsplit case write $L=F(\alpha)$, $\alpha^2=-1$. Each symbol is a sum of symbols with at most one entry outside $F$. Indeed rescale two such entries to $\alpha+u,\alpha+v$. For $u\ne v$ use Steinberg with
$1-(\alpha+u)/(u-v)=-(\alpha+v)/(u-v)$,
and otherwise use the repeated-entry relation. Now apply the projection formula for norms.

If $w\in I^j$ and $2^a w\in I^{i+a}$ with $j<i$, the leading class of $w$ is killed by $\sigma^a$ since doubling on the graded groups is multiplication by $\sigma$. For $j>0$ this class lifts by the first assertion to a sum of Pfister forms killed by $2^a$. For $j=0$ a nonzero class forces $2^aW=0$. Subtract killed lifts and increase $j$ to obtain \eqref{eq:saturate}.

For $w\in I^i$ killed by $2$, descend the form, its expression in $I^i$ and the equality $2w=0$ to a finitely generated subfield of virtual $2$-cohomological dimension $v<\infty$. Repeat the argument with $a=1$. Each lift in degree $j\geqslant i$ is a sum of $j$-fold Pfister forms with a slot $u$ a nonzero sum of two squares. The factor $\langle1,-u\rangle$ lies in $I[2]$, and the remaining factors lie in $I^{j-1}\subseteq I^{i-1}$. Above $v$, multiplication by $\sigma$ is injective by \eqref{eq:shapiro}, so the remainder vanishes by separatedness. Extend scalars back to $F$. The reverse inclusion is immediate.
\end{proof}

\begin{theorem}\label{thm:cd}
Let $F/k$ be a function field, $r\geqslant3$, $m\geqslant0$, $q=2r-m$, $e=r-2$. Set $v=\operatorname{cd}_2 F(\sqrt{-1})$. Suppose $v\leqslant q-e$ or
\[
 \operatorname{cd}_2 F<\begin{cases}q&r\text{ even},\\ q-1&r\text{ odd}.\end{cases}
\]
In even weight $(P_r)_{-m}(F)=K_{r-m}(F)$. In odd weight
\[
 \begin{aligned}
 P_r(F)/C_3(F)&\simeq \mathcal V_r(F) &&(m=0),\\
 (P_r)_{-m}(F)&\simeq K_{r-m}(F)\oplus 2K_q^{\operatorname{M}}(F)\oplus\mathbf{k}_{3r-m}(3)(F) &&(m>0).
 \end{aligned}
\]
For $r=3$ the weaker bound $v\leqslant q$ suffices. In odd weight, $\operatorname{cd}_2 F<q$ removes the parity condition and gives $2K_q^{\operatorname{M}}(F)=K_q^{\operatorname{M}}(F)$, while $(C_3)_{-m}(F)=K_{3r-m}^{\operatorname{M}}(F)/3$ vanishes if $\operatorname{char} k\ne3$ and $\operatorname{cd}_3F<3r-m$.
\end{theorem}
\begin{proof}
By Corollary~\ref{cor:line}, \eqref{eq:parity} and Theorem~\ref{thm:descent}, it suffices to kill $(C_2)_{-m}(F)$ in even weight and $(J_r)_{-m}(F)$ in odd weight. The contracted Milnor--Witt input is $K_q(F)$.

Write $\rho=[-1]$ and suppress $F$ on the right. In odd weight, exact contraction of the decomposition in Theorem~\ref{thm:descent} gives, for $q\geqslant0$,
\[
 (J_r)_{-m}(F)\simeq I^{q+1}/2I^q\;\oplus\; K_q^{\operatorname M}[2]/\sigma^e K_{q-e}^{\operatorname M}.
\]
Indeed the block swap imposes $2I^q$ in the Witt part $I^{q+1}$, and any further relation there from $\rho^e K_{q-e}$ lies in $2W\cap I^{q+1}=2I^q$ by \eqref{eq:saturate}. For $r=3$ the second summand vanishes since $K_q^{\operatorname M}[2]=\sigma K_{q-1}^{\operatorname M}$.

For the ordinary bound, norm residue and Arason--Pfister \cite{AP} give $I^q=0$ and $K_q^{\operatorname M}/2=0$, removing the parity condition. Use $2C_2=0$ in even weight. In odd weight also $K_{q-1}^{\operatorname M}/2=0$, so $K_q^{\operatorname M}[2]=0$.

For $i\geqslant v$, multiplication by $\sigma$ maps $K_i^{\operatorname M}/2$ onto $K_{i+1}^{\operatorname M}/2$ by \eqref{eq:shapiro}. Also $I^{i+1}=2I^i$. Indeed restriction to $F(\sqrt{-1})$ kills $I^{i+1}$. In the nonsplit case an anisotropic form becoming hyperbolic splits off $\langle a,a\rangle$ over $F$ by taking real and imaginary parts of an isotropic vector, and one repeats. Now apply \eqref{eq:saturate}.

This suffices for $r=3$ when $v\leqslant q$. For $v\leqslant q-e$, $\sigma^e$ accounts for $K_q^{\operatorname M}[2]$ in odd weight since $\sigma$ kills doubles. In even weight it accounts for $K_q^{\operatorname M}/2$, leaving $I^{q+1}=4I^{q-1}=2\rho K_{q-1}$, killed by $2C_2=0$.
\end{proof}

For example over a real closed $F$ the formula at $m=0$ gives $K_r(F)$ in even weight and $\mathcal V_r(F)$ in odd weight. Here $K_{2r}^{\operatorname{M}}(F)/2=\Z/2$ and $\lambda(x)=\binom{a}{2}\bmod2$, where $a$ is the signature of the Witt component of $x$ divided by the signature of $\rho^r$. Indeed $a$ is $0$ or $1$ on pure symbols and its parity is their Milnor class modulo $2$.

\begin{corollary}\label{cor:threshold}
Over an algebraically closed base, the least transcendence degree detecting noncommutativity of $P_r$ in even weight $r\geqslant4$ is $2r$. Over a real closed base it is $r+3$. More generally, over a real closed field and for $0<m<r-2$, the least transcendence degree detecting noncommutativity of $(P_r)_{-m}$ is $r+3-m$ in either parity.

Over either base the least transcendence degree detecting class $3$ in odd weight $r\geqslant3$ is $3r$. All minima are attained on rational function fields.
\end{corollary}
\begin{proof}
For $F/k$ of transcendence degree $b$, the relevant dimensions are at most $b$ by Tsen and the Galois cohomology spectral sequence \cite[Tag~0A2M]{Stacks}, adjoining $\sqrt{-1}$ at $2$ over a real closed base. Apply Theorem~\ref{thm:cd} for the abelian ranges. For class $3$ use norm residue at $3$, or $\mathbf{k}_{3r}(3)(F)\subseteq\Omega_F^{3r}$ in characteristic $3$ \cite[Proposition~3.1]{GL}. Universal double and triple brackets survive at the generic point of the torus by unramifiedness and Theorems~\ref{thm:noncomm} and~\ref{thm:triple}.

For the real closed bound put $b=r+3-m$, including $m=0$ in even weight. In the Milnor quotient of Theorem~\ref{thm:sharp} (Theorem~\ref{thm:descent} for $m=0$) take
$\sigma^{e-1}\{t_1,\ldots,t_b\}$ over $F=k(t_1,\ldots,t_b)$, with $e=r-2$. Since $m<e$ this lies in the numerator. Successive residues kill $\sigma^e K_{b-1}^{\operatorname{M}}(F)$ and its reduction modulo $2$, but give $\sigma^{e-1}$ on our class, nonzero even modulo $2$ over a real closed field.
\end{proof}

In weight $3$ the proof of Theorem~\ref{thm:cd} gives the following central extension for every field $F/k$.
\[
 1\longrightarrow I^7(F)/2I^6(F)\oplus K_9^{\operatorname M}(F)/3
 \longrightarrow P_3(F)\longrightarrow\mathcal V_3(F)\longrightarrow1.
\]
For $F/\C$ of transcendence degree at most $6$ we obtain $P_3(F)\simeq\mathcal V_3(F)$. Now let $F=\C(t_1,\ldots,t_b)$. The parity condition in \eqref{eq:parity} is vacuous for $b\leqslant5$. At $b=6$ it becomes nontrivial since $\lambda([t_1][t_2][t_3]+[t_4][t_5][t_6])=\{t_1,\ldots,t_6\}\ne0$ modulo $2$. For $b\geqslant7$ the Pfister form on the first seven variables survives by successive residues, and $2W(F)=0$. Thus the kernel is nonzero and no group section exists. The class reaches $3$ at $b=9$.

\subsection{Degree and change of base point}\label{sec:degree}
Let $r\geqslant2$, with $C_2=C_3=0$ at $r=2$. For $j=2,3$ write $V_j=(C_j)_{-r}(k)=\Hom(K_r,C_j)$, with $R=\mathrm{GW}(k)$ acting by precomposition. Put $[t]=[t_1]\cdots[t_r]$. Every $u\in V_2$ has the form $u([t])=b_2(\xi[t])$ for some $\xi\in K_r(k)$, by exact contraction as in Theorem~\ref{thm:contract} and exact evaluation at $k$. Similarly $v\in V_3$ is represented by an element of $K_{2r}(k)$. For $u,w$ represented by $\xi,\zeta$, respectively, set
\[
 \omega(u,w)([t])=b_3(\xi\zeta[t]).\]
This is well defined. In odd weight the map to Milnor theory in Proposition~\ref{prop:layers} recovers $2\bar\xi$ from $u$, hence $\bar\xi$ modulo $3$. Thus $\omega$ is alternating and its values generate $V_3$. It vanishes for even $r$.

\Needspace{13\baselineskip}\begin{theorem}\label{thm:degree}
The fundamental group identifies pointed homotopy classes of self-maps of $Y_r$ with $\operatorname{End}(P_r)$. In the additive coordinates $R\oplus V_2\oplus V_3$ of \eqref{eq:contract}, composition is given by
\[
 (a,u,v)\circ(b,w,z)=(ab,bu+n^2w,mv+n^3z+2n\omega(u,w)),
\]
where $n=\operatorname{rk}(a)$ and $m=\operatorname{rk}(b)$. Thus two maps of degree $0$ compose to zero.

A self-map is an equivalence precisely when its degree is a unit. For pointed self-equivalences up to homotopy, with $Z_r$ the sheaf centre of $P_r$, there is a split exact sequence
\[
 1\longrightarrow P_r(k)/Z_r(k)\xrightarrow{\ \mathrm{conj}\ }
 \operatorname{Aut}_*(Y_r)\xrightarrow{\ \deg\ }R^\times\longrightarrow1 .
\]
In the unpointed motivic homotopy category $\mathcal H(k)$, degree induces an isomorphism of groups
\[ \deg\colon\operatorname{Aut}_{\mathcal H(k)}(Y_r)\xrightarrow{\ \sim\ }\mathrm{GW}(k)^\times.
\]
\end{theorem}
\begin{proof}
Lemma~\ref{lem:sphere} identifies the two monoids. On the universal symbol $s=s_r(t)$ we have $f(s)=\delta_a(s)\,j_2(u([t]))\,v([t])$ in $(P_r)_{-r}(k)$, where $j_2\colon C_2\hookrightarrow\gamma_2P_r$ is the inclusion from Lemma~\ref{lem:splitcomm}. Fix the last $r-2$ entries. All three factors are homomorphisms on $K_2$ in the first two slots and commute pairwise. The only possible mixed commutator is a triple bracket with a repeated unit, zero in Milnor theory modulo $3$. Thus $f\delta_b$ evaluates this product at $b[t_1][t_2]$, giving $(ab,bu,mv)$ since only the rank acts on $C_3$.

By Lemma~\ref{lem:splitcomm}, $f$ multiplies $C_3$ by $n^3$. For symbols with classes $x,y$ in $K_r$, expanding the commutator of their images gives
\[
 f(j_2 b_2(xy))=j_2(n^2 b_2(xy))+n b_3(\xi xy-\xi yx)=j_2(n^2 b_2(xy))+2n b_3(\xi xy).
\]
The central mixed brackets agree since odd blocks anticommute modulo $3$ in Milnor theory. Both vanish in even weight. By local generation the formula applies to $\zeta[t]$, giving $2n\omega(u,w)$.

Every degree-$1$ endomorphism of $P_r$ is inner. Lift $\xi$ to $g\in P_r(k)$. Conjugation by $g$ has second coordinate $u$, since $[g,s_r(t)]$ projects to $b_2(\xi[t])$. Conjugating further by $j_2 b_2(\theta)$ adds $b_3(\theta[t])$ to the last coordinate, exhausting $V_3$ as $\theta$ ranges over $K_{2r}(k)$. The kernel of conjugation is $Z_r(k)$ since one tests after every smooth base change. For a unit $a$, composing with $\delta_{a^{-1}}$ reduces to degree $1$, giving the split sequence.

As $Y_r(k)$ is connected, the evaluation fibration identifies unpointed classes with $P_r(k)$-orbits. Since $Y_r\to\B P_r$ detects pointed classes, the action is by inner postcomposition. Thus degree classifies unpointed equivalences.
\end{proof}

\begin{corollary}\label{cor:degreeorbit}
For $G=\operatorname{Aut}_*(Y_r)$ and $H=\ker(\deg)$ one has
$G''=H'=\{(1,0,v):v\in V_3\}$.
Thus $G$ is solvable of derived length at most $3$, with equality precisely when $V_3\ne0$. In even weight the unpointed classes are
$[Y_r,Y_r]\simeq\coprod_{a\in R}V_2/aV_2$,
with one class for each degree of odd rank.
\end{corollary}
\begin{proof}
In $H$ the commutator is $(1,0,4\omega(u,w))=(1,0,\omega(u,w))$. Since $G'\subset H$ and conjugation by $\delta_{-1}$ negates the second coordinate, $G'$ projects onto a subgroup containing $2V_2$. Now $\omega(2u,2w)=\omega(u,w)$, proving both equalities. In odd weight $V_3=\mathbf{k}_{2r}(3)(k)$ by Theorem~\ref{thm:descent}. For instance, $G$ has derived length $3$ over $\C(t_1,\ldots,t_{2r})$ by iterated residues. In even weight postcomposition by $H$ translates the second coordinate by $aV_2$. For odd $n$, $a^2$ acts as the identity on $V_2$ since $a^2\equiv n^2\pmod{2R}$ and $2V_2=0$.
\end{proof}

\begin{proposition}\label{prop:oddorbits}
In odd weight $r\geqslant3$ the unpointed classes of degree $a$ map onto $V_2/aV_2$, bijectively if $3\nmid n$, where $n=\operatorname{rk}(a)$. If $3\mid n$, choosing a representative $u$ of a coset identifies its fibre with
\[
 V_3/\omega(\ker(a\colon V_2\to V_2),u).
\]
\end{proposition}
\begin{proof}
By Theorem~\ref{thm:degree}, postcomposition by $(1,w,z)$ sends $(u,v)$ to $(u+aw,v+nz+2\omega(w,u))$. For $3\nmid n$ the term $nz$ exhausts $V_3$. Otherwise the stabiliser gives the stated translations as $2$ acts invertibly.
\end{proof}

\begin{example}\label{ex:invisible}
For $k=\C(t_1,\ldots,t_r)$ and even $r\geqslant4$, conjugation by $s_r(t_1,\ldots,t_r)$ fixes $P_r(k)$ by Theorem~\ref{thm:cd}. Over $k(x_1,\ldots,x_r)$ its commutator with $s_r(x_1,\ldots,x_r)$ projects by Theorem~\ref{thm:descent} to $\{t_1,\ldots,t_r,x_1,\ldots,x_r\}$ modulo $2$, with iterated residue $1$. Subtracting the identity under suspension addition gives an essential degree-$0$ map even without a base point by Corollary~\ref{cor:degreeorbit}. Its composite with itself is null.
\end{example}

\Needspace{6\baselineskip}\subsection{The universal group after adjoining roots}\label{sec:roots}
A group is uniquely $d$-divisible if the $d$-th power map is an isomorphism of sheaves of sets.

\begin{theorem}\label{thm:away}
For $r,d\geqslant2$ the free uniquely $d$-divisible strong group on $T_r$ is
\[ P_r[1/d]=\operatorname{colim}\bigl(P_r\xrightarrow{\delta_d}P_r\xrightarrow{\delta_d}\cdots\bigr). \]
For every uniquely $d$-divisible $G\in\mathbf S_k$, the symbol $s_r$ in the first copy of $P_r$ induces a natural bijection
\[ \Hom_{\mathbf S_k}(P_r[1/d],G)\xrightarrow{\ \sim\ }\Hom_*(T_r,G), \]
where $\Hom_*$ denotes pointed maps of sheaves of sets. The lower central factors of $P_r[1/d]$ are $C_j[1/d]$, with $C_1=K_r$. In particular
\[
 P_r[1/d]\simeq
 \begin{cases}
 K_r[1/d] & r\text{ even and }2\mid d,\\
 K_r[1/d]\times\kk_{2r}^{\operatorname{M}}[1/d] & r\text{ odd and }6\mid d .
 \end{cases}
\]
In the second case the law is $(x,z)\star(y,t)=(x+y,z+t+\tfrac12\bar x\bar y)$, with bars denoting Milnor images. The marking is the Milnor--Witt symbol with zero extra coordinate when present.
\end{theorem}
\begin{proof}
Lower central factors commute with filtered colimits on stalks. By Lemma~\ref{lem:splitcomm} the transition on $C_j$ is multiplication by $d^j$, so the factors are $C_j[1/d]$. They are strict by \cite[Theorem~4.3.7]{AFH}, so the colimit is strong. Unique $d$-divisibility passes to central extensions. If $y$ locally lifts a root of the image of $x$, multiply $y$ by the unique $d$-th root of $xy^{-d}$ in the central kernel. Uniqueness gives descent.

Under \eqref{eq:freedom}, precomposition with $\delta_d$ sends $f$ to $t\mapsto f(t)^d$. Thus $f\colon T_r\to G$ extends uniquely by sending $s_r(t)$ at stage $n\geqslant0$ to $f(t)^{1/d^n}$. No nilpotence assumption on $G$ is needed. For nilpotent strong targets this recovers nilpotent localisation \cite[Proposition~2.3.12 and Theorem~4.3.7]{AFH}.

Let $d$ be even. For even $r$ only $K_r[1/d]$ remains. For odd $r$ the product group is a strong central extension and uniquely $d$-divisible since $\bar x^2=0$. Pair $p$ with half the second coordinate in \eqref{eq:milnorgroup}. The induced map from the colimit is an isomorphism on the first two factors by Proposition~\ref{prop:layers}, since a commutator maps to $\bar x\bar y$. Its kernel is therefore $C_3[1/d]$, zero when $3\mid d$.
\end{proof}

\subsection{Hurewicz and contraction}\label{sec:comparison}
For a strong group $G$ write $\Gamma_1G=G$ and let $\Gamma_{j+1}G$ be the least strong normal subgroup of $G$ containing $[\Gamma_jG,G]$. This is the motivic lower central series. Its quotients $G/\Gamma_jG$ are strong and its factors strict \cite[Proposition~4.12 and the discussion following it]{Du}. Write $\hh_i^{\A^1}$ for $\A^1$-homology sheaves without transfers. For $r\geqslant3$ and $m\geqslant0$ set
\[
 G(m)=(P_r)_{-m},\qquad D(m)=[G(m),G(m)],\qquad
 H(m)=\hh_1^{\A^1}(\B G(m)).
\]
By \cite[Corollary~4.6]{Du}, $H(m)$ is the internal abelianisation of $G(m)$ in $\mathbf S_k$. By \cite[Corollary~4.10]{Du} and the successive split evaluations of Lemma~\ref{lem:sphere}, $\rh_*(T_m,Y_r)$ is connected with fundamental group $G(m)$. Its first Postnikov map thus identifies its first motivic homology with $H(m)$. As in Theorem~\ref{thm:cd} put $e=r-2$ and set $d=2r$.

\begin{theorem}\label{thm:comparison}
One has $H(m)=G(m)_{\mathrm{ab}}$. On the image of any homomorphism from $G(m)$ to a strong group the ordinary and motivic lower central series agree. For $t>0$ the Hurewicz map induces an exact sequence of strict sheaves
\[
 0\longrightarrow D(m)_{-t}/D(m+t)\longrightarrow H(m+t)
 \xrightarrow{\alpha_{m,t}} H(m)_{-t}\longrightarrow0 .
\]
For $m=0$ the sequence splits and the kernel is nonzero for every $t>0$. For $m>0$ the map $\alpha_{m,t}$ admits a section in sheaves of sets if and only if it is an isomorphism. This holds for every $t$ when $G(m)$ is abelian. Otherwise it holds precisely for $t\geqslant d$ if $m=1$ and $r$ is even, and for $t>d-2m$ in all other cases.
\end{theorem}
\begin{proof}
Apply Theorem~\ref{thm:symbol-H} below with $G=P_r$, nilpotent with $H(0)=K_r$ by Corollary~\ref{cor:stalks}. Contract $G(m)\twoheadrightarrow H(m)$ and use Lemma~\ref{lem:sphere} for the exact sequence. For $m>0$ the repeated coordinates in the proof of Theorem~\ref{thm:contract} give
\[
 D(m)=(b_2)_{-m}(\rho^m K_{d-2m})\subseteq(C_2)_{-m}.
\]
This vanishes for $m\geqslant e$ by Proposition~\ref{prop:layers}. For $\alpha_{0,t}$ use \eqref{eq:contract} if $t\geqslant e$. Otherwise abelianising the map $P_{r-t}\to G(t)$ that appends coordinates gives the section $K_{r-t}\to H(t)$.

For $t+u>3r$ and $u\geqslant0$ we have
\[
       (\ker\alpha_{0,t})_{-u}\simeq (C_2)_{-t-u}\simeq\mathbf W/2\mathbf W.
\]
Indeed $(C_3)_{-t-u}=0$ and $D(t)_{-u}$ also vanishes. In the formula above $\rho^t$ acts between negative degrees by $(-2)^t$, which maps to zero by Theorem~\ref{thm:detect}. Rank modulo $2$ detects nonvanishing.

For $0<m<e$ put $q=d-m-t$, $a=\min(e,m+t)$ and $R=\ker\alpha_{m,t}$. Contract the Milnor projection in Theorem~\ref{thm:sharp} below $t$ times and take the quotient by $D(m+t)$, which projects injectively since $m+t\geqslant2$. Thus
\begin{equation}\label{eq:comparison-kernel}
 \ker\alpha_{m,t}\twoheadrightarrow \begin{cases}
 \sigma^m\mathbf{k}_{q-m}(2)/\sigma^a\mathbf{k}_{q-a}(2)&r\text{ even},\\
 \sigma^m \kk_{q-m}^{\operatorname{M}}/\sigma^a \kk_{q-a}^{\operatorname{M}}&r\text{ odd}.\end{cases}
\end{equation}
This is an isomorphism except possibly for even $r$ and $m=1$, when its kernel is $(W_r)_{-t}$ with $W_r$ as in Corollary~\ref{cor:first-witt}.

For $m>0$ with $G(m)$ abelian both derived groups vanish. Otherwise $m<e$. Suppose $q\geqslant m$. In $H(m+t)$ take the universal $q$-fold symbol via $(b_2)_{-m-t}$. Setting the first $m$ coordinates to $-1$ gives a section of $R$ with nonzero Milnor image. Indeed contracting in the remaining $q-m$ coordinates leaves $\sigma^m\ne0$ by Theorem~\ref{thm:sharp}, since the denominator contracts to zero.

A set section normalised at zero gives a pointed retraction onto $R$ by subtraction. Apply it to the universal symbol \emph{before} setting coordinates to $-1$, then project to the Milnor quotient. This gives zero since it is a pointed map from $T_q$ and that quotient has zero $q$-fold contraction. Specialisation now gives a contradiction.

For $q<m$ the same formula gives $R=0$ except in even weight with $m=1$, $q=0$. Then $R$ is generated by $(b_2)_{-d}(h)$ and $R_{-1}=0$. It is nonzero by Corollary~\ref{cor:first-witt} since noncommutativity of $G(1)$ forces $\sigma\ne0$ modulo $2$. Any pointed retraction kills the family $(b_2)_{-d}(\langle u\rangle-1)$ on $\Gm$, yet at $u=-1$ this is the generator since $2C_2=0$. This rules out a section in the exceptional case.
\end{proof}

For $m>0$ the map $\alpha_{m,1}$ is invertible exactly when $G(m)$ is abelian. For example, if $r=5$ and $\sqrt{-1}\in k$, Theorem~\ref{thm:sharp} gives $D(2)=0$ and
\[ D(1)=\kk_9^{\operatorname{M}}[2]=\ker\bigl(2\colon \kk_9^{\operatorname{M}}\to \kk_9^{\operatorname{M}}\bigr)=\{-1\}\cdot \kk_8^{\operatorname{M}}. \]
Thus $D(1)_{-1}=\kk_8^{\operatorname{M}}[2]$, and $0\to \kk_8^{\operatorname{M}}[2]\to H(2)\to H(1)_{-1}\to0$ has no section in sheaves of sets, even over $\C$.

\Needspace{8\baselineskip}\smallskip\noindent\textbf{A criterion for ordinary abelianisation.}
Write $H_G=\hh_1^{\A^1}(\B G)$. Local generation means generation on every Nisnevich stalk.

\begin{theorem}\label{thm:symbol-H}
Let $G$ be a strong group of nilpotence class at most $c$. Suppose a family of pointed maps $T_{a_i}\to H_G$, $a_i\geqslant0$, generates on every function field. These maps lift to $G$ and any such lifts generate locally.

Let $Q=\gamma_uG/\gamma_vG$ with $1\leqslant u<v$, allowing $Q=G$. For $m\geqslant0$ let $D$ be the image of any homomorphism from $Q_{-m}$ to a strong group. The ordinary and motivic lower central series of $D$ agree, with strict factors. In particular $D_{\mathrm{ab}}\simeq H_D$. If $a_i\leqslant b$ for all $i$, then $D$ is locally generated by pointed maps from $T_a$ with $a\leqslant\max(1,cb-m)$. For an initial family of $N$ maps, at most $2\sum_{j=u}^{\min(c,v-1)}N^j$ such maps suffice.
\end{theorem}
\begin{proof}
By \cite[Theorem~3.37]{Morel} the free strict sheaf on $T_a$ is $\mathcal F_a=K_a$ for $a>0$, with $\mathcal F_0=\underline{\Z}$. Symbols generate locally by Lemma~\ref{lem:finite}. Direct sums remain strict since sections and torsor descent data on finite Nisnevich covers involve only finite subsums. The strict cokernel of $\bigoplus_i\mathcal F_{a_i}\to H_G$ vanishes on function fields, hence everywhere \cite[Lemma~2.12]{Bach}.

Descend from $\gamma_{c+1}G=1$. If $\gamma_{j+1}G$ is strong, then $E=G/\gamma_{j+1}G$ is strong by \cite[Theorem~4.5]{Du}. The $j$-fold bracket $G^j\to Z(E)$ is multilinear. Each slot gives a homomorphism from $G$ to the strict sheaf of maps $G^{j-1}\to Z(E)$ (Section~\ref{sec:nilpotence}). Hence the bracket descends to $H_G^j$ by \cite[Theorem~3.5 and Corollary~4.6]{Du}.

Consequently $\gamma_jG/\gamma_{j+1}G$ is the image in $Z(E)$ of $\bigoplus_{i_1,\ldots,i_j}\mathcal F_{a_{i_1}+\cdots+a_{i_j}}$. This image is strict, so its preimage $\gamma_jG$ is strong. It follows that $\Gamma_jG=\gamma_jG$ for all $j$, so $G_{\mathrm{ab}}\simeq H_G$. Lemma~\ref{lem:sphere} lifts the generators. Any lifts generate on stalks by nilpotence.

Contract the induced filtration of $Q$ $m$ times. By Lemma~\ref{lem:sphere} its factors are quotients of sums of $(\mathcal F_s)_{-m}$, as contraction commutes with direct sums. For $s=0$ the summand is constant and vanishes if $m>0$. For $s>0$ it is $K_{s-m}$ \cite[Proposition~2.9]{AFsph}. In positive degree a single symbol map suffices. In nonpositive degrees $\mathbf{GW}$ and $\mathbf W$ are generated by $\langle1\rangle$ on $T_0$ and $t\mapsto\langle t\rangle-\langle1\rangle$ on $T_1$ by diagonalisation. Lift the generators of each factor to its filtration term by Lemma~\ref{lem:sphere}. Together they generate $Q_{-m}$ locally, with the stated bound since $s\leqslant jb\leqslant cb$ when $a_i\leqslant b$. For a finite family, each of the $N^j$ tuples in layer $j$ contributes at most two maps. The image $D$ is strong by \cite[Theorem~3.3]{Du}. It inherits nilpotence and these generators, so the same argument applies to $D$.
\end{proof}

For any wedge $\bigvee_iY_{a_i}$ the first motivic homology is $\bigoplus_i\mathcal F_{a_i}$ by \eqref{eq:freedom}. Thus the criterion applies to any ordinary epimorphism $\hpi_1^{\A^1}(\bigvee_iY_{a_i})\twoheadrightarrow G$ with $G$ strong and nilpotent. In particular every ordinary quotient $P_r\twoheadrightarrow D$ with $\A^1$-invariant target, $r\geqslant1$, is strong by \cite[Theorem~4.5]{Du} and nilpotent by Theorem~\ref{thm:weightbound} and \cite[Theorem~7.29]{Morel} for $r=1$. Its symbols generate locally and their length-$j$ brackets induce an epimorphism $K_{jr}\twoheadrightarrow\gamma_jD/\gamma_{j+1}D$ of strict sheaves.

\Needspace{10\baselineskip}\begin{corollary}\label{cor:nilquot}
Let $r\geqslant2$ and let $c$ be the nilpotence class of $P_r$. Suppose a pointed map $f\colon Y_r\to X$ to a connected local space induces an epimorphism on $\hh_1^{\A^1}$. For $G=\hpi_1^{\A^1}(X)$ we have $\Gamma_jG=\Gamma_{c+1}G$ for all $j>c$. The induced map
\[ P_r\xrightarrow{\hpi_1^{\A^1}(f)}G\twoheadrightarrow G/\Gamma_{c+1}G \]
is an ordinary epimorphism onto the maximal nilpotent quotient of $G$ in $\mathbf S_k$. If $f$ induces an isomorphism on $\hh_1^{\A^1}$ and an epimorphism on $\hh_2^{\A^1}$, the composite is an isomorphism. In this case $\hpi_1^{\A^1}(f)$ gives a splitting $G\simeq\Gamma_{c+1}G\rtimes P_r$.
\end{corollary}
\begin{proof}
Let $D$ be the image of any homomorphism from $G$ to a nilpotent strong group. It is strong by \cite[Theorem~3.3]{Du}. Since $G\twoheadrightarrow D\twoheadrightarrow H_D$ is epic by \cite[Theorem~3.5]{Du}, so is $K_r\to H_G\to H_D$. The resulting symbol generates $H_D$ on fields. By Theorem~\ref{thm:symbol-H} its lift $T_r\to P_r\to D$ generates locally. Thus $P_r\to D$ is epic and $\Gamma_{c+1}D=\gamma_{c+1}D=1$. By functoriality every such map factors uniquely through $G/\Gamma_{c+1}G$. Applying this to each nilpotent quotient $G/\Gamma_jG$ for $j>c$ gives the claimed stabilisation.

For connected local $Z$ the first Postnikov map $Z\to\B\hpi_1^{\A^1}(Z)$ induces an isomorphism on $\hh_1^{\A^1}$ and an epimorphism on $\hh_2^{\A^1}$. Indeed, stalkwise one can construct this stage by attaching cells of dimension at least $3$. Relative chains thus have zero homology below degree $3$, also after localisation by stable connectivity \cite[Remark~8]{MorelStable}. By naturality the stronger hypotheses on $f$ pass to $\B P_r\to\B G$. Apply the Stallings comparison \cite[Theorem~4.13]{Du} at stage $c+1$, since $\Gamma_{c+1}P_r=\gamma_{c+1}P_r=1$.
\end{proof}

\section{The commutator factors and second homology}\label{sec:finite}
Let $r\geqslant3$. As in Subsection~\ref{sec:comparison} put $d=2r$, $e=r-2$, $\rho=[-1]$ and $\sigma=\{-1\}$. Set $n=r+1$ and filter $C_2$ by
\[
 L^s=b_2(\eta^s K_{d+s})\quad(s\geqslant0).
\]
Thus $L^0=C_2$. In the Milnor--Witt pullback square the source of $L^s$ inside $K_d$ is $\mathbf I^{d+s}$ for $s>0$, where $\mathbf I$ is the fundamental ideal. The first step separates two sources of $2$-torsion.

\begin{theorem}\label{thm:descent}
Multiplication of symbols identifies the full second factor by the exact sequence
\[
 K_d\oplus K_{r+2}\xrightarrow{(1+\varepsilon^r,\ \rho^e)}
 K_d\xrightarrow{\,b_2\,}C_2\longrightarrow0 .
\]
The symbol brackets induce isomorphisms
\[
 C_2/L^1\simeq
 \begin{cases}
 \kk_d^{\operatorname{M}}/(2\kk_d^{\operatorname{M}}+\sigma^e \kk_{r+2}^{\operatorname{M}}) & r\text{ even},\\
 \kk_d^{\operatorname{M}}/\sigma^e \kk_{r+2}^{\operatorname{M}} & r\text{ odd},
 \end{cases}
 \qquad
 C_3\simeq\mathbf{k}_{3r}(3)\quad(r\text{ odd}).
\]
For odd $r$, the kernel of Proposition~\ref{prop:layers} has a canonical decomposition
\[
 J_r\simeq L^1\oplus\big(\kk_d^{\operatorname{M}}[2]/\sigma^e \kk_{r+2}^{\operatorname{M}}\big).
\]
Here $\kk_d^{\operatorname{M}}[2]=\ker(2\colon \kk_d^{\operatorname{M}}\to \kk_d^{\operatorname{M}})=\sigma \kk_{d-1}^{\operatorname{M}}$ and the second summand is the image of $\rho K_{d-1}$.
\end{theorem}

In particular, for $\sqrt{-1}\in k$ the quotient $C_2/L^1$ is $\mathbf{k}_d(2)$ in even weight, \emph{including} weight $6$. In odd weight it is $\kk_d^{\operatorname{M}}$ for $r\geqslant5$, since $\sigma^2=0$ integrally in this case. For $r=3$ it is $2\kk_6^{\operatorname{M}}$ by multiplication by $2$, over any $k$. In even weight with $\sqrt{-1}\in k$ the projection onto $\mathbf{k}_d(2)(F)$ is an isomorphism on fields with $I^{d+1}(F)=0$. Thus $P_r(F)$ has class $2$ exactly when $K_d^{\operatorname{M}}(F)/2\ne0$, since vanishing forces $I^d(F)=0$ by symbol generation and separatedness. In odd weight class $3$ is equivalent to $K_{3r}^{\operatorname{M}}(F)/3\ne0$ by Corollary~\ref{cor:stalks}.

We first treat the Milnor quotient in odd weight and the triple bracket. The full computation in both parities then uses second homology in Subsection~\ref{sec:relation-homology}.
\begin{lemma}\label{lem:odd-milnor}
For odd $r\geqslant3$ the assertions of Theorem~\ref{thm:descent} about $C_2/L^1$, $C_3$ and $J_r$ hold.
\end{lemma}

\subsection{Power operations in the required weights}
In these two subsections take $r$ odd, $a=n/2$ and $t=a-1$. We detect brackets over fields $F/k$. Write $\mu_\ell$ for the $\ell$-th roots of unity. For $\ell=2$ let $k_0$ be the prime field. For $\ell=3$ assume $3$ invertible and adjoin $\mu_3$ to the prime field to obtain $k_0$. Fix a primitive $\ell$-th root to identify twists. Let $Z_q(i)$, $B_q(i)$ and $E(i)$ represent $H^{i,q}(-;\Z)$, $H^{i,q}(-;\mathbb F_\ell)$ and $H^i(-)=H^i_{\text{\normalfont ét}}(-;\mathbb F_\ell)$, respectively. The first two theories are motivic and the third is \'etale. These are local infinite loop spaces. On derived sections $\pi_j$ lowers $i$ by $j$. Comparison $B_q(i)\to E(i)$, denoted by a bar, respects products and is an \'etale local equivalence for $i\geqslant q\geqslant0$. In particular multiplication by $\tau\in H^{0,1}(k_0;\mathbb F_\ell)$ given by the root becomes the identity on comparison. See \cite[Lectures~3, 5 and~10]{MVW} and \cite[\S3.3, \textup{(13)} and \textup{(15)}]{HKO}. On fields and split tori motivic cohomology vanishes in degrees above the weight, and comparison with finite coefficients is an isomorphism in degrees at most the weight, by \cite[VI, Theorem~4.1]{Weibel} and the splitting of the motive of $\Gm$.

\begin{lemma}\label{lem:cartan}
For the motivic Steenrod squares $\mathrm{Sq}^i$ and reduced powers $\mathrm P^i$, the universal class $x$ on $B_r(n)$ satisfies
\[
 \bar x^2=\sum_{j=0}^{n-2} c_j\,\sigma^j\,\overline{\mathrm{Sq}^{n-j}x}
 \quad(\ell=2),\qquad
 \bar x^3=\overline{\mathrm P^a x}\quad(\ell=3)
\]
for some $c_j\in\mathbb F_2$.
\end{lemma}
\begin{proof}
By comparison, $\tau^t\colon B_a(n)\to B_r(n)$ is an \'etale local equivalence. Thus we can test the identities after precomposition with this map. Write $x=\tau^t y$ after this substitution. Use the bistable operations, Cartan and the top power formula of \cite[Proposition~9.7 and Lemmas~9.8--9.9]{Voe}, cf.~\cite[\S3]{HKO}. Positive reduced powers of $\tau$ vanish, giving the claim at $3$.

At $2$, $\mathrm{Sq}^1\tau=\sigma$ by the coefficient sequence. After comparison Cartan makes
\[
 S(x)=\sum_{i\geqslant0}
 (\overline{\mathrm{Sq}^{2i}x}+b\,\overline{\mathrm{Sq}^{2i+1}x})z^i,
 \qquad b^2=z+\sigma zb,
\]
multiplicative. Since $S(\tau)=1+\sigma b$ and $(1+\sigma b)(1+\sigma b+\sigma^2 z)=1$, we get $S(y)=(1+\sigma b+\sigma^2 z)^t S(x)$. For $v=\sigma^2z$ write the prefactor as $A_t(v)+\sigma b B_t(v)$. Starting from $(1,0)$ the recursion is
$(A,B)\mapsto((1+v)A+vB,A+B)$.
The degrees are at most $t,t-1$, respectively, and $2t=n-2$. Taking the coefficient of $z^a$ in the part free of $b$ gives the formula since $\mathrm{Sq}^{2a}y=y^2$.
\end{proof}

Let $Q$ be the infinite loop space of the fibre of the indicated stable operations,
\[
 \begin{array}{ll}
 (\mathrm{Sq}^i)_{2\leqslant i\leqslant n}
   \colon B_r(n)\longrightarrow\displaystyle\prod_{i=2}^n
               B_{r+\lfloor i/2\rfloor}(n+i) &(\ell=2),\\
 \mathrm P^{n/2}\colon B_r(n)\longrightarrow B_{r+n}(3n) &(\ell=3).
 \end{array}
\]
Write $u\colon Q\to E(n)$ for the comparison of the bottom class. To nullify $u^\ell$ choose a pointed homotopy realising Lemma~\ref{lem:cartan} on $B_r(n)$ and then use the paths in the fibre. Over zero the resulting nullhomotopy is therefore the sum of the compared paths with coefficients $c_{n-i}\sigma^{n-i}$ at $2$, or the single compared path at $3$.

\begin{lemma}\label{lem:lift-tori}
The coordinate symbol lifts to $\pi_1\bigl(Q(\Gm^r)\bigr)$. Let $Q_0$ be the fibre of $Q\to B_r(n)$ over zero. Modulo $\im\pi_2(Q_0(F))$, $\pi_2(Q(F))$ is generated by evaluations from $\pi_2\bigl(Q(\Gm^{r-1})\bigr)$ over $k_0$. Only the factors with $\ell=2$ and $i\leqslant4$ can contribute to $\pi_2(Q_0(F))$.
\end{lemma}
\begin{proof}
For $\pi_1$ the target degrees exceed the weights. For $\pi_2$ the bottom classes are sums of $\tau$ times products of $r-1$ units by norm residue. Lift each on the coordinate torus. The only possible obstruction is $\mathrm{Sq}^2(\tau y)$ for such a product $y$. It vanishes by Cartan since $\mathrm{Sq}^2\tau=0$, $\mathrm{Sq}^1 y=0$ by the integral lift, and $\mathrm{Sq}^2 y=0$ by weight. For $\pi_2 Q_0$ subtract $3$ from the target degrees. At $2$ this leaves a possible contribution only if $i-\lfloor i/2\rfloor\leqslant2$. At $3$ we have $3n-3>r+n$.
\end{proof}

Let $U$ be a split torus over $k_0$ and $z$ the coordinate on a further factor $\Gm$. Localisation at $z=0$ in $U\times\A^1$, purity and homotopy invariance give
\[ H^j(U\times\Gm)=H^j(U)\oplus\{z\}\cup H^{j-1}(U). \]
Indeed, evaluation at $z=1$ splits pullback, and cup product with the Kummer class $\{z\}$ \cite[Tag~03PK]{Stacks} splits the residue at zero, normalised by $\partial_0\{z\}=1$. Iteration gives a basis over $H^*(k_0)$ consisting of the square-free coordinate products on $\Gm^b$. At $2$ we have $\{z\}^2=\sigma\cup\{z\}$, since $-z$ is the norm of $u$ on the cover $u^2=z$ and hence $\{z\}\cup\{-z\}=0$ by the projection formula.

At $3$ we have $H^j(\Gm^b)=0$ for $j>b+2$ since $\operatorname{cd}_3 k_0\leqslant2$. At $2$ each factor of $k_0[t]/(t^2+1)$ has cohomological dimension at most $2$. These bounds follow from procyclicity for finite fields and \cite[I, Theorem~4.10\textup{(c)}]{MilneADT} for number fields. Thus $\sigma\cup-$ is surjective on the base from degree $2$ onwards by \eqref{eq:shapiro}. Every class of degree $j\geqslant b+2$ on the torus is therefore divisible by $\sigma^{j-b-2}$.

\subsection{Spaces detecting the brackets}\label{sec:detectors}
We take derived sections of pointed local spaces and work with ordinary spheres and tori. Use $\ell=3$ for triple brackets and $\ell=2$ for double brackets. Thus $H^j(F)$ is Galois cohomology with $\mathbb F_\ell$ coefficients and $\pi_i(E(a)(U))=H^{a-i}(U)$ for $0\leqslant i\leqslant a$. The split tori $\Gm^b$ are over $k_0$.

We use the following observation here and in Section~\ref{sec:hopf}. For $D=\fib(z\colon X\to T)$ with $T$ an infinite loop space, $\operatorname{coker}(\pi_2 X\to\pi_2 T)$ embeds centrally in $\pi_1D$ by the action of $\Omega T$. Suppose a map $S^1\vee S^j\to D$, $j=1,2$, projects to a map extending over $S^1\times S^j$ in $X$. Applying $z$ to the extension with the prescribed trivialisations on the axes gives a class in $\pi_{j+1}T$. Its boundary in $\pi_jD$ is the attaching class up to orientation. Indeed contract the extension on the top disc. The boundary lift becomes a map to $\Omega T$ represented by gluing the disc to the given nullhomotopies. The relative class is detected by its absolute image since the axes split off after suspension. For $j=1$ the attaching class is the commutator, and for $j=2$ it is the action difference, as seen from the two ends of a lifted cell in the universal cover of $S^1\vee S^2$.

\emph{Triple brackets at $3$.} Take
\[
 X=\fib(u^2\colon Q\to E(2n)),\qquad T=E(3n-1).
\]
Let $z$ compare the chosen nullhomotopy of $u^3$ with $u$ times the tautological path killing $u^2$. Translating the path by $w\in E(2n-1)$ adds $uw$ to $z$. Since suspension classes square to zero, $\pi_2(X(U))\to\pi_2(Q(U))$ is onto. The restriction of $z$ to the fibre is zero. The torus bound at $3$ gives
\[
 \pi_2\bigl(T(\Gm^{r-1})\bigr)=H^{3r}(\Gm^{r-1})=0,\qquad
 \pi_1\bigl(T(\Gm^r)\bigr)=H^{3r+1}(\Gm^r)=0.
\]
By Lemma~\ref{lem:lift-tori}, generators of $\pi_2 Q(F)$ lift to $X$ on the coordinate torus. The first vanishing kills their lifts under $z_*$, and any two lifts differ by a fibre class. Hence $z_*=0$ on $\pi_2(X(F))$. The coordinate loop lifts to $X$ since its square vanishes, then to $D$ by the second vanishing.

\emph{Double brackets in odd weight at $2$.} Take
\[
 X=Z_r(n)\times_{B_r(n)} Q,\qquad
 T=\fib\big(Z_d(2n)\to E(2n)\big).
\]
Integral squaring and the chosen nullhomotopy of its reduction define $z\colon X\to T$. Compare products on the smash before taking the diagonal. For $d=2r$ we obtain
\[
 \pi_1(T(F))=0,\qquad \pi_2(T(F))\cong H^{d,d}(F;\Z)\cong K_d^{\operatorname{M}}(F).
\]
Indeed $K_d^{\operatorname{M}}(F)\to H^d(F)\cong K_d^{\operatorname{M}}(F)/2$ is surjective and $H^{d+1,d}(F;\Z)=0$. For $\pi_2$ replace $E(2n)$ by $B_d(2n)$ by comparison in degrees $d-1,d$. The coefficient triangle identifies the fibre with $Z_d(2n)$ and the projection with multiplication by $2$. The boundary $H^{d-1}(F)\to K_d^{\operatorname{M}}(F)$ is the integral Bockstein. For any $j\geqslant1$ the group $H^{j-1,j}(F;\mathbb F_2)$ is generated by $\tau$ times reduced integral symbols. Since $\tau$ has boundary $-1\in F^\times$, the integral Bockstein has image $K_j^{\operatorname{M}}(F)[2]=\{-1\}\cdot K_{j-1}^{\operatorname{M}}(F)$.

\begin{lemma}\label{lem:top-survives}
For this integral target, $z_*\pi_2(X(F))\subseteq\sigma^e K_{d-e}^{\operatorname{M}}(F)$.
\end{lemma}
\begin{proof}
On a $2$-sphere the integral square has a nullhomotopy from the reduced diagonal. After reduction compare it with the chosen path on $Q$. This difference gives a natural homomorphism
\[
 \pi_2(Q(U))\longrightarrow H^{2n-3}(U)
\]
on tests $U$, whose composite with the boundary on fields is $z_*$ after projection from $X$. Indeed the diagonal nullhomotopy works already on the compared bottom class. It commutes with product comparison by the choice on the smash, and with the path identifying the two bottom classes in $X$. It respects addition by pinching to a wedge of two $2$-spheres. The two nullhomotopies after pinch agree up to homotopy since the smash of the wedge with itself is $3$-connected.

For a generator from $\Gm^{r-1}$ the torus bound gives the exponent $(2n-3)-(r-1)-2=r-2$ of $\sigma$. On the fibre the diagonal path is constant, and only the terms $i=2,3,4$ can occur. Their coefficients contain $\sigma^{n-i}$, hence $\sigma^{r-3}$. On fields the integral boundary sends $\sigma^j\bar y$ to $\sigma^{j+1}y$ for integral symbols $y$, by the Bockstein calculation above. Thus even the fibre terms acquire the required $e=r-2$ factors.
\end{proof}

\subsection{Cup powers at the characteristic}
To detect the triple bracket in characteristic $3$ we need cup cubes below the Chow diagonal. We derive their vanishing from the computation of motivic Eilenberg--Mac Lane spaces by Bachmann and Hopkins \cite{BH}. In this subsection write $\mathcal H_q=\mathbf{k}_q(p)$ for $p=\operatorname{char}k>2$.

\begin{proposition}\label{prop:below}
Suppose $k$ is perfect of odd characteristic $p$. For any motivic space $V$ and $q>0$,
\[
 x^p=0\qquad\big(x\in H^{i,q}(V;\mathbb F_p),\ i<2q\big).
\]
\end{proposition}
\begin{proof}
By Geisser--Levine \cite[Theorems~1.1 and~8.3]{GL}, the mod $p$ motivic complex satisfies $\mathbb F_p(q)\simeq\mathcal H_q[-q]$. Indeed Nisnevich sheafification is exact and the symbol map identifies the sole cohomology sheaf on fields, hence by unramifiedness. Thus
$H^{i,q}(V;\mathbb F_p)=H^{i-q}_{\Nis}(V;\mathcal H_q)$,
with products given by symbol multiplication up to the shift sign. Tensoring over $\mathbb F_p$ is exact, so the unshifted product maps are determined in the heart. We may assume $q\leqslant i<2q$.

\emph{Vanishing on the classifying space.}
For $U=K(\mathcal H_q,q)=K(\mathbb F_p(q),2q)$ we claim that $H^{b,c}(U;\mathbb F_p)=0$ for $b<2c$. Let $A=H\mathbb F_p$ be the motivic cohomology spectrum and $A[X]=A\wedge\Sigma^\infty X_+$, using $\PP^1$-suspension spectra. In the Chow grading of \cite[\S2.2.1]{BH}, cellular $A$-modules over our perfect field are weight-graded complexes of $\mathbb F_p$-vector spaces, with $\Sigma^{2a,a}A$ in chain degree zero and weight $a$. It suffices to show that $A[U]$ is cellular and connective, since the target has chain degree $b-2c<0$.

Set $U_0=K(\Z_{(p)}(q),2q)$. Write $D_q^\odot$ for the $q$-th extended power in the category of normed Hopf algebras with tensor product $\odot$ \cite[\textup{(3.4)} and Proposition~5.14]{BH}. It sends $E$ to the colimit of $f_\sharp N_u(E|_X)$ over smooth $f\colon Y\to\operatorname{Spec}k$ and finite \'etale $u\colon X\to Y$ of degree $q$, where $N_u$ is the norm and $f_\sharp$ is left adjoint to $f^*$. The fully faithful comparison of \cite[Lemma~5.37]{BH} sends $D_q^\odot$ to the derived symmetric power $L\mathrm{Sym}^{\odot}_q$. Thus \cite[Corollary~6.45]{BH} gives $A[U_0]\simeq D_q^\odot A[\PP^\infty]$. Indeed $K(\Z_{(p)}(1),2)$ is obtained from $\PP^\infty$ by inverting powers $m$ prime to $p$. By the projective bundle formula these act by $m^a$ in weight $a$ on $A$-homology.

By \cite[\S5.3.2 and Example~5.30]{BH}, $A[\PP^\infty]$ is the cofibre of Frobenius $W(p)\to W(1)$, where $W(n)$ is the $p$-typical Witt Hopf algebra $\mathbb F_p[x_0,x_1,\ldots]$ with $x_i$ of weight $p^i n$. The bar terms $W(1)\oplus W(p)^{\oplus j}$ lie in the additive category $\mathrm{Hopf}^{\mathrm{bp}}_{\mathbb F_p}$ of bipolynomial Hopf algebras. Both the algebra and its graded dual are polynomial with finitely many generators in each degree \cite[Definition~5.18 and Remark~5.23]{BH}. The underlying cellular modules lie in Chow degree zero. By \cite[Lemma~5.24 and its proof]{BH}, $D_q^\odot$ preserves this category and sifted colimits. Applying it termwise gives a connective cellular realisation, computed on underlying modules via normed algebras \cite[Lemma~3.18 and proof of Proposition~5.11\textup{(3)}]{BH}.

By field vanishing $K(\Z_{(p)}(q),2q+1)$ is connected, hence is $\B U_0$. The coefficient triangle gives $U\simeq\fib([p]\colon\B U_0\to\B U_0)$, where $[p]$ is multiplication by $p$. Looping $[p]$ gives multiplication by $p$ on $U_0$, so the fibre is the homotopy quotient for the action $a\cdot b=pa+b$. Applying $A[-]$ to its bar construction gives a realisation of connective cellular modules $A[U_0]^{\otimes_A(j+1)}$, as required.

\emph{Desuspending the class.}
Let $C$ be cyclic of order $p$. For a pointed Nisnevich space $W$ and a reduced class $f\in\tilde H^j_{\Nis}(W;\mathcal H_q)$ form the equivariant cup power in the derived category with coherent $C$-action
\[
 C_*(W)\longrightarrow
 C_*(W)^{\otimes p}
 \xrightarrow{f^{\otimes p}} (\mathcal H_q[j])^{\otimes p}
 \longrightarrow \mathcal H_{pq}[pj].
\]
Here $C_*$ denotes reduced normalised $\mathbb F_p$-chains. The shuffle equivalence makes chains symmetric monoidal. A $p$-cycle is even, so both the shift and the Milnor grading give sign $+1$ in the multiplication. Tensor products over $\mathbb F_p$ are exact. With trivial outer actions the periodic resolution gives a class in $\bigoplus_{a=0}^{pj}H^a(\B C;\mathbb F_p)\otimes\tilde H^{pj-a}_{\Nis}(W;\mathcal H_{pq})$. Here the first factor is group cohomology. Both differentials, $g-1$ and $1+g+\cdots+g^{p-1}$ for a generator $g$ of $C$, act by zero on the trivial target. Negative sheaf degrees do not contribute. The component at $a=0$ is $f^p$ up to sign.

For $t>0$ the reduced diagonal $S^t\to(S^t)^{\wedge p}$ induces $\mathbb F_p[t]\to\mathbb F_p[pt]$ in the derived category of $\mathbb F_p[C]$-modules since $C$ preserves orientation. Its class $\delta_t\in H^{(p-1)t}(\B C;\mathbb F_p)$ is nonzero. Indeed, model $S^t$ by $\Delta^t/\partial\Delta^t$. The diagonal identifies $S^t$ with the fixed simplicial subset of $(S^t)^{\wedge p}$. Collapsing it leaves free orbits off the base point since $p$ is prime. The cone is thus represented by the reduced chains of this quotient, a bounded complex of free $\mathbb F_p[C]$-modules. If $\delta_t=0$, this perfect complex would have $\mathbb F_p[t+1]$ as a summand, impossible since the periodic resolution gives nonzero self-extensions of $\mathbb F_p$ in every degree.

Put $W=V_+$ and $t=2q-i>0$. The suspension $\Sigma_s^t x$ has sheaf degree $q$, hence gives a map $\Sigma_s^t W\to U$. In group degree $(p-1)t$ the universal cup power vanishes by the claim in bidegree $(2pq-(p-1)t,pq)$. The diagonal of $S^t\wedge W$ is the smash of the two diagonals up to permutation. Under the shuffle equivalence the external product composes the two sphere and space maps by tensor product, hence multiplies their group cohomology classes. The sphere contributes $\delta_t$ in degree $(p-1)t$, so only group degree zero for $W$ contributes here. Pullback gives $\delta_t\otimes\Sigma_s^t(x^p)=0$ up to sign. As $\delta_t\ne0$, suspension gives $x^p=0$.
\end{proof}

The strict inequality is sharp. On $\PP^{pq}$ the $q$-th power of the hyperplane class has nonzero $p$-th power in $H^{2pq,pq}(-;\mathbb F_p)$ by the projective bundle formula.

\emph{Triple brackets at $p=3$.}
Let $Q=K(\mathcal H_r,1)$ and write $u$ for its universal class. Set $X=\fib(u^2\colon Q\to K(\mathcal H_{2r},2))$. Proposition~\ref{prop:below} with $i=r+1$ nullifies $u^3$ as a map to $K(\mathcal H_{3r},3)$. Comparing with the path from $X$ gives $z\colon X\to K(\mathcal H_{3r},2)$ with the same translation rule as above. Now $\hpi_2^{\A^1}(X)=0$ by the fibre sequence, so we get a central inclusion of $\mathcal H_{3r}$ in $\hpi_1^{\A^1}(\fib z)$. All spaces are local by strictness, and the projections on fundamental sheaves to $\mathcal H_r$ are surjective. Lift the unit symbol by Lemma~\ref{lem:sphere}. In the square, interchanging the factors gives two minus signs, one from the circles and one from the odd Milnor weight $r$. The mixed term is therefore $2xy$, and translation gives $2xyz$ up to sign. Since $2$ is a unit modulo $3$, this gives the inverse to the triple bracket up to a unit, also in characteristic $3$.

\begin{proof}[Proof of Lemma~\ref{lem:odd-milnor}]
For the triple target with $3$ invertible, lift the coordinate loop as above and make it reduced. Successively divide by the pullback of its restriction to each face. Equivalently take successive split fibres for evaluation at $1$. This preserves the bottom symbol and gives a map $Y_r\to D$. For the integral target the integral coordinate symbol and the lift of its reduction to $Q$ give a class in $\pi_1\bigl(X(\Gm^r)\bigr)$. Normalise it in the same way. Since $\hpi_1^{\A^1}(T)=0$ by the field calculation and unramifiedness, Lemma~\ref{lem:sphere} lifts the resulting homomorphism from $P_r$ through $\hpi_1^{\A^1}(D)$. One may take connected covers throughout when applying that lemma.

For $3$ invertible, extend two projected loops by addition in $Q$. Since $n$ is even the cross term of the square is twice the product of their bottom classes. Thus the first bracket in $\pi_1 X$ comes from this class in the path fibre. Extend it and a third loop over the product of circles by translating the path of the latter. The translation rule for $z$ gives twice the product of all three classes in $H^{3r}(F)$, up to sign. This detects sums by the central injection. Norm residue and Proposition~\ref{prop:layers} give the isomorphism on fields, hence on sheaves. If a primitive cube root is missing, apply the construction over $k'=k(\mu_3)$ and evaluate on $U_{k'}$ for each $U$ over $k$. This still defines a local target since base change preserves Nisnevich covers and the affine line. Restriction modulo $3$ is injective by the degree formula \cite[Rules R2b--R2d]{Rost}.

The preceding construction at the characteristic proves the remaining triple case. For double brackets the coefficient triangle and comparison give a map $\kk_d^{\operatorname M}\to\hpi_2^{\A^1}(T)$, an isomorphism by the field calculation and strictness. The composite from $\hpi_2^{\A^1}(X)$ to $\kk_d^{\operatorname M}/\sigma^e\kk_{d-e}^{\operatorname M}$ vanishes on fields by Lemma~\ref{lem:top-survives}, hence everywhere. Since $\hpi_1^{\A^1}(X)$ is abelian, commutators in $\hpi_1^{\A^1}(D)$ land in the central cokernel of $z_*$ on second homotopy sheaves. Thus $C_2$ maps into that cokernel and hence to the Milnor quotient. Projecting $T$ to $Z_d(2n)$ doubles the output, and the integral square has mixed term twice the product. To cancel $2$ without losing torsion, take the composite
\[
 K_d\xrightarrow{b_2} C_2\longrightarrow \kk_d^{\operatorname{M}}/\sigma^e \kk_{d-e}^{\operatorname{M}}.
\]
Contract $d$ times. The denominator disappears because $d-e<d$, and the target becomes $\underline{\Z}$. On the unit the mixed term gives $2$ up to orientation after doubling, so the original value is $\pm1$. This determines the map by the free symbol property. After fixing the sign the composite is Milnor reduction modulo $\sigma^e$, so the detector kills $L^1$. Conversely $b_2$ modulo $L^1$ factors through this Milnor quotient since $b_2$ kills $\rho^e K_{d-e}$. The two induced maps are inverse by surjectivity of $b_2$.

Finally the image of $\rho K_{d-1}$ under $b_2$ projects onto the kernel of doubling from the Milnor quotient to $2\kk_d^{\operatorname M}$, by the Bockstein calculation above. It projects injectively. Indeed subtracting a lift of the denominator leaves an element with zero Milnor component and Witt component in $2W\cap I^{d+1}=2I^d$ by \eqref{eq:saturate}. Such pairs are exactly $(1+\varepsilon)K_d=(2-h)K_d$, killed by $b_2$. This splits off the asserted summand of $J_r$ with complement $L^1$.
\end{proof}

\subsection{The relations seen by second homology}\label{sec:relation-homology}
We now determine the kernel of the second bracket, including its Witt part. Throughout this subsection $r\geqslant3$. Set
\[
 \mathcal L_r=\frac{K_d}{(1+\varepsilon^r)K_d+\rho^r K_r},
 \qquad
 \mathcal C_r=\frac{K_d}{(1+\varepsilon^r)K_d+\rho^e K_{r+2}},
 \qquad \mathcal T_r=\mathcal C_r/2 .
\]
Alternation kills brackets with all $r$ entries in common. Commutation in the image of $K_2$ requires only $r-2$ common entries. Proposition~\ref{prop:layers} gives epimorphisms $\mathcal L_r\to\mathcal C_r\to C_2$.

Write $\mathcal P_s=\hh_2^{\A^1}(Y_s)$ and $\mathcal P_s^{(2)}=\hh_2^{\A^1}(Y_s;\mathbb F_2)$. We use reduced chains without transfers. For coefficients $\mathbb F_2$ we take the cone of multiplication by $2$ on integral chains. This commutes with localisation. In positive degrees there is no distinction between reduced and unreduced homology of these connected spaces.

\begin{lemma}\label{lem:via-alt}
There is an exact sequence
\[
 \mathcal P_r\longrightarrow
 \hh_2^{\A^1}(\B K_r)\simeq\mathcal L_r
 \xrightarrow{\,b_2\,} C_2\longrightarrow0.
\]
The symbol $Y_r\to\B K_r$ induces the first map.
\end{lemma}
\begin{proof}
Computing on stalks gives $H_2(\B K_r)=\bigwedge_{\Z}^2 K_r$, the exterior square in Nisnevich abelian sheaves. Since $K_r$ is strict, the truncation argument of Subsection~\ref{sec:extensions} identifies $\hh_2^{\A^1}(\B K_r)$ as its universal strict recipient. A bilinear pairing into a strict sheaf factors uniquely through multiplication $K_r\times K_r\to K_d$. Indeed, restrict to $T_d$ and use the free symbol property, then use local generation in each variable. Interchanging the blocks acts by $\varepsilon^{r^2}=\varepsilon^r$. After imposing skew symmetry the diagonal is additive and on pure symbols $x$ we have $x^2=\rho^r x$, since $\varepsilon\rho=\rho$. This gives precisely $\mathcal L_r$. The separate check on the diagonal is necessary as in \cite[Theorem~9.7]{Du}.

Take $Q=K_r$ in Remark~\ref{rem:relgroup}. The cokernel of the first map is $D_{t_1}$, identified with $C_2$ by Theorem~\ref{thm:central}. With the orientation of the cone chosen there, the torus class $x\wedge y$ is represented by $(0,[x\mid y]-[y\mid x])$ in $R_{t_1}$. By the multiplication in $W_{t_1}$ this is the commutator of lifts. Thus the quotient map is $b_2$.
\end{proof}

A sum may lift integrally even when its summands do not, so we work modulo $2$.

\begin{lemma}\label{lem:quadratic}
There is a homomorphism $\Psi_r\colon\mathcal P_r^{(2)}\to\mathcal T_r$ whose restriction along coefficient reduction is $\mathcal P_r\to\mathcal L_r\to\mathcal T_r$. It kills the image of $\mathcal P_2^{(2)}$ under appending any $e$ units.
\end{lemma}
\begin{proof}
Multiplication defines a symmetric alternating pairing $b$ from two copies of $V=K_r/2$ to $\mathcal T_r$. Give $V\times\mathcal T_r$ the sum
\[
        (v,t)+(v',t')=(v+v',t+t'+b(v,v')).
\]
This is an abelian strong group of exponent two, hence strict. Sending a pure symbol to its reduction with zero second component extends uniquely to a homomorphism from $K_r$ by freeness. It factors through $V$ and gives a function $q$ with
\[
          q(v+v')=q(v)+q(v')+b(v,v').
\]
For fixed $e$ units, multiplication by their symbol gives $K_2/2\to V$. On this image $b$ vanishes by the repeated entries, so $q$ is additive there and zero on the generators.

For an $\mathbb F_2$-vector space $V$, the group $H_2(\B V;\mathbb F_2)$ represents such quadratic functions. In fact let $u(v)$ be the image of the degree-two generator for the cyclic group of order two under $1\mapsto v$. By the diagonal of this cyclic group and the K\"unneth formula, $u(v+v')-u(v)-u(v')$ is the torus class of $v,v'$. The classes $u$ on a basis and the tori on distinct basis vectors form a basis, first in finite dimension and then by filtered colimits. This proves the assertion naturally, independently of the basis.

Consequently $q$ defines a map from ordinary second homology of $\B V$ with these coefficients to $\mathcal T_r$, taking torus classes to $b$. The truncation below degree two of the reduced chains is $V[1]$, already local. Hence the map extends uniquely to second $\A^1$-homology by the same truncation argument. Pull it back along $Y_r\to\B K_r\to\B V$ to obtain $\Psi_r$. On integral homology the claimed agreement follows by testing on $\bigwedge_{\Z}^2 K_r$.

Put $U=\Gm^e$ and let $C,D$ be the reduced mod $2$ chains of $\B(K_2/2),\B V$. Multiplication by the universal symbol on $U$ induces $\Z[U]\otimes C\to D$, hence
$\Z[U]\otimes\Loc C\to\Loc D$
since tensoring with $\Z[U]$ is exact and preserves local equivalences by the generating projections. Taking $H_2$, composing with the map defined by $q$ and using adjunction gives a map from $H_2(\Loc C)$ to
\[
 \underline{\Hom}_{\mathrm{Set}}(U,\mathcal T_r)\simeq
 \bigoplus_{j=0}^e ((\mathcal T_r)_{-j})^{\oplus\binom ej},
\]
by splitting at $1$ in each variable. It vanishes on $H_2(C)$ by the calculation of $q$, hence on $H_2(\Loc C)$ by strictness of the target. Pull back along $Y_2\to\B(K_2/2)$ and evaluate at the given units. This computes the required composite since appending units multiplies symbols.
\end{proof}

Write $\mathcal H^{i,s}(R)$ for the Nisnevich sheaf of motivic cohomology with coefficients in $R$, omitting $R=\Z$. For $s\geqslant2$ passage to chains with transfers gives
\[
 c_s\colon\mathcal P_s\longrightarrow\mathcal H^{s-1,s},\qquad
 c_s^{(2)}\colon\mathcal P_s^{(2)}\longrightarrow
                     \mathcal H^{s-1,s}(\mathbb F_2).
\]
Indeed the reduced motive of $Y_s$ is $\Z(s)[s+1]$. The maps respect coefficient sequences and appending units, which on the right means multiplication by their Milnor classes. In degree one the comparison is Milnor reduction $K_s\to\kk_s^{\operatorname M}$, as is seen on symbols. Let $p$ be the exponential characteristic, equal to $1$ in characteristic zero.

\begin{lemma}\label{lem:weight-two-generates}
After inverting $p$ the maps $c_s$ are epic. For $s\geqslant3$ their kernels on fields are contained in the subgroup generated by appending $s-2$ units to classes of $\mathcal P_2[1/p]$.
\end{lemma}
\begin{proof}
Set $X_s=\Loc\Sigma_s^2Y_s=S^{s+3,s}$. There is a natural epimorphism
\[
        \hpi_4^{\A^1}(X_s)\longrightarrow
              \hh_4^{\A^1}(X_s)=\mathcal P_s .
\]
Indeed $X_s$ is $2$-connected. At a stalk $\pi_4\to H_4$ is onto by relative Hurewicz for the third Postnikov map, since $H_4(K(A,3);\Z)=0$. For the latter fact start from a Moore space built from a free presentation of $A$ in dimensions three and four, and attach cells of dimension at least five. Reduced homology below degree four is $K_s$ in degree three only. By the truncation argument of Subsection~\ref{sec:extensions}, fourth $\A^1$-homology is universal for maps from ordinary fourth homology to strict sheaves. Thus the displayed map has zero cokernel.

Write $\mathbf1$ for the motivic sphere spectrum and $\hpi^s_{a,b}$ for stable homotopy sheaves in bidegree $(a,b)$. The stabilisation map
\[
    \hpi_4^{\A^1}(X_s)[1/p]\longrightarrow
        \hpi^s_{1-s,-s}(\mathbf1)[1/p]
\]
is epic for $s=2$ and an isomorphism for $s\geqslant3$. Let $X$ be the telescope of multiplication by $p$ on $X_s$. It is $2$-connected and weakly $S^{s+3,s}$-cellular since $S^{s+3,s}$-nullification kills each stage and preserves pointed colimits \cite[Definition~3.1.3\textup{(2)}]{ABHstab}. Its simplicial suspension spectrum is $p$-inverted, so its homotopy sheaves are uniquely $p$-divisible \cite[Proposition~2.2.17]{ABHstab}. Simplicial Freudenthal \cite[Theorem~3.7]{ABH} gives $\hpi_4^{\A^1}(X)=\hpi_4^{\A^1}(X_s)[1/p]$ since degree four is already stable for simplicial suspension.

By \cite[Theorems~6.3.1 and~6.3.3]{ABHstab} the fibre of $X\to\Omega^\infty_{\PP^1}\Sigma^\infty_{\PP^1}X$ is weakly $S^{b,2s}$-cellular, where $b=\min(2s+5,3s+2)$. It is connected by stable connectivity of the target, hence $(b-2s-1)$-connected by \cite[Lemma~3.1.19]{ABHstab}. The connectivity bound is $\min(s+1,4)$. The exact sequence on $\hpi_4$ therefore gives a surjection at $s=2$ and an isomorphism for $s\geqslant3$.
 
On $\hpi_4^{\A^1}(X_s)$ the map to $\mathcal H^{s-1,s}$ is induced after stabilisation by the unit $\mathbf1\to\mathrm H\Z$ of integral motivic cohomology. Both maps evaluate the suspended fundamental class on a representative. On fields, after inverting $p$, R{\"o}ndigs gives the exact sequence
\[
 \hpi^s_{1-s,-s}(f_1\mathbf1)\longrightarrow
 \hpi^s_{1-s,-s}(\mathbf1)\longrightarrow\mathcal H^{s-1,s}\longrightarrow0
\]
and generators $\nu K_{s+2}$ and $\eta_{\mathrm{top}}K_s$ of the first term \cite[Theorem~2.5 and the subsequent exact sequence]{RonMoore}. Here $f_j$ denotes the $j$-th effective cover, $\nu$ the stable Hopf class and $\eta_{\mathrm{top}}$ the simplicial Hopf class. Only the image of the first arrow is needed. This proves surjectivity of $c_s[1/p]$, since fields detect exactness of strict sheaves.

For $s\geqslant3$ lift a class of $\ker c_s$ on a field to $\hpi_4^{\A^1}(X_s)[1/p]$. Its stabilisation is a sum of the indicated products. In each symbol product group the first four units with $\nu$ or the first two with $\eta_{\mathrm{top}}$. The resulting class in $\hpi^s_{-1,-2}(\mathbf1)[1/p]$ lifts at $s=2$ by surjectivity. Append the remaining $s-2$ units and sum. This operation commutes with stabilisation and Hurewicz by smashing representatives with the same unit coordinates. The resulting class has the same stabilisation as the chosen lift, hence equals it by injectivity at $s\geqslant3$. Applying Hurewicz gives the assertion.
\end{proof}

\begin{proposition}\label{prop:mod-two}
On every field, $\mathcal P_r^{(2)}$ is generated by appending $e=r-2$ units to $\mathcal P_2^{(2)}$. In particular the composite $\mathcal P_r\to\mathcal T_r$ is zero.
\end{proposition}
\begin{proof}
Inverting $p$ makes no difference to mod $2$ homology. Work over a field $F$ and take $w\in\mathcal P_r^{(2)}(F)$. Write
\[
        c_r^{(2)}(w)=\tau x,\qquad x\in\mathbf k_{r-1}(2)(F).
\]
The integral Bockstein $\beta\colon\mathcal P_r^{(2)}\to K_r$ gives $\beta w\in K_r(F)[2]$. Its Milnor component is $\sigma\widetilde x$ for an integral lift of $x$, since the integral Bockstein of $\tau$ is $\sigma$. By the pullback square the leading Witt class of $\beta w$ is $\sigma x$. Since doubling induces multiplication by $\sigma$ on the associated graded, $\sigma^2x=0$.

\emph{Lifting the Milnor component.}
By Lemma~\ref{lem:ann} write $x=\sum_i\{a_i\}y_i$ with $y_i$ products of $e$ units and $a_i$ represented by the four-square form $q=\langle1,1,1,1\rangle$, $q(v)=\sum_{j=1}^4 v_j^2$. We have $2\rho[a_i]=0$. The Milnor component vanishes since $2\sigma=0$. The Witt component is, up to sign, $q\otimes\langle1,-a_i\rangle$. This Pfister form is isotropic since $q$ represents $a_i$, hence hyperbolic. Choose $w_i\in\mathcal P_2^{(2)}(F)$ with
\[
             \beta w_i=\rho[a_i],\qquad c_2^{(2)}(w_i)=\tau\{a_i\}.
\]
Indeed the coefficient sequence supplies a lift for the first condition. The error in the second has zero integral Bockstein, so is an integral reduction. Subtract the reduction of a lift under $c_2$ by Lemma~\ref{lem:weight-two-generates}. Subtracting the products of $w_i$ with the units of $y_i$ from $w$ leaves a class with zero comparison and Bockstein in $I^{r+1}(F)$.

\emph{Lifting the Witt component.}
By Lemma~\ref{lem:ann} we have $I^{r+1}(F)[2]=I^3(F)[2]\cdot I^e(F)$. Expand the last factor into products of $e$ one-fold Pfister forms. View these $I^3$ classes in $K_2$ and lift them to mod $2$ homology of $Y_2$ with zero comparison, as above. After subtracting their products we have a class with both Bockstein and comparison zero. It lifts to $z\in\mathcal P_r(F)[1/p]$ with $c_r(z)$ divisible by two. Choose $z'\in\mathcal P_r(F)[1/p]$ with $2c_r(z')=c_r(z)$ and subtract $2z'$. The result lies in $\ker c_r$ with the prescribed reduction, so Lemma~\ref{lem:weight-two-generates} finishes the generation argument. Lemma~\ref{lem:quadratic} and unramifiedness give the last assertion.
\end{proof}

\begin{proof}[Proof of Theorem~\ref{thm:descent}]
By Lemma~\ref{lem:via-alt} and Proposition~\ref{prop:mod-two}, $\ker(\mathcal C_r\to C_2)=\im(\mathcal P_r\to\mathcal C_r)\subseteq 2\mathcal C_r$, zero for even $r$.

For odd $r$, suppose $2x\in K_d$ maps to zero in $C_2$. Then $2\bar x=\sigma^e\bar y$ in Milnor theory for some $y\in K_{r+2}$ by Lemma~\ref{lem:odd-milnor}. Thus $2x-\rho^e y$ has zero Milnor component and Witt component in $2W\cap I^{d+1}=2I^d$ by \eqref{eq:saturate}. Hence $2x-\rho^e y\in(1+\varepsilon)K_d$, so $2x$ vanishes in $\mathcal C_r$. Setting $\eta=0$ gives the Milnor quotients. Lemma~\ref{lem:odd-milnor} gives the remaining assertions.
\end{proof}

\begin{corollary}\label{cor:visible}
The image of $\mathcal P_r\to\mathcal L_r$ is precisely the image of $\rho^e K_{r+2}$. Equivalently an alternating pairing on $K_r$ with strict target is the commutator pairing of a central extension if and only if it vanishes on symbols with $r-2$ common entries.
\end{corollary}
\begin{proof}
Apply Lemma~\ref{lem:via-alt} and Theorem~\ref{thm:descent}. A central extension by a strict sheaf is strong. By Lemma~\ref{lem:sphere} the symbol lifts through it, so the pairing factors through $C_2$. Conversely push out $P_r/\gamma_3P_r$ along the induced map on $C_2$. Proposition~\ref{prop:layers} identifies the common-entry condition.
\end{proof}

\subsection{Exactly when a contraction is abelian}
We need the following divisibility in Milnor--Witt theory. It will also apply to the splitting problem in weight $2$.

\begin{lemma}\label{lem:rho}
Over a field $F/k$, $\rho^a\in 2K_a(F)$ for $a\geqslant1$ if and only if $-1$ is a sum of $2^{a-1}$ squares. For $a\geqslant2$ and $u\in F^\times$, $\rho^a[u]\in 2K_{a+1}(F)$ if and only if $u$ is a sum of $2^a$ squares.
\end{lemma}
\begin{proof}
Necessity follows already after Milnor reduction. The Pfister form lies one step deeper in the fundamental ideal filtration, hence is hyperbolic by Arason--Pfister \cite{AP}. Apply the Pfister value criterion \cite{Lam}.

If $-1=x^2$, then $\rho=h[x]=2[x]$. If $-1=x^2+y^2$ with $xy\ne0$, Steinberg gives $0=[-x^2][-y^2]=\rho^2+2h[x][y]$. For nonzero $v=x^2+y^2$ with $xy\ne0$ it also gives
\[
 \rho[v]=-h[x/y][v/y^2]\equiv-h[x/y][v]\pmod2
\]
by applying it to $-(x/y)^2$ and using $h\rho=0$, $h^2=2h$. For $v$ a square $\rho[v]=0$.

Now take $u=s+t$ with $s,t$ nonzero sums of $2^{a-1}$ squares. Their ratio $v=t/s$ is another such sum by roundness of Pfister forms. Modulo $2$, $\rho^a[s]=0$ by the preceding formula for $a=2$ and by induction thereafter. As $\eta\rho^a=-2\rho^{a-1}$, the factor $\langle s\rangle$ acts trivially on $\rho^a$ modulo $2$. Steinberg for $-v$ then gives
$\rho^a[u]=\rho^a[1+v]=\rho^{a-1}[v][1+v]$.
This vanishes modulo $2$ since $h[v][1+v]=h[-v][1+v]=0$ when $a=2$, and by induction when $a>2$. The case $t=0$ follows as for $s$. Take $u=-1$ for the first assertion.
\end{proof}

\begin{theorem}\label{thm:sharp}
Let $1\leqslant m<e=r-2$. The Milnor projection induces an epimorphism
\[
 D(m)=\gamma_2((P_r)_{-m})\longrightarrow \begin{cases}\sigma^m\mathbf{k}_{d-2m}(2)/\sigma^e\mathbf{k}_{d-e-m}(2)&r\text{ even},\\
 \sigma^m \kk_{d-2m}^{\operatorname{M}}/\sigma^e \kk_{d-e-m}^{\operatorname{M}}&r\text{ odd}.\end{cases}
\]
It is an isomorphism except possibly when $r$ is even and $m=1$, in which case its kernel is
$W_r=(b_2)_{-1}(hK_{d-1})$.
The group $(P_r)_{-m}$ is abelian exactly when $\sigma^m=0$ in $K_m^{\operatorname{M}}(k)$ for odd $r$, or modulo $2$ for even $r$. Then \eqref{eq:contract} holds.
\end{theorem}
\begin{proof}
Project the bracket image $(b_2)_{-m}(\rho^m K_{d-2m})$ of Theorem~\ref{thm:contract} to $(C_2/L^1)_{-m}$ using Theorem~\ref{thm:descent}. In odd weight $D(m)$ lies in the contraction of the $\rho K_{d-1}$ summand of $J_r$, on which the projection is injective.

Let $r$ be even. Work over fields, which detect kernels of strict sheaves. After subtracting $\rho^e$ times a lift of the denominator it suffices to consider $\rho^m y$ with $\sigma^m\bar y=0$ modulo $2$. By Lemma~\ref{lem:ann} the class of $y$ modulo $(2,\eta)$ is a sum of symbols each having a slot $u$ represented by $2^m$ squares. For $m\geqslant2$, Lemma~\ref{lem:rho} gives $\rho^m[u]\in2K_{m+1}$ and $\eta\rho^m=-2\rho^{m-1}$, proving injectivity since $2C_2=0$.

For $m=1$ the two-square calculation in the proof of Lemma~\ref{lem:rho} gives $\rho[u]\in hK_2+2K_2$ and $\eta\rho=h-2$. Conversely $hK_{d-1}$ maps into $D(1)$ by the same identity and has zero mod $2$ Milnor image.

After $d-2m$ contractions the denominator vanishes by $m-e<0$, leaving the generator $\sigma^m$. This proves necessity. For sufficiency use the formula and, for $m=1$ in even weight, Lemma~\ref{lem:rho}. In the abelian case appending coordinates factors through $K_{r-m}$, giving the splitting.
\end{proof}

Over a real closed base take $0<m<e$, $t>0$, $q=d-m-t\geqslant m$ and $a=\min(e,m+t)$. By \eqref{eq:comparison-kernel} the least transcendence degree detecting $\ker\alpha_{m,t}$ is $b=\max(0,q-a+1)$. Indeed for $\operatorname{trdeg}_k F<b$ the virtual dimension is at most $q-a$, so multiplication by $\sigma^{a-m}$ surjects onto $K_{q-m}^{\operatorname{M}}(F)/2$ as in Theorem~\ref{thm:cd}. This suffices since $\sigma^m$ kills doubles. For even $r$ and $m=1$, Corollary~\ref{cor:first-witt} below gives $(W_r)_{-t}(F)=0$ as well, since $\sigma$ maps $K_{q-1}^{\operatorname M}(F)/2$ onto $K_q^{\operatorname M}(F)/2$. In degree $b$ take residues of $\sigma^{q-b}\{t_1,\ldots,t_b\}$ as in Corollary~\ref{cor:threshold}, using $\sigma^q$ for $b=0$. In particular the threshold for $t=1$ is $2r-2m-1$.

The bound $m\geqslant r-2$ is sharp over formally real fields. For odd $r\geqslant5$ the first contraction is nonabelian over every base since $-1\ne1$. If $\sqrt{-1}\in k$ its derived group is $\kk_{2r-1}^{\operatorname{M}}[2]$ and all later contractions are abelian.

\subsection{All Witt layers and the first contraction}
\begin{theorem}\label{thm:detect}
For $s>0$ let $a_s=2$ if $r$ is even and $s=1$, and let $a_s=1$ otherwise. Multiplication by $\eta^s$ followed by $b_2$ induces
\[
 L^s/L^{s+1}\ \simeq\
 \mathbf k_{d+s}(2)/\sigma^{a_s}\mathbf k_{d+s-a_s}(2).
\]
In every weight $r\geqslant3$ and for every $s>0$ we have
\[
 (C_2)_{-(d+s)}\simeq\mathbf W/2\mathbf W.
\]
Thus $\hpi_{1+d+s,d+s}^{\A^1}(Y_r)$ contains a direct summand $\underline{\Z/2}$, generated by the contracted image of $\eta^s$.
\end{theorem}
\begin{proof}
First impose just the block swap on $K_d$. The image of $\rho^e K_{r+2}$ in this quotient injects under Milnor projection, taken modulo $2$ in even weight. In odd weight a lift with zero Milnor component has Witt component in $2W\cap I^{d+1}=2I^d$ by \eqref{eq:saturate}. In even weight apply the argument in Theorem~\ref{thm:sharp} with $m=e\geqslant2$ before dividing out the common entries. Thus the common-entry relation leaves the positive steps unchanged.

For $j\geqslant i+a$, \eqref{eq:saturate} gives $2^aI^i\cap I^j=2^aI^{j-a}$ on fields. For odd $r$ the Witt denominator is $2I^d$. Its intersection with $I^{d+s}$ is $2I^{d+s-1}$, as required. For even $r$ the denominator in $I^{d+1}$ is
\[
           2K_d\cap I^{d+1}=4I^{d-1}+2I^{d+1}.
\]
In fact the Milnor component before doubling must be killed by two, hence is a multiple of $\sigma$. Its Witt component is therefore in $2I^{d-1}+I^{d+1}$. Conversely any such component admits a Milnor partner killed by two, by lifting the leading class as a product with $\sigma$. In degree $d+1$ the resulting relation is $\sigma^2\mathbf k_{d-1}(2)$. The intersection with $I^{d+2}$ is $4I^d+2I^{d+1}=2I^{d+1}$. This proves the formula for all $s$ by the norm residue isomorphism.

Finally contract the presentation of Theorem~\ref{thm:descent}. In negative Milnor--Witt degrees the numerator is $\mathbf W$, the block swap imposes $2$, and $\rho^e$ acts by $(-2)^e$ under the identifications using $\eta$. The rank modulo $2$ on this quotient is split by $\langle1\rangle$. Use \eqref{eq:contract}.
\end{proof}

\begin{corollary}\label{cor:first-witt}
For even $r\geqslant4$ the subgroup in Theorem~\ref{thm:sharp} is
\[
 W_r\simeq
 \sigma\mathbf k_{d-1}(2)/\sigma^2\mathbf k_{d-2}(2).
\]
It vanishes as a sheaf exactly when $-1$ is a square in $k$.
\end{corollary}
\begin{proof}
Put $n=d-1$. Modulo $2$ the image of $hK_n$ is that of $(h-2)K_n=\eta\rho K_n$, with Witt component $2I^n$. Contracting the preceding calculation gives
$2I^n/(4I^{n-1}+2I^{n+1})$.
Take leading classes using $2I^n\cap I^{n+2}=2I^{n+1}$. Contracting $n$ times leaves the image of $\sigma\colon\underline{\Z/2}\to\mathbf k_1(2)$.
\end{proof}

\subsection{When the symbol relations suffice}
\begin{theorem}\label{thm:raw}
The canonical map $\mathscr S(N_r)\to P_r$ is an isomorphism for every $r\geqslant2$. Already $N_r\to P_r$ is an isomorphism on every field and every henselian local stalk with infinite residue field. In particular it is an isomorphism of sheaves when $k$ is infinite.
\end{theorem}
\begin{proof}
At a stalk with infinite residue field Lemma~\ref{lem:pairs} gives surjections from $K_{jr}$ onto the lower central factors of $N_r$, sending products to brackets. The first factor maps isomorphically to $K_r$ by comparison with $P_r$. In the third, Jacobi imposes $3$ since cyclic block permutations are even. Swapping the first two blocks imposes $1+\varepsilon^r$. Thus the third factor vanishes for even $r$ and is a quotient of $\kk_{3r}^{\operatorname M}/3$ for odd $r$, as in Proposition~\ref{prop:layers}. The third factor therefore maps isomorphically to $C_3$ by Theorems~\ref{thm:weightbound} and~\ref{thm:descent}.

In the second factor the swap again imposes $1+\varepsilon^r$. With the first $r-2$ entries fixed, the defining relations for $w_1$ give a homomorphism from $K_2$, since two-slot symbols generate on this stalk. Its image is abelian. The calculation of Proposition~\ref{prop:layers} therefore imposes $\rho^e K_{r+2}$ already in the second factor of $N_r$. For $r=2$ this kills the entire factor. Otherwise Theorem~\ref{thm:descent} shows that it maps isomorphically to $C_2$. Comparing the central series proves the assertion on these stalks.

Over finite fields $K_2=0$ kills every generator. Filtered colimits now give the result on arbitrary fields. Lemma~\ref{lem:finite} applied to $N_r\twoheadrightarrow P_r$ gives $\mathscr S(N_r)\simeq P_r$. This map factors through the isomorphism $\mathscr S^\infty(N_r)\to P_r$ of Theorem~\ref{thm:presentation}, proving both isomorphisms of \hyperref[main:pres]{Theorem~B}.
\end{proof}

\section{Power quotients and finite images}\label{sec:quotients}
\subsection{Odd powers and adjoining roots}\label{sec:powers}
Let $r\geqslant3$ be odd. For a group sheaf $G$ and an odd integer $a>1$ write $G^{[a]}$ for the subgroup sheaf generated by $a$-th powers and put $B_a=P_r/P_r^{[a]}$ in this section.

Take $R=\Z/a$ or $\Z[1/d]$ with $d$ even, so $2$ is invertible in $R$. Let
\[ U(R)=(\kk_r^{\operatorname{MW}}\otimes_{\Z} R)\times(\kk_{2r}^{\operatorname{M}}\otimes_{\Z} R) \]
be the product sheaf of sets with group law $(x,z)\star(y,t)=(x+y,z+t+\tfrac12\bar x\bar y)$.
The bars denote Milnor images (i.e.\ reduction modulo $\eta\kk_{r+1}^{\operatorname{MW}}$). Bilinearity gives associativity. As $r$ is odd, $\bar x^2=0$ and $(x,z)^{-1}=(-x,-z)$.
Both factors are strict and the second is central, so $U(R)$ is strong. Pairing the projection $p\colon P_r\to K_r$ with half the second coordinate in \eqref{eq:milnorgroup} gives $P_r\to U(R)$ with zero last coordinate on symbols.

\begin{lemma}\label{lem:cubes}
In $P_r$ every two-generator subgroup has class at most $2$. For odd $a$ the $a$-th powers already form a subgroup on each stalk. Moreover
$P_r^{[3]}\cap C_3=1$.
\end{lemma}
\begin{proof}
By trilinearity the triple bracket is the product of the Milnor classes modulo $3$. Odd-degree classes square to zero, so $[x,y]$ commutes with $x,y$. Hence $x^ay^a=(xy[x,y]^{(a-1)/2})^a$.

By unramifiedness check the intersection on fields. If $g^3\in C_3(F)$, then $3p(g)=0$. Its Witt component vanishes by separatedness of the fundamental ideal filtration \cite{AP}. In characteristic $3$ the Milnor component vanishes too \cite[Theorem~8.1]{GL}. Then $g$ lies in the derived group, whose cubes lie in $C_2$ by Lemma~\ref{lem:splitcomm}.

Otherwise adjoin a primitive cube root $\zeta$ if necessary. Restriction on $C_3$ is injective by Theorem~\ref{thm:descent} and the degree formula. As in its proof, the coefficient sequence expresses the Milnor component as a sum of symbols starting with $\zeta$, since $H^{r-1,r}(F;\mathbb F_3)$ is generated by $\zeta$ times integral symbols modulo $3$ \cite[VI, Theorem~4.1]{Weibel}.

Lift these symbols using $s_r(\zeta,u_2,\ldots,u_r)$. They have order dividing $3$ by the two-slot homomorphism, since $\zeta$ is a square and $3[\zeta]=0$. They commute by Lemma~\ref{lem:splitcomm} since $[\zeta]^2=[\zeta]\rho=0$. Indeed this product is killed by both $3$ and $2$, using $2\rho=-\eta\rho^2$ and $\eta[\zeta]=0$. By the pullback square write $g=xh$ with $x^3=1$ and $h$ in the derived group. As $[x,h]$ is central of exponent dividing $3$, $g^3=h^3$ lies in the $C_2$ summand.
\end{proof}

\begin{theorem}\label{thm:oddpowers}
There is a central exact sequence
\[
 1\longrightarrow C_3/aC_3\longrightarrow B_a
       \longrightarrow U(\Z/a)\longrightarrow1 .
\]
If $3\mid a$, then $B_a$ has class $3$ with third subgroup $\mathbf{k}_{3r}(3)$. If $3\nmid a$ the last projection is an isomorphism. Let $B'_a$ be $N_r$ with exponent $a$ imposed. Then $\mathscr S(B'_a)\simeq B_a$. Already $B'_a\simeq B_a$ if $k$ is infinite or $a$ is invertible in $k$.
\end{theorem}
\begin{proof}
The first lower central factor of $B_a$ is $K_r/a$. The second fits into surjections $C_2/a\twoheadrightarrow\gamma_2 B_a/\gamma_3 B_a\twoheadrightarrow \kk_{2r}^{\operatorname{M}}/a$, since the commutator in $U(\Z/a)$ is $(0,\bar x\bar y)$. The composite is half the map of Proposition~\ref{prop:layers} modulo $a$, hence an isomorphism as $a$ is odd. For the third factor use Lemma~\ref{lem:cubes} if $3\mid a$. Otherwise $C_3$ consists of $a$-th powers.

Use Theorem~\ref{thm:raw} at infinite-residue stalks. At finite-residue stalks with $a$ invertible, units modulo $a$ are cyclic by henselianity. The Witt correction vanishes as in Lemma~\ref{lem:finite}, so $K_2/a=0$ by anticommutativity and the two-slot relations kill all generators. Now $B_a$ is strong by the central sequence, so apply Lemma~\ref{lem:finite}.
\end{proof}
The fibre products below use $B_3\twoheadrightarrow U(\Z/3)$ of Theorem~\ref{thm:oddpowers}.
\begin{corollary}\label{cor:pullback}
For every even $d$ prime to $3$ there are natural isomorphisms
\[
 P_r\simeq (P_r/C_3)\times_{U(\Z/3)} B_3,\qquad
 P_r[1/d]\simeq U(\Z[1/d])\times_{U(\Z/3)} B_3 .
\]
Moreover $P_r/J_r\simeq \mathcal V_r\times_{U(\Z/3)}B_3$, with $(x,z)$ mapping to $(x,z/2)$ modulo $3$. In particular the free uniquely $d$-divisible strong group on $T_r$ has third lower central subgroup $\mathbf{k}_{3r}(3)$.
\end{corollary}
\begin{proof}
Compare central extensions by $C_3$. By \eqref{eq:parity}, halving the second coordinate of $\mathcal V_r$ gives the required map modulo $3$. The group $J_r$ dies in $B_3$ and is central, since $[J_r,P_r]\subseteq C_3$ is killed by $2$ and $3$. Both integral comparisons induce the identity on $C_3$ by Theorem~\ref{thm:oddpowers}. By Theorem~\ref{thm:away} the maps to $U(\Z[1/d])$ and $B_3$ extend uniquely and agree over $U(\Z/3)$, as all three groups are uniquely $d$-divisible. The kernel over $U(\Z[1/d])$ is $C_3[1/d]=C_3$ and again maps identically to the kernel in $B_3$. Now apply Theorem~\ref{thm:descent}.
\end{proof}

In weight $3$ over $\mathbb Q$, $B_3$ has factors $K_3/3$, $\mathbf{k}_6(3)$ and $\mathbf{k}_9(3)$. Three successive blocks of variables over $\mathbb Q(t_1,\ldots,t_9)$ witness class $3$ by residues, so the central extension cannot split.

\subsection{Smallest finite images preserving the nilpotence class}\label{sec:smallimages}
A finite $2$-group $H$ is \emph{extraspecial} if $Z(H)=[H,H]=\Phi(H)$ has order $2$, where $Z(H)$ is the centre and $\Phi(H)$ the Frattini subgroup, the intersection of all maximal subgroups. In \emph{plus type}, $H$ is a central product of dihedral groups of order $8$. The factors commute with one another and their central involutions are identified. Replacing one factor by the quaternion group of order $8$ gives \emph{minus type} \cite[pp.~159--160]{Winter}.

\Needspace{10\baselineskip}\begin{theorem}\label{thm:minimum}
Let $F/k$ be a function field and $H$ a finite image of $P_r(F)$ of the same class as $P_r$. The indicated divisor of $|H|$ is attained over $k(t_1,\ldots,t_b)$ in each row.
\[
\begin{array}{c|c|c}
 \text{hypotheses} & b & \text{divisor of } |H|\\ \hline
 r\geqslant4\text{ even},\ k\text{ nonreal}
      &2r&2^{\,1+\binom{2r}{r}}\\[2pt]
 r\geqslant4\text{ even},\ k\text{ formally real}
      &r+3&2^{\,1+\sum_{i=3}^{r}\binom{r+3}{i}}\\[2pt]
 r\geqslant3\text{ odd}
      &3r&3^{\,1+2\binom{3r}{r}}
\end{array}
\]
In even weight all groups attaining the minimum are extraspecial and both types occur. The first bound for even weight applies whenever $F$ is nonreal, i.e.\ $-1$ is a sum of squares in $F$, even if $k$ is formally real. In odd weight the minimum is attained at exponent $3$.
\end{theorem}
\begin{proof}
\emph{Odd lower bound.}
By Corollary~\ref{cor:stalks} some triple bracket of symbols survives. List its $3r$ entries. For each $r$-subset take the symbol on these entries in increasing order. Bracketing against the complement in two successive blocks defines a homomorphism $H_{\mathrm{ab}}\to\gamma_3 H$. It kills the other subset symbols by repetition, but takes this one to the surviving bracket up to sign by Theorem~\ref{thm:descent}. Thus $3^{\binom{3r}{r}}$ divides $|H_{\mathrm{ab}}|$. Pairing $2r$-subsets with their complements gives the same divisor for $|\gamma_2H/\gamma_3H|$, and $3$ divides $|\gamma_3H|$.

\emph{Even lower bounds.}
Choose a nonzero linear form on $\gamma_2 H$ over $\mathbb F_2$ and compose with the bracket surjection from $K_{2r}(F)$ to obtain $\lambda$. The rank of $(x,y)\mapsto\lambda(xy)$ on $K_r(F)$ is at most $\dim_{\mathbb F_2}(H_{\mathrm{ab}}/2)$ by Corollary~\ref{cor:stalks}.

For any nonzero linear form $\ell\colon K_n(F)/2\to\mathbb F_2$ put
\[
 \mathcal A_j(\ell)=K_j(F)/\{x : \ell(xK_{n-j}(F))=0\}\qquad(0\leqslant j\leqslant n).
\]
By $\varepsilon$-commutativity the denominators form a two-sided ideal in the nonnegative ring truncated above $n$. Write $\mathcal A_j=\mathcal A_j(\ell)$. For nonreal $F$ we claim $\dim \mathcal A_j\geqslant\binom nj$. The endpoints are immediate. For $n\geqslant2$ choose $0\ne u\in \mathcal A_1$ with $u^2=0$ as follows. If any $[a^2]=h[a]$ survives, use it since $h^2=2h$. Suppose all $[a^2]$ vanish. If $\rho=0$ in $\mathcal A_1$, any surviving symbol works since $[a]^2=\rho[a]$. Otherwise choose a shortest sum $b=c+a^2$ of squares with $[b]\ne0$ in $\mathcal A_1$, possible since $-1$ is such a sum. Then $c\ne0$ and $[c]=[a^2]=0$. By $[xy]=[x]+\langle x\rangle[y]$ we get $[c/b]=[a^2/b]=[1/b]\ne0$ in $\mathcal A_1$. Their product vanishes by Steinberg.

For $\ell_u=\ell(u\,\cdot\,)\ne0$ on $K_{n-1}(F)/2$ we have $u\mathcal A_j\simeq \mathcal A_j(\ell_u)$ for $j<n$ by definition. Since $u\mathcal A_{j-1}\subseteq\ker(u\colon \mathcal A_j\to \mathcal A_{j+1})$, induction gives $\dim \mathcal A_j\geqslant\binom{n-1}{j-1}+\binom{n-1}{j}$ for $0<j<n$. Taking $j=r$, $n=2r$ and $\ell=\lambda$ proves the first bound.

Over any $F$, take $s$ maximal with $\lambda(\rho^s K_{2r-s})\ne0$. Then $s\leqslant r-3$ by Proposition~\ref{prop:layers}. Choose $2r-s$ entries realising this value. For their subsets $I$ of sizes $r-s$ through $r$ take $x_I$ to be the corresponding symbol padded with $r-|I|$ copies of $\rho$. Order rows by increasing $|I|$ and columns by decreasing $|J|$. The matrix $\lambda(x_I x_J)$ is block triangular. Indeed $|I|+|J|<2r-s$ gives too many copies of $\rho$. At equality a repeated entry gives one more $\rho$, so the diagonal blocks are the permutation matrices of complementation. Reordering does not affect these blocks since $\varepsilon=-1-\eta\rho$ and $s$ is maximal. The rank is
$\sum_{i=r-s}^r\binom{2r-s}{i}$,
nonincreasing in $s$ by Pascal's rule. This proves the second bound.

At either minimum $|\gamma_2H|=2$, $H_{\mathrm{ab}}$ is elementary abelian and the commutator pairing is nondegenerate. Thus $Z(H)=\gamma_2H=\Phi(H)$.

\emph{One valuation and one derivation.}
For $d=2r,3r$ use the coordinate flag valuation on $F=k(t_1,\ldots,t_d)$. At each step record the order, remove the uniformiser power and pass to the residue field. This gives a surjection of graded rings
\[
 v\colon K_*^{\operatorname{M}}(F)\longrightarrow\bigwedge\nolimits_{\Z}^*\Z^d .
\]
Indeed $u$ and $1-u$ have equal values or one has value zero, and the $t_i$ give the standard basis. For $a\geqslant2$ set $V_a=\bigwedge_{\Z/a}^r(\Z/a)^d$. Write exterior products by juxtaposition and use the ordered basis to identify $\bigwedge_{\Z/a}^d(\Z/a)^d$ with $\Z/a$. Let $D$ be the degree-zero derivation fixing the first basis vector and killing the others. It projects onto the monomials containing the first vector, so acts as the identity in top degree. We use the presentation \eqref{eq:word} on $F$ by Theorem~\ref{thm:raw}.

\emph{Odd weight.}
Take $d=3r$, with $a=3$ for sharpness or $a=9$ for classification. On
$V_a\times\bigwedge_{\Z/a}^{2r}(\Z/a)^d\times\mathbb F_3$ put
\[
 (x,u,i)(y,w,j)=
 (x+y,u+w+\tfrac12xy,\ i+j+uy+R(x,y)),\qquad R(x,y)=xyD(x-y),
\]
where $uy$ and $R(x,y)$ are reduced from $\Z/a$ to $\mathbb F_3$ in the last coordinate. The correction $R$ makes the law associative. Indeed
\[
 R(x,y)+R(x+y,z)-R(y,z)-R(x,y+z)
    =(Dx)yz+x(Dy)z+xyDz=xyz
\]
modulo $3$ since $2=-1$ there. This cancels the term $\tfrac12xyz$ from the middle coordinate. The identity is zero and the inverse is $(-x,-u,ux-i)$.

Write $X(x)=(x,0,0)$. Symmetry of $R$ and $x^2=0$ give
\[
 [X(x),X(y)]=(0,xy,0),\qquad [(0,u,0),X(z)]=(0,0,uz).
\]
Send a symbol of valuation $x$ modulo $a$ to $X(x)$. For the one-block relations, the $r-2$ common slots give $xy=0$ and hence $X(x)X(y)=X(x+y)$. For two and three blocks the brackets are exterior products. Thus all relations follow by applying $v$ to the two-slot relations after Milnor reduction, including across blocks. The parameter symbols and their brackets generate all three factors. Cubing gives $(3x,3u,0)$, so the group is a quotient of $B_a(F)$ and has the required order for $a=3$.

\emph{Even weight with $b=2r$.}
Choose a linear form $\lambda\colon V_4\to\Z/4$ with reduction $\bar\lambda$. Use the group
\[
 \{(x,i)\in V_2\times\Z/4 : i\bmod2=\bar\lambda(x)\},
 \qquad (x,i)(y,j)=(x+y,i+j+2(Dx)y).
\]
The correction is bilinear, with $2$ denoting the inclusion $\mathbb F_2\hookrightarrow\Z/4$. The commutator is $(0,2xy)$ by the derivation rule. Send a symbol of valuation $z$ modulo $4$ to $(\bar z,\lambda(z))$. In the one-block relations the symbols share at least two slots. Differentiating one slot leaves another repeated, so $(Dx)y=0$. The two-block relations again follow by exterior multiplication and all longer brackets vanish. The parameter symbols generate since complementary pairs have commutator $(0,2)$.

For each basis vector $x$ we have $(Dx)x=0$, so the square of the corresponding generator is $(0,2\bar\lambda(x))$. If all are trivial, complementary pairs generate dihedral groups of order $8$, commuting across pairs and sharing their central involution. Giving just one pair two nontrivial squares replaces its dihedral factor by the quaternion group.

\emph{The formally real minimum.}
Take $b=r+3$ and embed the rational field in $L=R((t_1))\cdots((t_b))$ for a real closure $R$ of $k$. In Milnor theory modulo $2$ put $z_i=\{t_i\}$. The squarefree monomials $z_I$ form a basis over $\mathbb F_2[\sigma]$, with $z_i^2=\sigma z_i$. Indeed this holds over $R$ by norm residue, and each Laurent step follows by Hensel's lemma and the residue at the uniformiser. In particular $\sigma$ acts injectively. Hence $I(L)$ has no $2$-torsion since doubling induces multiplication by $\sigma$ on the graded pieces of the separated Witt filtration. For $x\in K_r(L)[2]$ the Witt component is therefore zero. Its Milnor component is $\sigma y$ by the Bockstein calculation in Subsection~\ref{sec:detectors} and vanishes modulo $2$ by the pullback square. Thus $y$ is even, so $\sigma y=0$ integrally and $x=0$.

On $C_2(L)$ take the $\mathbb F_2$-coefficient of $\sigma^{r-3}z_1\cdots z_b$ under Milnor reduction. This is well defined by Theorem~\ref{thm:descent} since $\sigma^{r-2}K_{r+2}^{\operatorname M}$ misses that monomial. Quotient $P_r(L)$ by its kernel and call the resulting central involution $c$. The commutator pairs $\sigma^{r-|I|}z_I$ and $\sigma^{r-|J|}z_J$ to $1$ exactly when $I\cup J$ is the full set. The radical in Milnor theory modulo $2$ is therefore spanned by the monomials with $|I|<3$, by the complementary-subset argument above.

Let $Z$ be the centre. Choose lifts $x_I$ of the remaining basis vectors using the padded symbols over the rational field. In $Z/Z^2$ the classes of $c$ and all $x_I^2$ are independent. Indeed any relation gives an element $z^{-1}\prod x_I$ with square in $\langle c\rangle$, $z\in Z$. Its image in $K_r(L)$ is zero by absence of $2$-torsion. Passing to the quotient by the radical forces the product to be empty, whence $z\in\langle c\rangle$. Quotient by the kernel of a homomorphism $Z\to\mathbb F_2$ taking $c$ to $1$. Since the $x_I$ generate modulo the centre and their commutators give $c$, the composite from $P_r(k(t_1,\ldots,t_b))$ surjects onto this finite quotient. The same independence argument on any symplectic basis lets us prescribe the squares, giving both types.
\end{proof}

At weight $3$ the first possible order is $3^{169}$, although three symbols suffice to witness the class. At weight $4$ the corresponding order is $2^{71}$.

\subsection{The groups of smallest order in odd weight}\label{sec:equality}
Put $E=\mathbb F_3^{3r}$ and $V=\bigwedge_{\mathbb F_3}^r E$. Write $V^*=\Hom_{\mathbb F_3}(V,\mathbb F_3)$ for the dual. All exterior powers of $E$ are over $\mathbb F_3$. Fix the standard volume form on $E$ and write
$t(v,w,z)=\operatorname{vol}(v\wedge w\wedge z)$.
Let $\Gamma$ be the group of pairs $(A,u)$ with $A\in\mathrm{GL}(V)$ and $u\in\mathbb F_3^\times$ such that $t(Av,Aw,Az)=u\,t(v,w,z)$. It acts on $V$ by $A$ and on $V^*$ by $(A,u)\cdot\psi=u(\psi\circ A^{-1})$.

\begin{theorem}\label{thm:extremal}
In the odd row of Theorem~\ref{thm:minimum} the isomorphism types at equality correspond to the orbits of $\Gamma$ on
$V^*\ \amalg\ (V-\{0\})$.
The first part consists of groups with central cubes. Only the zero functional gives exponent $3$. All other types have exponent $9$. Every type occurs over the same field $k(t_1,\ldots,t_{3r})$.
\end{theorem}
\begin{proof}
\emph{The two power maps.}
At equality the two complementary-subset tests are isomorphisms onto their products of groups of order $3$. Choosing the surviving bracket as generator $c$ of $\gamma_3H$ gives
\[
      H_{\mathrm{ab}}=V,\qquad \gamma_2H/\gamma_3H=V^*,\qquad
      \gamma_3H=\mathbb F_3 .
\]
Indeed the subset symbols form a basis of the first space, and bracketing against them identifies the second space with the dual. On these bases the triple bracket is $t$, by Theorem~\ref{thm:descent} and the trilinearity argument in Lemma~\ref{lem:cubes}. Write $f(v,w)=t(v,w,-)$. No nonzero $v$ annihilates all other inputs, by the complementary bases. Hence the centre is $\langle c\rangle$.

Cubing on the abelian group $\gamma_2H$ induces a functional on $V^*$, say evaluation at $a\in V$. Each pair generates a group of class at most $2$ by Lemma~\ref{lem:cubes}. For $x,y$ lifting $v,w$ we obtain
$[x^3,y]=[x,y]^3=c^{t(v,w,a)}$.
Thus $x^3$ has class $f(a,v)$ in $V^*$ and $x^9=c^{t(a,v,a)}=1$. Cubes are central precisely for $a=0$. Then the class-$2$ power formula on each pair makes cubing a homomorphism $V\to\langle c\rangle$, giving $\psi\in V^*$. Under an isomorphism inducing $A$ on $V$ and $u$ on the last subgroup, the middle map must be $u(A^{-1})^*$. Thus $a$ is carried to $Aa$ and, when defined, $\psi$ to $u\psi A^{-1}$.

\emph{The relations determine the group.}
Choose a basis $e_i$ of $V$, lifts $x_i$ and lifts $w_i$ of the dual basis in the derived group. For $\lambda\in V^*$ write $w(\lambda)=\prod_iw_i^{\lambda(e_i)}$ using representatives $0,1,2$. The $w_i$ commute, with $w_i^3=c^{e_i^*(a)}$ and $[w_i,x_j]=c^{\delta_{ij}}$. We have
\[
 [x_i,x_j]=w(f(e_i,e_j))c^{d_{ij}}\quad (i<j),\qquad
 x_i^3=w(f(a,e_i))c^{q_i}.
\]
Replacing $x_i$ by $x_i w(L_i)$ for rows $L_i$ of a matrix $L$ adds $L_{ij}-L_{ji}$ to $d_{ij}$ and $L_i(a)$ to $q_i$. The latter follows because the mixed commutator is central of exponent dividing $3$. Kill the $d_{ij}$ first. If $a\ne0$ we can still kill all $q_i$ with a symmetric matrix, since a symmetric bilinear form can have arbitrary values against a fixed nonzero vector. If $a=0$ the $q_i$ are prescribed by $\psi$.

With $c$ central of order $3$ these relations suffice. Collection reduces every word to a product in the ordered $x_i$, then the $w_i$, then $c$, with all exponents less than $3$. The resulting bound is the given order. For two groups with corresponding data choose transported bases and central generators before applying this normalisation. The presentations then agree.

\emph{Realisation.}
In the group over $\Z/9$ of Theorem~\ref{thm:minimum} write $W_9=\bigwedge_{\Z/9}^{2r}(\Z/9)^{3r}$ and use bars for reduction modulo $3$. For the parameter $\psi$ set $a=0$, and for $a\ne0$ set $\psi=0$. Choose a lift $A\in V_9$ of $a$, taking $A=0$ if $a=0$. Quotient by the image of
\[
 N(x,u)=(3x,\,3u-Ax,\,-\bar u a-\psi(\bar x)),
           \qquad (x,u)\in V_9\times W_9 .
\]
The law makes $N$ additive since $3x$ reduces to zero and $(3u-Ax)3y$ vanishes modulo $3$. Normality follows from $[N(x,u),X(y)]=N(0,xy)$ since the $X(y)$ generate. Its first two coordinates vanish exactly for $x=3z$ and $\bar u=a\bar z$. Then the last coordinate also vanishes by alternation. Thus the last subgroup survives and the kernel of $N$ has order $3^{2\dim V}$. Its image has the same order, giving the minimum. Writing $c=(0,0,1)$ in the quotient, we have $(0,u,0)^3=c^{\bar u a}$ and, for $a=0$, $X(x)^3=c^{\psi(\bar x)}$, as required.
\end{proof}

\begin{corollary}\label{cor:multiplicity}
Let $E=\mathbb F_3^{3r}$. The two families in Theorem~\ref{thm:extremal} correspond to the orbits of $\mathrm{GL}(E)$ on
$\bigwedge^{2r}E \quad\text{and}\quad \big(\bigwedge^r E\big)-\{0\}$,
respectively. In weight $3$ exactly $1039$ isomorphism types occur at the minimum $3^{169}$. Of these, $559$ have central cubes and $480$ do not. In exactly $78$ of the $1039$ types every automorphism fixes the centre pointwise.
\end{corollary}
\begin{proof}
\emph{Recovering the Grassmannian.}
The decomposable nonzero $v\in V$ are exactly the elements for which $t(v,-,-)$ has the minimum nonzero rank $\binom{2r}{r}$. Indeed its rank is that of multiplication by $v$ from $V$ to $\bigwedge^{2r}E$. Split $E=A\oplus B$ with $\dim A=r$ and the pure $A$ component of $v$ nonzero. By adding vectors of $B$ to the basis of $A$ we can absorb the term of $B$-degree $1$ into the top product of the new basis. Multiplication on $\bigwedge^r B$ already surjects onto the component of $A$-degree $r$ by projection. If a term of $B$-degree $j\geqslant2$ remains, multiply by one basis vector of $A$ and $r-1$ of $B$ disjoint from a nonzero monomial in that term. This gives a nonzero product with no component of $A$-degree $r$. For decomposable $v$ take $A$ to be its support to attain equality.

Thus each element of $\Gamma$ permutes the Pl\"ucker points. Two distinct $r$-planes meet in codimension $1$ precisely when the line through their points consists of Pl\"ucker points. Indeed factor out the common wedge. If the two remaining disjoint blocks have size at least $2$, the sum of their volume vectors has support on both full blocks, as is seen by contraction with all but one of the dual basis vectors of either block. It cannot be decomposable. By Chow's theorem \cite{Chow} the permutation is induced by an element of $\mathrm{GL}(E)$, since $3r\ne 2r$ and the field is prime. After removing that action the linear map is scalar. It fixes every coordinate line projectively, and the sums of adjacent coordinate vectors force equal eigenvalues along the connected graph of $r$-subsets. Scalars are already induced from $E$ since $r$ is odd. The multiplier is the determinant. Thus $w\mapsto(v\mapsto\operatorname{vol}(w\wedge v))$ identifies $\bigwedge^{2r}E$ equivariantly with $V^*$ for the twisted dual action.

\emph{Counting orbits and the action on the centre.}
For $r=3$ write $G=\mathrm{GL}_9(\mathbb F_3)=S\times\{\pm1\}$ with $S=\mathrm{SL}_9(\mathbb F_3)$. For $\delta=\pm1$ put $h_\delta(g)=\dim\ker(\bigwedge^3 g-\delta)$. With $[g]$ the conjugacy class and $C_G(g)$ the centraliser of $g$, we need
\[
 T_\delta=\frac1{|S|}\sum_{g\in S}3^{h_\delta(g)}
       =2\sum_{\substack{[g]\text{ in }G\\ \det g=1}}\frac{3^{h_\delta(g)}}{|C_G(g)|},
 \qquad (T_1,T_{-1})=(559,403).
\]
By orbit counting $S$ has $559$ orbits on $\bigwedge^3 E$ and equally many on its dual $\bigwedge^6 E$. The scalar $-1$ acts trivially on the latter and inverts the centre. On $\bigwedge^3 E$ there are $(T_1+T_{-1})/2=481$ $G$-orbits including zero.

Every stabiliser element lifts to an automorphism by the transported presentations of Theorem~\ref{thm:extremal}. Its action on the centre is the determinant. A $G$-orbit splits into two $S$-orbits exactly when the stabiliser lies in $S$. Thus $559-481=78$ types have pointwise fixed centre.

To evaluate these sums let $f$ run over the monic irreducible polynomials over $\mathbb F_3$ other than $X$. Index conjugacy classes by partitions $\lambda_f$ with $\sum_f(\deg f)|\lambda_f|=9$. Take companion blocks of $f^i$ for the parts $i$. With $Q_f=3^{\deg f}$, conjugate partition $\lambda_f'$ and multiplicities $m_i(f)$, use \cite[proof of Theorem~6.4]{FG}
\[
 |C_G(g)|=\prod_f\bigg(Q_f^{\sum_j(\lambda'_{f,j})^2}
             \prod_{i\geqslant1}\prod_{a=1}^{m_i(f)}(1-Q_f^{-a})\bigg).
\]
Test irreducibility by trial division through half the degree. For each of the $9789$ determinant-one tuples form the matrix of three-rowed minors, subtract $\delta$ on the diagonal and count nonpivot columns over $\mathbb F_3$. Accumulate $3^{h_\delta(g)}|G|/|C_G(g)|$ and divide by $|S|$. The class sizes sum to $|S|$. Using blocks of $f$ with identity blocks just above the diagonal and six-rowed minors gives the same weighted nullities on $S$, by duality.
\end{proof}

\subsection{Automorphisms at the minimum}

Let $r$ be odd as in Theorem~\ref{thm:extremal}, $n=\binom{3r}{r}$ and $H$ a group attaining the bound. Write $\theta$ for its parameter, either $\psi\in V^*$ or $a\in V-\{0\}$. In the first case set $a=0$. Denote its stabiliser in $\mathrm{GL}(E)$ by $G_\theta$.

\begin{proposition}\label{prop:mass}
There is an exact sequence
\[
 1\longrightarrow\operatorname{Sym}^2\big((V/\langle a\rangle)^*\big)
 \longrightarrow\operatorname{Out}(H)\longrightarrow G_\theta
 \longrightarrow1 .
\]
In particular, summing over all isomorphism classes at the odd minimum gives
\[
 \sum_{[H]}\frac{1}{|\operatorname{Aut}(H)|}
    =\frac{1}{3^{n(n+1)/2}|\mathrm{GL}(E)|}.
\]
With these weights the fractions with central cubes and with exponent $3$ are $3^{-n}$ and $3^{-2n}$, respectively.
\end{proposition}
\begin{proof}
By Corollary~\ref{cor:multiplicity} the action on $V$ has image $G_\theta$. The exterior representation here is faithful. Its kernel fixes every $r$-plane, hence every line by intersection, and the only scalar with $r$-th power $1$ in $\mathbb F_3^\times$ is $1$. Surjectivity follows by transporting the normalised presentations of Theorem~\ref{thm:extremal}.

Work with those presentations. An automorphism inducing the identity on $V$ fixes the generator $c$ of the centre by triple brackets. It induces the identity on $V^*$, so each $w_i$ changes only by a power of $c$. Conjugation by a product of the $x_j$ removes these powers, by $[w_i,x_j]=c^{\delta_{ij}}$. We may thus fix all $w_i$. In this normalisation the images of the other generators are
$x_i\longmapsto x_i w(L_i)c^{s_i}$.
The commutator and cube relations require precisely $L_{ij}=L_{ji}$ and $L_i(a)=0$. Conversely each such choice preserves the presentation and gives an automorphism since it induces isomorphisms on the three successive factors.

The matrices add under composition since carries in products of the $w(L_i)$ are central. By the perfect pairing, conjugations fixing all $w_i$ are precisely those by elements of the derived group. They vary the $s_i$ freely and leave $L$ unchanged. We obtain the symmetric forms on $V/\langle a\rangle$, as $2$ is invertible.

Finally the inner automorphism group has order $3^{2n}$. Put $b=n(n+1)/2$. A parameter in the dual space contributes $1/(3^{2n+b}|G_\theta|)$ and a nonzero vector contributes $1/(3^{n+b}|G_\theta|)$. By orbit--stabiliser, the sums of $1/|G_\theta|$ over the two sets of orbits are $3^n/|\mathrm{GL}(E)|$ and $(3^n-1)/|\mathrm{GL}(E)|$. Adding proves the formula. Only the zero functional gives exponent $3$.
\end{proof}

\section{The second homotopy sheaf and its contractions}\label{sec:hopf}
Until Subsection~\ref{sec:positive} assume $\operatorname{char}k\ne2,3$. Let $p$ be the exponential characteristic. For $t\in\Z$ put
\[
 B(t)=\hpi_{1-t,-t}^{s}(\mathbf 1),\qquad
 \sigma_r\colon A_r\longrightarrow B(r)
\]
where $\sigma_r$ is stabilisation. Thus $B(t)$ lies on the first stable line of the sphere spectrum and $B(t)_{-m}=B(t-m)$.

\begin{theorem}\label{thm:two-families}
For $r\geqslant2$ there is a split monomorphism $\alpha_r\colon \mathbf{k}_{r+2}(3)\to A_r$. For odd $r\geqslant3$ there is a second monomorphism $\beta_r\colon\mathbf k_{2r+2}(3)\to A_r$. For these odd weights the direct sum is split and induces split inclusions
\begin{equation}\label{eq:two-families}
    \mathbf{k}_{r+2-m}(3)\oplus \mathbf{k}_{2r+2-m}(3)
        \hookrightarrow\hpi_{2+m,m}^{\A^1}(Y_r)
       \qquad (m\geqslant0).
\end{equation}
Here we contract both maps $m$ times. Stabilisation is injective on the first family and zero on the second. The image of $\beta_r$ is generated by the differences $x\cdot y-y$ for elementary symbols $x=s_r(u)$ and $y\in\im\alpha_r$. At $m=0$ there is a $P_r$-equivariant quotient map from $A_r$ to the displayed direct sum, with action
\[
     g\cdot(v,w)=(v,w+\bar g v),\qquad
     \bar g\in\mathbf k_r(3),
\]
where $\bar g$ is the Milnor image of $g$ modulo $3$. The map $\alpha_r\oplus\beta_r$ is a section in abelian sheaves. Over any field $F/k$ with $K_{3r+2}^{\mathrm M}(F)/3=0$ this section is itself equivariant on $F$-points.

Let $M_r\subset A_r$ be the $P_r$-submodule generated by $\im\alpha_r$ and $I=I(P_r)$ the augmentation ideal. On $M_r$ the action factors through $U(\Z/3)$ of Subsection~\ref{sec:powers} with first coordinate reduced modulo $\eta$. The quotient map identifies $M_r/I^2M_r$ with the displayed direct sum and $IM_r/I^2M_r$ with the second summand.
\end{theorem}

\subsection{The stable input}
The stable Hopf element $\nu\in\hpi_{3,2}^s(\mathbf 1)(k)$ satisfies $\eta\nu=0$ \cite[Theorem~1.4]{DI} and, after inverting $p$, $24\nu=0$ \cite[Theorem~5.5 and Remark~5.8]{RSO1}. Thus forms act on $\nu$ through their ranks and multiplication by $\nu$ gives
\begin{equation}\label{eq:stable-nu}
 \kk_{t+2}^{\operatorname{M}}/24\ \hookrightarrow\ B(t)[1/p],
 \qquad B(-2)[1/p]=\underline{\Z/24}\{\nu\}.
\end{equation}
Over a function field $F/k$, R{\"o}ndigs, Spitzweck and {\O}stv{\ae}r identify this Milnor subgroup with the kernel of the unit to effective hermitian $K$-theory \cite[Theorem~5.5 and Remark~5.8]{RSO1}. For the very effective cover $\mathrm{kq}$ of the hermitian $K$-theory spectrum $\mathrm{KQ}$ they prove surjectivity in every weight with the same kernel after inverting $p$ \cite[Theorem~4.1]{RSO2}. At $t=-2$ the target is zero. For $t<2$ it is killed by $2$ by \cite[Theorem~2.33]{RSO2}. Hence multiplication by $\nu$ gives
\begin{equation}\label{eq:stable-proj}
               \mathbf{k}_{t+2}(3)\xrightarrow{\ \sim\ } B(t)[1/(2p)]\qquad(t\leqslant1).
\end{equation}
These computations pass to sheaves since kernels and cokernels between strict sheaves are strict, hence vanish if they vanish on function fields by unramifiedness \cite[Corollary~2.4 and Remark~2.5]{Bach}.\par For the Hopf map on $S^{2n,n}$ with $n\geqslant3$, see \cite[Theorem~3.3.10]{AFW}. Here $Y_r$ is a single simplicial suspension.

\subsection{A class on the split quaternion group}
Write $\kk_i^Q$ and $\kk_i^{\mathrm{Sp}}=\mathbf{GW}_i^2$ for the Quillen and symplectic $K$-theory sheaves. Let $\partial\colon K_4\to A_2$ be the boundary in \eqref{eq:sp4} below. For $Y_2\simeq G=\SL_2$ put
$c\colon G\wedge G\longrightarrow G,\  c(x,y)=xyx^{-1}y^{-1}$.
This gives an element of $(A_2)_{-4}(k)$, hence $c_*\colon K_4\to A_2$ by the abelian symbol property $\Hom(K_a,M)=M_{-a}(k)$ for strict $M$ and $a>0$.

\begin{lemma}\label{lem:sl-comm}
The homomorphism $c_*$ agrees with the symplectic boundary $\partial\colon K_4\to A_2$ up to a unit of $\mathbf{GW}(k)$ and kills $6hK_4$. Up to orientation $c$ stabilises to $2\nu$. This includes characteristic $3$.
\end{lemma}
\begin{proof}
As recalled by R{\"o}ndigs, Spitzweck and {\O}stv{\ae}r \cite[p.~2]{RSO1} and \cite[p.~1069, after Theorem~4.1]{RSO2}, the Hopf construction on multiplication $\mu$ in $G$ represents $\nu$ by a map
$\Sigma_s(G\wedge G)\simeq S^{7,4}\to\Sigma_s G\simeq S^{4,2}$
defined over $\Z$. Under the stable splitting of $G\times G$ into the two axes and $G\wedge G$, this identifies the mixed component of $\mu$ with $\nu$ \cite[Definition~4.7 and Appendix~C]{DI}. Write $\mu^{\mathrm{op}}(x,y)=yx$. In $\mu=\mu\circ(c,\mu^{\mathrm{op}})$ the cross term for the outer multiplication vanishes stably. Indeed $c$ factors through the smash and each component of $\mu^{\mathrm{op}}$ uses at least one of the variables. The resulting map to the smash therefore factors term by term through a reduced diagonal of $G$, which is null since $G$ is a suspension. Consequently the mixed component of $c$ is the difference of those of $\mu$ and $\mu^{\mathrm{op}}$. The switch on $S^{3,2}\wedge S^{3,2}$ acts by $-\varepsilon^4=-1$, giving $2\nu$ up to the choice of orientation.

\emph{Identifying the boundary.}
In the symplectic sequence \cite[Section~3]{AFsp}, $G$ acts on the second symplectic plane in $\mathrm{Sp}_4$ and the projection sends a matrix to its first column. The stabiliser of $e_1$ is an extension of $G$ by a split unipotent group. On the first coordinates of the two planes take the path
\[
    M(s)=\begin{pmatrix}1-s^2 & -2s+s^3\\ s & 1-s^2\end{pmatrix}
           \quad (s\in\A^1)
\]
and on their dual coordinates its inverse transpose. The resulting symplectic matrix $R(s)$ exchanges the planes at $s=1$. Put $A=\operatorname{diag}(1,a)$ and $B=\operatorname{diag}(1,b)$ in plane coordinates. Then $[A,B_t]$ with $B_t=R(t)BR(t)^{-1}$ contracts $c$ in $\mathrm{Sp}_4$ relative to both axes. The first column gives a map
\[
             \Sigma_s(G\wedge G)\longrightarrow \A^4\setminus0
\]
whose boundary is $c$ up to sign. Both sides identify with $S^{7,4}$ by the first-column equivalence. The boundary sends the identity of the target sphere to the class defining $\partial$. Precomposing by the displayed map of degree $u\in\mathbf{GW}(k)$ therefore gives $c_*=\pm\partial\circ u$.

\emph{Computing the degree by a join.}
We may compare loops on $G\times G$ since $\Sigma_s(G\times G)_+\to\Sigma_s(G\wedge G)$ has a homotopy section. Indeed send each edge of the join $G*G$ to the circle labelled by its endpoints. The composite with the projection collapses the two base point cones, hence is an equivalence.

In $X=\Loc(\A^4\setminus0)$ put $C_b(t)=B_t^{-1}e_1$, a path from $e_1$ to $b^{-1}e_1$ with both endpoints in the first plane. For $s\in\A^1$ follow the first of the paths
\[
        t\longmapsto A B_{st} A^{-1} C_b(t),\qquad
        t\longmapsto A B_{st} C_b(t)
\]
and return along the second. Both start at $e_1$ and agree at $t=1$ since $A$ fixes the first plane. At $s=1$ the second path is constant and the first is our commutator loop. At $s=0$ both occurrences of $B_0=B$ can be dropped up to homotopy. Indeed, use independent variables $b'$ in $B$ and $b$ in $C_b$. The loop is constant for $b=1$. Since $G$ is a suspension, the diagonal into $G\times G$ factors up to homotopy through the pinch to $G\vee G$. Thus setting $b'=b$ gives the same class as setting $b'=1$. We are left with $C_b$ followed by the reverse of $A C_b$.

For copies $U,V$ of $\A^2\setminus0$ in the two planes, the open cover by $U\times\A^2$ and $\A^2\times V$ identifies $X$ with the join $U*V$ by projection, compatibly with the action of $A$ on $V$. Write $e_2$ for the first basis vector in the second plane. Replace $C_b$ by the two join edges from $e_1$ through $e_2$ to $b^{-1}e_1$. Any two such homotopies agree up to homotopy relative to the endpoints. Indeed $[\Sigma_s G_+,X]_*=0$ by $2$-connectivity of $X$ and Lemma~\ref{lem:sphere} applied to $\Omega_s X$ and $G\simeq Y_2$. Collapsing the contractible union $U*\{e_2\}\cup\{e_1\}*V$ gives $\Sigma_s(U\wedge V)$. Only the edge from $b^{-1}e_1$ to $ae_2$ remains. Both first-column maps are equivalences, so this edge gives a suspended smash equivalence up to interchange of factors. Hence $u$ is a unit.

\emph{The annihilator.}
Compose $\kk_4^{\operatorname M}\to\kk_4^Q\to\kk_4^{\mathrm{Sp}}$ with the map to $K_4$ preceding $\partial$. Its Milnor projection is multiplication by $2\cdot3!=12$ up to sign \cite[proof of Proposition~3.2]{AFsp}. Choose the positive sign. Precomposed with Milnor reduction, the composite acts on $K_4$ by a form of rank $12$. Its fifth contraction on $K_{-1}=\mathbf W$ is multiplication by the Witt class of this form. It vanishes since Milnor theory has no negative degrees. Thus the form has Witt class zero and equals $6h$. Exactness gives $\partial\circ 6h=0$ and hence $c_*\circ 6h=0$.
\end{proof}

\subsection{The first family in all weights}
Let $M$ be strict. A pointed operation $T_b\to M$ killed by $N$ and multiplicative in one entry induces a homomorphism $\kk_b^{\mathrm M}/N\to M$. Indeed its extension to $K_b$ kills $\eta K_{b+1}$, since expanding $\eta[a][a']=[aa']-[a]-[a']$ at that entry gives zero on all symbols.
\begin{lemma}\label{lem:nu-family}
For each $r\geqslant2$ there is a map $\alpha_r\colon \mathbf{k}_{r+2}(3)\to A_r$ whose stable composite in $B(r)[1/p]$ is multiplication by $16\nu$, up to sign.
\end{lemma}
\begin{proof}
By Lemma~\ref{lem:sl-comm}, $4c_*\circ h$ is killed by $3$ and stabilises to $16\nu$. It kills $\eta$ since $h\eta=0$.

For $r>2$ the pairing $Y_2\wedge T_{r-2}\to Y_r$ gives $A_2\times T_{r-2}\to A_r$, additive in the first variable, by sheafifying on representatives. Apply $4c_*\circ h$ to the first four slots and append the rest. This is multiplicative in the first entry and killed by $3$, so descends as claimed. Stably this appends the same symbols.
\end{proof}

\begin{corollary}\label{cor:six}
The first family extends to a map $\chi_r\colon\kk_{r+2}^{\mathrm M}/6\to A_r$ with stable value $\pm4\nu$. Its composite with stabilisation into $B(r)[1/p]$ is injective if and only if $\mu_8\subset k$.
\end{corollary}
\begin{proof}
Use $c_*\circ h$ in Lemma~\ref{lem:nu-family}. It kills $6K_4$ by Lemma~\ref{lem:sl-comm}, and multiplication by $4$ includes the mod $3$ summand, recovering $\alpha_r$. By \eqref{eq:stable-nu} we must test $x\mapsto4x\bmod24$ on Milnor theory modulo $6$. At $3$ this is an isomorphism. If $\mu_8\subset k$, the coefficient inclusion $\Z/2\to\Z/8$ induces an injection on cohomology since reduction $\Z/8\to\Z/4$ is surjective on cohomology by Kummer products. Conversely, contract $r+1$ times. If $\mu_8\not\subset k$, either $-1$ or a square root of $-1$ in $k$ is a nonsquare killed by $4$ in $k^\times$.
\end{proof}

\begin{proposition}\label{prop:moore-three}
For $t\geqslant2$ there is a split exact sequence of strict sheaves
\[
 0\longrightarrow\mathbf k_{t+2}(3)
 \xrightarrow{\ \nu\ } B(t)[1/(2p)]
 \longrightarrow\mathcal H^{t-1,t}[1/(2p)]\longrightarrow0 .
\]
The retractions $\mathrm{pr}_t\colon B(t)[1/(2p)]\to\mathbf k_{t+2}(3)$ can be chosen simultaneously so that
\[
 \mathrm{pr}_{t+j}(b z)=\mathrm{pr}_t(b)\bar z\qquad (b\in B(t)[1/(2p)],\ z\in K_j,\ j\geqslant0),
\]
where $\bar z$ is the Milnor reduction modulo $3$. We use the same notation for the composites with $B(t)\to B(t)[1/(2p)]$.
\end{proposition}
\begin{proof}
In the stable sequence used in Lemma~\ref{lem:weight-two-generates}, inverting $2p$ kills $\eta_{\mathrm{top}}$, so the image of the first effective cover is generated by $\nu$. Now \eqref{eq:stable-nu} gives exactness. Write $B$ and $\mathcal H$ for the middle and last terms and $M[3]$ for the kernel of multiplication by $3$ on $M$. First assume that $k$ contains a primitive cube root $\zeta$.

\emph{Injectivity modulo $3$.}
Every element of $\mathcal H[3]$ on a field lifts to $B[3]$. Indeed it is the integral Bockstein of a sum of classes $\tau^2 y$ in bidegree $(t-2,t)$, by norm residue, where $\tau\in H^{0,1}(k;\mathbb F_3)$ corresponds to $\zeta$ and $y$ is a product of $t-2$ units. Use integral symbols to lift $y$. By the product rule it suffices to lift the Bockstein of $\tau^2$ in weight two. This class comes from the prime field with $\zeta$ adjoined. There $\mathbf k_4(3)$ is zero by cohomological dimension \cite[I.4.10\textup{(c)}]{MilneADT}. Exactness in weight two thus gives a lift killed by $3$. Extend this lift and multiply by the chosen symbols. The unit to motivic cohomology respects the products, so these are the required lifts. Applying the snake lemma to multiplication by $3$ therefore gives the short exact sequence $0\to\mathbf k_{t+2}(3)\to B/3\to\mathcal H/3\to0$.

\emph{A section modulo $3$.}
Let the Moore spectrum $\mathbf1/3$ be the cofibre of $3\colon\mathbf1\to\mathbf1$ and put $B(t;3)=\hpi^s_{1-t,-t}(\mathbf1/3)$. With $\beta$ the connecting map, the coefficient triangle gives
\[
 0\longrightarrow B/3\longrightarrow B(t;3)
             \xrightarrow{\beta} K_t[3]\longrightarrow0 .
\]
Indeed multiplication by $3$ on the classical mod $3$ Moore spectrum vanishes on the bottom cell, so it factors through the suspended sphere. This factorisation is zero since the first stable homotopy group of the Moore spectrum vanishes by the coefficient sequence. Apply the functor from classical spectra to motivic spectra. Thus inverting $2p$ has no effect on the displayed groups.

Choose $w\in B(1;3)(k)$ with $\beta w=[\zeta]$. This symbol is killed by $3$, since $\zeta$ is a square and the Witt component is zero. The comparison of $w$ with mod $3$ motivic cohomology is $\tau$, since the integral Bockstein is injective in bidegree $(0,1)$. Replace $w$ by $(h/2)w$. This preserves its boundary and comparison, as $h$ acts on both by $2$, and ensures $w\eta=0$ since $h\eta=0$. Consequently multiplication by $w$ factors through $\mathbf k_{t-1}(3)$ and gives a section of
\[
 B(t;3)\longrightarrow\mathcal H^{t-1,t}(\mathbb F_3)
                       \simeq\tau\mathbf k_{t-1}(3).
\]
For $b\in B$ write its comparison modulo $3$ as $\tau a$. The boundary of $wa$ has zero Milnor image by compatibility of coefficient triangles. Since the Witt ring has no odd torsion \cite{Lam}, the map $K_t[3]\to\kk_t^{\mathrm M}[3]$ is injective. Thus $wa\in B/3$ and the short exact sequence modulo $3$ gives a unique $\mathrm{pr}_t(b)$ with
\[
             b\bmod3=\nu \mathrm{pr}_t(b)+wa\quad\text{in }B(t;3).
\]
This defines a retraction. Use the same $w$ in every weight. Multiplying the identity on the right by $z$ gives the formula for $bz$ by uniqueness, since its comparison is $\tau a\bar z$. Only the sphere action on $\mathbf1/3$ is used.

In general put $l=k(\zeta)$. On smooth $U/k$ restrict to $U_l$, apply the retraction and transfer back along $U_l\to U$, dividing by $[l:k]$ modulo $3$. Only the target needs transfers. The sheaf $\mathbf k_{t+2}(3)$ has them by \cite[Theorem~13.1]{MVW}, and the transpose graph of this finite \'etale map commutes with base change. On fields both assertions follow by the degree and projection formulas \cite[Rules R2b--R2d]{Rost}.
\end{proof}
\subsection{The action detected by a quadratic map}
For the $\PP^1$-stabilisation adjunction $\Sigma^\infty\dashv\Omega^\infty$ put $E=\Sigma^\infty Y_r$, $Q=\Omega^\infty E$ and $Q'=\Omega^\infty(E\wedge E)$. Define $q\colon Q\to Q'$ by $q(u)=u\wedge u$, using the reduced diagonal of the parameter space and the pairing of zeroth spaces. Put $D=\fib(q)$. The stable unit $Y_r\to Q$ lifts to $D$ since the suspension $Y_r$ has null reduced diagonal. Also $\Omega_s q$ is pointed nullhomotopic. Its adjoint evaluates both loops at the same time, hence factors through the reduced diagonal of the simplicial circle on the time coordinate. Choose these nullhomotopies. The pointed splitting $\Omega_sD\simeq\Omega_sQ\times\Omega_s^2Q'$ gives on fundamental groups a projection and hence a composite
\begin{equation}\label{eq:hopf}
 H_r\colon A_r\longrightarrow\hpi_2^{\A^1}(D)
        \longrightarrow\hpi_3^{\A^1}(Q')=B(2r)
\end{equation}
where the second arrow restricts to the identity on the fibre summand $\hpi_3^{\A^1}(Q')$.

\begin{lemma}\label{lem:polar}
For $x\in P_r$ and $y\in A_r$, write $x_{\mathrm{MW}}\in K_r$ for the stable image of $x$. For $x=s_r(u_1,\ldots,u_r)$ this is $[u_1]\cdots[u_r]$ \cite[Chapter~6]{Morel}. Up to orientation,
\[
             H_r(x\cdot y-y)=(1-\varepsilon^r)x_{\mathrm{MW}}\,\sigma_r(y)
                      \quad\text{in }B(2r).
\]
The left side is independent of the choices of nullhomotopies up to that orientation.
\end{lemma}
\begin{proof}
Represent $x,y$ locally on $U$ by a loop and a $2$-sphere. Map them to $D(U)$ and write $u,v$ for their projections to $Q(U)$. Addition extends $u\vee v$ over $S^1\times S^2$. By the attaching calculation of Subsection~\ref{sec:detectors}, the action difference is the boundary of the mixed term
\[
 q(u+v)-q(u)-q(v)=u\wedge v+v\wedge u .
\]
On the smash of the axes the first term gives the stable product in the assertion. The second switches the two target factors, acting on $E\wedge E$ by $(-1)^{1\cdot1}\varepsilon^{r^2}=-\varepsilon^r$. The projection in \eqref{eq:hopf} is the identity on the fibre summand, proving the formula independently of the choices.
\end{proof}

\begin{proof}[Proof of Theorem~\ref{thm:two-families}]
After inverting $2p$ write $\sigma_r\alpha_r=a\nu$ with $a=\pm16$ by Lemma~\ref{lem:nu-family}. Then $L=a^{-1}\mathrm{pr}_r\sigma_r$ is a left inverse to $\alpha_r$ by Proposition~\ref{prop:moore-three}.

For odd $r$ define the operation on $T_{2r+2}$ by
\[
        (u,v)\longmapsto s_r(u)\cdot\alpha_r(\{v\})-\alpha_r(\{v\}),
                   \qquad u\in T_r,\quad v\in T_{r+2}.
\]
Here $\{v\}$ is the Milnor symbol of the entries of $v$. The operation is killed by $3$ and multiplicative in the last slot. By the symbol argument preceding Lemma~\ref{lem:nu-family} it induces $\beta_r$ on $\mathbf{k}_{2r+2}(3)$. Local symbol generation gives the assertion about its image.

Since infinite loop spaces have trivial action, $L$ is invariant and $\sigma_r\beta_r=0$. Put $J=\mathrm{pr}_{2r}H_r$. By Lemma~\ref{lem:polar} and the product formula in Proposition~\ref{prop:moore-three},
\[
           J(g\cdot y-y)=\pm 2a\,\bar g L(y).
\]
Indeed $1-\varepsilon^r=h$ acts by $2$ after Milnor reduction. Moving the symbol to the right contributes $\varepsilon^{r^2}$, whose Milnor sign is the sign for moving it back past a class of degree $r+2$. Choose the orientation giving the plus sign. Taking $g=s_r(u)$ and $y=\alpha_r(\{v\})$ gives $J\beta_r=2a\,\id$. Thus
\[
 y\longmapsto\big(L(y),(2a)^{-1}J(y-\alpha_r L(y))\big)
\]
is a left inverse to $\alpha_r\oplus\beta_r$. It is equivariant since $L(g\cdot y)=L(y)$ and the second coordinate changes by $\bar g L(y)$. Contract the underlying splitting to obtain \eqref{eq:two-families}.

\emph{The action on the generated submodule.}
Put $D_u=s_r(u)-1$ and $\theta_0=\alpha_r$. The same symbol argument, using the last slot at each step, gives maps
\[
 \theta_j\colon\mathbf k_{(j+1)r+2}(3)\longrightarrow A_r,\qquad
 \theta_{j+1}(\{u\}v)=D_u\theta_j(v).
\]
Thus $\theta_1=\beta_r$. On the sum of these images $D_u^2=0$ and $D_uD_v=-D_vD_u$ by oddness of $r$. The sum is $M_r$ since $1\pm D_u$ preserve it. The commutators $1+2D_uD_v$ are central. They and the generators have cube one, so the class-two power formula gives exponent dividing $3$. Thus the action factors through $U(\Z/3)$ by Theorem~\ref{thm:oddpowers}.

For $v=(v_1,\ldots,v_{r-1})$ put $w=[v_1]\cdots[v_{r-1}]$. The kernel of $(x,z)\mapsto(\bar x,z)$ on $U(\Z/3)$ is locally generated by $(\eta[a][b]w,0)$. A lift is $s_r(ab,v)s_r(a,v)^{-1}s_r(b,v)^{-1}$ since the repeated entries kill the cross terms modulo $3$. It acts trivially on $M_r$. Indeed $D_{(ab,v)}=D_{(a,v)}+D_{(b,v)}$ by multilinearity and $D_{(a,v)}D_{(b,v)}=0$ by the same repetition.

For each $i$ we have $I^iM_r=\sum_{j\geqslant i}\im\theta_j$ by local symbol generation. Since $I^2$ kills the target of our equivariant quotient, $\theta_0$ and $\theta_1$ give the claimed identification modulo $I^2M_r$. If $K_{3r+2}^{\mathrm M}(F)/3=0$, all higher degrees vanish as well, so the action formula holds on the section over $F$. Over $k(t_1,\ldots,t_{2r+2})$ for $k$ algebraically closed this holds by Corollary~\ref{cor:threshold} and its proof, while residues detect the product of the coordinates.
\end{proof}

\begin{example}\label{ex:three}
For $Y_3=S^{4,3}$ we obtain the following direct summands.
\[
\begin{array}{c|c}
 \text{unstable sheaf} & \text{direct summand}\\ \hline
 \hpi_{5,3}^{\A^1}(Y_3) & \mathbf{k}_2(3)\oplus \mathbf{k}_5(3)\\
 \hpi_{7,5}^{\A^1}(Y_3) & \underline{\Z/3}\oplus \mathbf{k}_3(3)\\
 \hpi_{10,8}^{\A^1}(Y_3) & \underline{\Z/3}
\end{array}
\]
Residues of $\{t_1,t_2,t_3\}$ detect the second summand in the middle row. The summand in the last row lies in the kernel of stabilisation. The common kernel of stabilisation and $H_r$ is not computed here.
\end{example}

\subsection{The symplectic sequence in weight 2}\label{sec:positive}
From now on $k$ may again have characteristic $3$ unless otherwise stated. Write
\[
 E_m=\hpi_{2+m,m}^{\A^1}(Y_2)=(A_2)_{-m},\qquad
 Q_i=\kk_i^Q.
\]
We keep $K_i=\kk_i^{\operatorname{MW}}$ and put $h=1+\langle-1\rangle$. The calculation uses the symplectic sequence
\begin{equation}\label{eq:sp4}
 \mathbf{GW}_4^2\xrightarrow{\varphi} K_4
   \xrightarrow{\partial} A_2\longrightarrow\mathbf{GW}_3^2\longrightarrow0
\end{equation}
of \cite[Section~3]{AFsp}. Asok and Fasel compute the Milnor quotient of $\im\partial$ after three contractions \cite[Lemma~7.2]{AFsp}. We determine $\im\varphi_{-1}$ and show that one contraction detects all relations in $K_4/6hK_4$.

The arithmetic input for the first step is the following vanishing result.

\begin{lemma}\label{lem:conic}
Let $C$ be the conic $X^2+Y^2+Z^2=0$ over $\mathbb Q$. Every class in $K_3^{\operatorname{M}}(\mathbb Q(C))/4$ with zero residue at every closed point of $C$ is zero.
\end{lemma}
\begin{proof}
In this proof $H^i$ denotes \'etale cohomology and $\Z/4(j)=\mu_4^{\otimes j}$. By norm residue and localisation on $C$, the vanishing of all residues lifts the class to $H^3(C;\Z/4(3))$. The Hochschild--Serre spectral sequence gives an exact sequence
\[
 H^3(\mathbb Q;\Z/4(3))\longrightarrow H^3(C;\Z/4(3))
      \xrightarrow{\ \mathrm{tr}\ } H^1(\mathbb Q;\Z/4(2)).
\]
Indeed only rows $0$ and $2$ occur. In total degree $3$ the upper piece embeds in $H^1(\mathbb Q;\Z/4(2))$ and the lower piece comes from the base. The geometric Gysin map of a closed point sends each point above it to the degree-one class. By Shapiro the augmentation induces corestriction on $H^1$ \cite[II, Proposition~1.11 and Example~1.29]{MilneCFT}. Thus trace after Gysin is corestriction. Here we use geometric purity and trace with Galois descent \cite[Sections~13--16 and Theorem~24.1]{MilneEC} and norm residue \cite[VI, Theorem~4.1]{Weibel}.

The trace is a character $\chi$ with constant coefficients $\Z/4$, since the squared twist is trivial. It vanishes at the real place. Indeed put $L=\mathbb R(C)$. As $L(\iu)\simeq\mathbb C(t)$ has $2$-cohomological dimension $1$, \eqref{eq:shapiro} gives
$H^3(L;\mathbb F_2)=\sigma^2 H^1(L;\mathbb F_2)=0$,
since $-1$ is a sum of two squares in $L$. Thus $H^3(L;\Z/4(3))=0$ by the coefficient sequence. All closed points of $C_{\mathbb R}$ have residue field $\C$, so localisation gives $H^3(C_{\mathbb R};\Z/4(3))=0$.

We show that every such character is a sum of corestrictions from quadratic fields splitting $C$. Modulo $2$, its reduction lifts to a character modulo $4$, so its cup square is zero by the Bockstein formula. For the corresponding square class $a$ this says $\{a,-1\}=0$ modulo $2$. Thus $a$ is a norm from $\mathbb Q(\iu)$ by \eqref{eq:shapiro}. Choose a norm preimage. Its quadratic character lifts modulo $4$ by Kummer theory since $\mathbb Q(\iu)$ contains $\mu_4$. Subtract the corestriction of this lift, which vanishes at the real place. The remaining character is the image of a quadratic character under $\Z/2\hookrightarrow\Z/4$, $1\mapsto2$. Its vanishing at the real place means that its square class has a positive rational representative $b$.

By the four-square theorem $b$ is the reduced norm of an element of the Hamilton quaternion algebra over $\mathbb Q$. Unless $b$ is a square we can take the quadratic field generated by this element. It splits the quaternion algebra, hence $C$, and the ordinary norm is $b$. Apply the same coefficient inclusion to the quadratic character of the norm preimage and corestrict. This gives the required remainder. Each of the splitting fields used here gives a closed point of degree $2$, since $C$ has no rational point. The Gysin images therefore remove the trace without changing the class at the generic point.

Finally $H^3(\mathbb Q;\Z/4(3))$ is generated by $\{-1,-1,-1\}$. Indeed restriction to the real place is an isomorphism by \cite[Theorem~I.4.10\textup{(c)}]{MilneADT}, and the indicated class is nonzero modulo $2$ there. Over $\mathbb Q(C)$ the symbol $\{-1,-1\}$ is divisible by $2$, while $\{-1\}$ is killed by $2$. Their product is zero.
\end{proof}

\subsection{The first contraction}
Write $f_{i,j}\colon\mathbf{GW}_i^j\to Q_i$ for the forgetful map and $H_{i,j}\colon Q_i\to\mathbf{GW}_i^j$ for the hyperbolic map. We use Karoubi periodicity in the form
\[
 Q_i\xrightarrow{H_{i,j}}\mathbf{GW}_i^j\xrightarrow{\eta}
 \mathbf{GW}_{i-1}^{j-1}\xrightarrow{f_{i-1,j-1}}Q_{i-1}
\]
and the diagonal identifications $K_i\simeq\mathbf{GW}_i^i$ for $0\leqslant i\leqslant3$, compatible with $\eta$ and with the symbol map to Quillen theory \cite[Section~2.1 and Theorems~4.1.2, 4.1.11 and~4.3.1]{AFKO}. Asok and Fasel \cite[Proposition~4.4, Remark~4.5 and proof of Lemma~4.6]{AFsp} show that contraction decreases both indices by one and commutes with forgetting. The Laurent splitting uses the degree-$1$ symbol of the variable.

\begin{lemma}\label{lem:spmilnor}
The composite of $\varphi_{-1}$ with $K_3\to \kk_3^{\operatorname{M}}$ has image $12\kk_3^{\operatorname{M}}$.
\end{lemma}
\begin{proof}
It suffices to work over the prime field and evaluate on all its extensions. Indeed the symplectic projection and the Laurent splittings commute with field extension by continuity \cite[Lemmas~2.7\textup{(1)}, 2.8\textup{(1)} and~2.10]{HKO}. The Milnor projection of $\varphi$ is forgetting followed by $\psi_4\colon Q_4\to \kk_4^{\operatorname{M}}$, which multiplies Milnor symbols by $\pm6$ \cite[proof of Proposition~3.2]{AFsp}. This persists under contraction by adjoining Laurent variables. On the other hand $f_{i,j}H_{i,j}=1+(-1)^j *$ with $*$ the unshifted duality involution \cite[proof of Lemma~4.2]{AFsp}. Hence
$f_{3,1}H_{3,1}=f_{3,3}H_{3,3}$.
Under the diagonal identification, $\im H_{3,3}=\ker(\eta\colon K_3\to K_2)=hK_3$ by the Milnor--Witt pullback square. Forgetting carries this to the image of $2\kk_3^{\operatorname{M}}$ in $Q_3$. Thus the hyperbolic part already gives exactly $12\kk_3^{\operatorname{M}}$.

Reduce the remaining map modulo $12$ and denote it by $u\colon\mathbf{GW}_3^1\to \kk_3^{\operatorname{M}}/12$. By periodicity it factors through
$J=\ker(f_{2,0}\colon\mathbf{GW}_2^0\to Q_2)$.
We will need the sequence
\begin{equation}\label{eq:orthogonal}
 Q_2\xrightarrow{H_{2,0}}\mathbf{GW}_2^0
       \xrightarrow{\eta}\mu_2\longrightarrow0 ,
\end{equation}
with $\mu_2$ the square roots of unity. Indeed $H_{1,3}\colon Q_1\to\mathbf{GW}_1^3$ is an isomorphism. The preceding term $\mathbf{GW}_1^2$ vanishes since over fields the stable symplectic group is elementary and perfect. The next forgetful map $\mathbf{GW}_0^2\to Q_0$ is multiplication by $2$. Under $H_{1,3}$ the forgetful map $f_{1,3}$ becomes squaring on units.

Over $\mathbb Q$ a lift of the generator in \eqref{eq:orthogonal} is the square of the isometry $-1$ of $\langle1\rangle$ under the ring product. Its forgetful image is $\{-1,-1\}$ under $Q_2\simeq \kk_2^{\operatorname{M}}$. This is nonzero modulo $2$ at the real place, whereas $f_{2,0}H_{2,0}$ doubles by duality. The lift persists under base change. In positive characteristic take any lift over $\mathbb F_p$, where $K_2^{\operatorname{M}}=0$. Thus $\im f_{2,0}$ is generated by doubles and $\{-1,-1\}$.

Since $Q_2=\kk_2^{\operatorname M}$ by Matsumoto, the twice contracted $\psi_4$ acts on all of $Q_2$ by $\pm6$. Thus $u_{-1}=\pm6f_{2,0}\bmod12=0$ by the description of $\im f_{2,0}$. Put $U=\im u$, so $U_{-1}=0$. The map $J\to U$ kills
$J\cap\im H_{2,0}=H_{2,0}(\kk_2^{\operatorname{M}}[2])$.
Indeed on fields the integral Bockstein maps $H^{1,2}(-;\mathbb F_2)$ onto $\kk_2^{\operatorname{M}}[2]$, sending the generators $\tau\{a\}$ to $\{-1,a\}$ \cite[VI, Theorem~4.1]{Weibel}. Their images in $U$ define a pointed map from $\Gm$, zero since $U_{-1}=0$.

Thus $u$ factors through the image of $J$ in $\mu_2$. Identifying $\mu_2$ with $\underline{\Z/2}$, the calculation of $f_{2,0}$ identifies this image with
\[
 S=\ker\bigl(\underline{\Z/2}\xrightarrow{\ 1\mapsto\{-1,-1\}\ }\mathbf k_2(2)\bigr).
\]
In positive characteristic $S$ is constant and $K_3^{\operatorname M}(\mathbb F_p)=0$. In characteristic zero $1\in S(F)$ exactly when the conic $C$ of Lemma~\ref{lem:conic} has an $F$-point. By unramifiedness $1\in S(C)$. Its image in $(\kk_3^{\operatorname M}/12)(C)$ is killed by $2$ and zero modulo $4$ by that lemma, hence zero. Pull back to any $F$-point.
\end{proof}

\Needspace{4\baselineskip}\begin{proposition}\label{prop:positive}
In \eqref{eq:sp4} we have $\im\varphi_{-1}=6hK_3$.
\end{proposition}
\begin{proof}
For any abelian sheaf $D$ the operation $a\mapsto a(uv)-a(u)-a(v)$ gives a natural map $D_{-1}\to D_{-2}$. On Milnor--Witt theory it is multiplication by $\eta$, by the relation for $[uv]$. The fourth contraction of $\mathbf{GW}_4^2$ is $\mathbf{GW}_0^2=\underline{\Z}$, so the fifth vanishes. Applying the difference four times to $\varphi_{-1}$ gives $\eta^4\varphi_{-1}=0$ in $K_{-1}=\mathbf W$ by naturality. On $K_3$ this map $\eta^4$ is Witt projection followed by the inclusion $\mathbf I^3\subset\mathbf W$. Its kernel is $hK_3$, on which Milnor reduction is injective with image $2\kk_3^{\operatorname{M}}$. Lemma~\ref{lem:spmilnor} now gives $\im\varphi_{-1}=6hK_3$.
\end{proof}

\subsection{Before contraction}\label{sec:before}
The slice calculation of R{\"o}ndigs, Spitzweck and {\O}stv{\ae}r \cite{RSO2} isolates the two terms that can escape detection by symbols. We use the quaternion norm in the first slice to detect maps from $\mathbf{GW}_4^2$ by one contraction. As in Section~\ref{sec:contract}, write $\sigma$ for $\{-1\}$ and for its reduction modulo $2$. Put
\[
 \mathcal N=\ker\bigl(\mathbf{k}_1(2)\xrightarrow{\ \sigma^2\ }\mathbf{k}_3(2)\bigr).
\]
Its contraction is the sheaf $S$ of Lemma~\ref{lem:spmilnor}. Over a field $F/k$, $\mathcal N(F)$ consists of the square classes represented by the reduced norm $q$ of the quaternion algebra $(-1,-1)_F$. Indeed, $\{-1,-1,a\}=0$ modulo $2$ precisely when the threefold Pfister form $q\otimes\langle1,-a\rangle$ is hyperbolic, equivalently when $q$ represents $a$ (cf.~Lemma~\ref{lem:ann}). This includes the isotropic case.

\begin{lemma}\label{lem:norm-test}
If $D$ is a strict sheaf with $D_{-1}=0$,
then every homomorphism $\mathcal N\to D$ is zero.
\end{lemma}
\begin{proof}
On the open $U=\{q\ne0\}\subset\A^4$ the square class of $q$ is a section of $\mathcal N$, as one sees at the generic point. We have $D(U)=D(\A^4)=D(k)$ by unramifiedness and homotopy invariance, since all residues take values in twists of $D_{-1}=0$ \cite[Chapter~2]{Morel}. The image of this section is therefore constant, and vanishes at the identity quaternion. Evaluation on $U(F)$ gives every element of $\mathcal N(F)$ for every field $F/k$, proving the claim.
\end{proof}

Put $\mathcal V=\mathcal H^{0,2}$ with integral coefficients. By Laurent splitting $\mathcal V_{-1}=\mathcal H^{-1,1}=0$. Moreover $\mathcal V$ is uniquely divisible \cite[Exercise~VI.4.6\textup{(a)}]{Weibel}. For $\ell$ invertible in $F$, multiplication by $\ell$ is injective since $H^{-1,2}(F;\mathbb F_\ell)=0$. The injection $\mathcal V(F)/\ell\hookrightarrow\mu_\ell^{\otimes2}(\overline F)$ factors through $\mathcal V(\overline F)/\ell=0$ by \cite[Theorem~A.3.1]{KahnDiv}. At the characteristic prime use vanishing below the diagonal \cite[Theorem~1.1]{GL}.

\begin{proposition}\label{prop:conservative}
There is an epimorphism of strict sheaves
\[
       \mathbf{GW}_4^2 \longrightarrow\mathcal V\oplus\mathcal N .
\]
For a homomorphism $u$ from $\mathbf{GW}_4^2$ to any strict sheaf $M$ one has
\[
 \begin{aligned}
 u_{-1}=0 &\quad\Longleftrightarrow\quad u\text{ factors through }\mathcal V,\\
 u_{-2}=0 &\quad\Longleftrightarrow\quad u\text{ factors through }\mathcal V\oplus\mathcal N .
 \end{aligned}
\]
Factorisations are unique. Thus the first contraction detects maps to $M$ if $M(F)$ has no nonzero divisible subgroup for any function field $F/k$.
\end{proposition}
\begin{proof}
\emph{The slice filtration.}
Let $C\subset\mathbf{GW}_4^2$ be generated by products of four units with the symplectic generator of $\mathbf{GW}_0^{-2}$ and of two units with $\eta_{\mathrm{top}}^2\in\mathbf{GW}_2^0(k)$, the image of the square of the classical stable Hopf element. These are the images of maps from $K_4$ and $K_2$, respectively. Let $p$ be the exponential characteristic. In bidegree $(0,-2)$ the comparison $\mathrm{kq}\to\mathrm{KQ}$ gives $\mathbf{GW}_4^2[1/p]$ by the first assertion of \cite[Theorem~2.40]{RSO2}. By \cite[Lemma~2.35]{RSO2} the image from $\hpi^s_{0,-2}(f_2\mathrm{kq})[1/p]$ is exactly $C[1/p]$. Indeed the group mapping to it is an extension of $\mathbf k_2(2)$ by $(\kk_4^{\operatorname M}/\sigma^3\kk_1^{\operatorname M})[1/p]$, with the indicated twofold products lifting generators of the quotient and the fourfold products generating the subobject. The next two steps \cite[Lemmas~2.38 and~2.39]{RSO2} give
\[
 0\longrightarrow\mathcal N\longrightarrow
        (\mathbf{GW}_4^2/C)[1/p]\longrightarrow\mathcal V\longrightarrow0 .
\]
Indeed the first quotient is the kernel of multiplication by $\sigma^2$ on $\mathbf k_1(2)$ under $\tau^2\colon\mathcal H^{1,1}(\mathbb F_2)\simeq\mathcal H^{1,3}(\mathbb F_2)$, where $\tau$ is the class of $-1$ in bidegree $(0,1)$. In the zeroth slice the map out of $\mathcal V$ in \cite[Lemma~2.39]{RSO2} factors through reduction modulo $2$, hence vanishes. This accounts for the term $\mathcal V$ in \cite[\textup{(1.2)}, cf.~Remark~2.41]{RSO2}. We do not assume that it vanishes. Since $2\mathcal N=0$ and doubling is invertible on $\mathcal V$, lifting half a section locally and doubling the lift gives a canonical splitting.

For passage to sheaves, smooth pullback $g^*$ commutes with both covers by adjunction since $g^*$ and $g_\sharp$ preserve effective and very effective generators. Generic pullback preserves both classes of objects as well. Test the counit on generators and their nonnegative simplicial suspensions, allowing all simplicial shifts in the effective case. These descend to an open of a smooth model. The bijections on morphism sets pass to the limit by \cite[Lemma~2.8\textup{(1)}]{HKO}, giving equivalences of mapping spaces. This identifies the filtration and products on function fields, which detect exactness of strict sheaves.

\emph{The characteristic prime.}
It remains to show that $p$ acts invertibly on $\mathbf{GW}_4^2/C$. Suppose $p>2$ and work $p$-locally over $F/k$. Put $G=\mathrm{GW}_4^2(F)_{(p)}$, $Q=Q_4(F)_{(p)}$ and let $I\subset Q$ be the image of Milnor theory. Write $f=f_{4,2}$ and $H=H_{4,2}$. By \cite[Lemma~2.1.3]{AFKO}, $Hf=h=2$ on $G$ since $F$ is nonreal and $2$ is invertible in $\Z_{(p)}$. Now $f(C(F)_{(p)})=2I$. Indeed $2\eta_{\mathrm{top}}=0$, the symplectic generator has rank two and forgetting sends unit products to Quillen products \cite[\S4.2]{AFKO}. Applying $H$ and cancelling $2$ gives $C(F)_{(p)}=H(I)$. In particular $fH(I)\subseteq I$, and the composite
\[
      G/H(I)\ \xrightarrow{\ f\ }\ Q/I\
          \xrightarrow{\ H/2\ }\ G/H(I)
\]
is the identity. By \cite[Theorem~8.1]{GL}, $Q/I$ is uniquely $p$-divisible, hence so is its retract $G/C(F)_{(p)}$. The kernel and cokernel of multiplication by $p$ vanish both $p$-locally and after inverting $p$. Thus the split sequence identifies $\mathbf{GW}_4^2/C$ with $\mathcal V\oplus\mathcal N$ integrally.

\emph{Detection.}
If $u_{-2}=0$, then also $u_{-4}=0$, so $u$ kills both sets of generators of $C$ by the symbol property. Conversely both summands of the quotient have zero second contraction. If $u_{-1}=0$, then $u_{-2}=0$ and $u$ factors through the displayed quotient. Exactness gives $(\im u)_{-1}=0$, so Lemma~\ref{lem:norm-test} applied to $\mathcal N\to\im u$ kills the second summand. The converse follows from $\mathcal V_{-1}=0$.
\end{proof}

\begin{corollary}\label{cor:two-contraction}
For $D=K_4/6hK_4$ a homomorphism $\mathbf{GW}_4^2\to D$ is determined by its first contraction. The nonzero projection to $\mathcal N$ has zero second contraction.
\end{corollary}
\begin{proof}
By the Milnor--Witt pullback \cite[Theorem~5.4]{GSZ}, $D$ embeds in $\mathbf I^4\oplus\kk_4^{\operatorname M}/12$. A divisible subgroup projects trivially to the second factor. Its Witt components lie in $2^j I^4(F)\subseteq I^{4+j}(F)$ for every $j$, hence vanish by the Arason--Pfister theorem \cite{AP}. Apply Proposition~\ref{prop:conservative}. For the last assertion take the class of $t$ over $k(\sqrt{-1})(t)$.
\end{proof}

\begin{theorem}\label{thm:zero-contraction}
The image of $\varphi$ in \eqref{eq:sp4} is $6hK_4$. For every $m\geqslant0$ there is a natural exact sequence
\[
 0\longrightarrow K_{4-m}/6hK_{4-m}
  \xrightarrow{\partial_{-m}} E_m
  \longrightarrow\mathbf{GW}_{3-m}^{2-m}\longrightarrow0 .
\]
The right term is $\underline{\Z/2}$ for $m=3$ and zero for $m\geqslant4$. We have $E_4\simeq\mathbf{GW}/(6h)$ and $E_m\simeq\mathbf W$ for $m\geqslant5$, recovering the calculation at $m=5$ in the proof of \cite[Lemma~7.3]{AFsp}. For $m\geqslant1$,
\[
 E_m[1/2]\simeq\mathbf W[1/2]\oplus \kk_{4-m}^{\operatorname M}/3 .
\]
These statements include formally real fields and require no inversion of the exponential characteristic.

Write $T'_4=\im\partial$ and $S'_4=T'_4/\partial(\mathbf I^5)$ as in \cite[Theorem~3.3]{AFsp}. Then
\[
 T'_4\simeq K_4/6hK_4
   \simeq\mathbf I^4\times_{\kk_4^{\operatorname{M}}/2}
       (\kk_4^{\operatorname{M}}/12),\qquad
 S'_4\simeq\kk_4^{\operatorname{M}}/12 .
\]
In particular $\partial$ is injective on $\mathbf I^5$.
\end{theorem}
\begin{proof}
The composite $\mathbf{GW}_4^2\to K_4\to K_4/6hK_4$ has zero first contraction by Proposition~\ref{prop:positive}. It vanishes by Corollary~\ref{cor:two-contraction}. Conversely $\partial\circ 6h=0$ by Lemma~\ref{lem:sl-comm}. Exactness of contraction gives all the sequences, since $6h$ acts by the same operator on each Laurent summand. The sheaf $\mathbf{GW}_0^3=\underline{\Z/2}$ contracts to zero, and $h$ acts trivially on $K_i=\mathbf W$ for $i<0$.

In the Milnor--Witt pullback \cite[Theorem~5.4]{GSZ}, the element $6h$ acts by zero on $\mathbf I^4$ and by $12$ on $\kk_4^{\operatorname{M}}$. Since Milnor reduction is surjective, the image of multiplication by $6h$ is exactly $0\times 12\kk_4^{\operatorname{M}}$. The quotient therefore has the stated form. Projection to the Milnor component has kernel $\mathbf I^5$, giving the assertion about $S'_4$.

By Karoubi periodicity the right terms at $m=2,1$ are successively extensions of subgroups of the preceding term at $m+1$ by quotients of $Q_{3-m}/2$, since $f_{1,3}$ and $f_{2,0}$ hit doubles. They vanish after inverting $2$. For all $m\geqslant0$ the left term then becomes $\mathbf W[1/2]\oplus\kk_{4-m}^{\operatorname M}/3$ by the pullback and $\mathbf I[1/2]=\mathbf W[1/2]$.
\end{proof}

Outside characteristic $3$, the map $\chi_2$ of Corollary~\ref{cor:six} is injective exactly when $\mu_4\subset k$. In the pullback it is $x\mapsto(0,\pm2x)$ by Lemma~\ref{lem:sl-comm}. Its kernel is the image modulo $6$ of $\kk_4^{\mathrm M}[2]=\{-1\}\kk_3^{\mathrm M}$ by the same Bockstein calculation as in Lemma~\ref{lem:spmilnor}. This image vanishes if $-1$ is a square, and otherwise its third contraction contains the nonzero class of $-1$. Over $\mathbb F_5$ only the unstable map is injective.

If $\operatorname{cd}_2 F(\iu)\leqslant3$, already integrally
$\ker(A_2(F)\to\mathrm{GW}_3^2(F))\simeq I^4(F)\oplus K_4^{\operatorname M}(F)/3$.
Indeed $K_4^{\operatorname M}(F(\iu))$ is divisible by $4$ by norm residue, so taking norms gives $2K_4^{\operatorname M}(F)=4K_4^{\operatorname M}(F)$. Thus the Witt class determines the mod $4$ component. For real closed $F$ every unit is a cube and signature identifies the kernel with $16\Z$.

\subsection{Stabilisation in weight two}
\begin{corollary}\label{thm:stab2}
After inverting the exponential characteristic $p$ there are exact sequences
\[
\begin{gathered}
 0\longrightarrow\ker\sigma_2\longrightarrow A_2
 \xrightarrow{\sigma_2} B(2)\longrightarrow \mathbf{k}_4(2)\longrightarrow0,\\
 0\longrightarrow\mathbf I^5\longrightarrow\ker\sigma_2
       \longrightarrow \im\big(\sigma\colon\kk_3^{\operatorname M}
                      \to\kk_4^{\operatorname M}/12\big)\longrightarrow0 .
\end{gathered}
\]
Here $\sigma=\{-1\}$. The last image is killed by $2$ and vanishes exactly when $\mu_8\subset k$. Thus after inverting $2p$ the map $\sigma_2$ is surjective with kernel $\mathbf W[1/(2p)]$. Over a nonreal field it and all its contractions are then isomorphisms.
\end{corollary}
\begin{proof}
Looping the model for the second shift of Grothendieck--Witt theory \cite[Theorems~1.3 and~8.2]{ST} identifies $\Omega^\infty\Sigma^{3,2}\mathrm{KQ}$ with the stable symplectic group $\mathrm{Sp}$. The inclusion $\SL_2\to\mathrm{Sp}$ induces an isomorphism on the first sheaf and the given epimorphism on the second \cite[Section~2 and Theorem~3.3]{AFsp}.

The adjoint of this inclusion is the unit multiplied by $\lambda\in\hpi_{0,0}^{s}(\mathrm{KQ})(k)=\mathbf{GW}(k)$. After two contractions the isomorphism on $K_2$ is multiplication by $\lambda$ on $\mathbf{GW}$ by adjunction. Hence $\lambda$ is a unit. Use it to identify the right terms below, suppressing $[1/p]$.
\[
\begin{tikzcd}[arrow style=tikz,column sep=1.1em]
 0\ar[r]&T'_4\ar[r]\ar[d]&A_2\ar[r]\ar[d,"\sigma_2"]&
 \kk_3^{\mathrm{Sp}}\ar[r]\ar[d,"\sim"]&0\\
 0\ar[r]&\kk_4^{\operatorname{M}}/24\ar[r,"\nu"]&B(2)\ar[r]&
 \hpi_{-1,-2}^{s}(\mathrm{KQ})\ar[r]&0 .
\end{tikzcd}
\]
The bottom row follows from \cite[Theorems~2.33 and~4.1]{RSO2}. By Lemma~\ref{lem:sl-comm} the left arrow is Milnor projection followed, up to sign, by doubling from mod $12$ to mod $24$. For $p=3$ these moduli become $4$ and $8$, respectively. In both cases the cokernel of doubling is $\mathbf{k}_4(2)$ and its kernel is the image of $\kk_4^{\operatorname M}[2]=\sigma\kk_3^{\operatorname M}$. This image vanishes precisely when $-1$ is a fourth power, equivalently a twelfth power, as is seen by contracting three times for necessity. Apply Theorem~\ref{thm:zero-contraction} and the snake lemma.

Finally $\mathbf I^5[1/2]=\mathbf W[1/2]$, zero over a nonreal base since some Pfister form $2^a\langle1\rangle$ is hyperbolic. Contraction preserves the isomorphism.
\end{proof}

\begin{corollary}\label{cor:hopflower}
For $j\geqslant2$ the Hopf map induces a natural isomorphism
$\hpi_j^{\A^1}(Y_2)\xrightarrow{\ \sim\ }\hpi_j^{\A^1}(Y_1)$
and the $P_1$-action on the target is trivial. In particular the exact sequences of Theorem~\ref{thm:zero-contraction} apply to $A_1$ and all its contractions.
\end{corollary}
\begin{proof}
The $\Gm$-torsor $\A^2\setminus0\to\PP^1$ gives the isomorphisms since $\B\Gm$ is a local $1$-type \cite[Lemma~2.2]{Du}, \cite[Theorem~6.53]{Morel}. The action $\SL_2\times\PP^1\to\PP^1$ restricts to this map on the first factor via the first column, and to the identity on the second. In the localised product loops from the second factor fix the higher sheaves from the first. Both map onto the corresponding sheaves of $\PP^1$, giving triviality.
\end{proof}

\section{Splittings and relations in weight 2}\label{sec:splittings}
For the splittings in \hyperref[main:positive]{Theorem~C}, write the sequence of Theorem~\ref{thm:zero-contraction} as follows for $m\geqslant0$.
\[
  0\longrightarrow D'_m\longrightarrow E_m\longrightarrow Q'_m\longrightarrow0,
  \qquad D'_m=K_{4-m}/6hK_{4-m},\quad Q'_m=\mathbf{GW}_{3-m}^{2-m}.
\]
We identify $D'_m$ with its image using $c_*$, which differs from the boundary by a unit (Lemma~\ref{lem:sl-comm}). Write $\rho=[-1]$ and use $\eta$ for the natural difference on contractions. On homotopy modules it is multiplication by the Hopf element, by the Laurent splitting and the relation for $[uv]$ \cite[proof of Lemma~4.6]{AFsp}.

\subsection{The simplicial Hopf class}
\begin{theorem}\label{thm:hopfsplit}
There is a class $y\in E_2(k)$ satisfying
\begin{equation}\label{eq:normalhopf}
      2y=\rho^2\in D'_2(k),\qquad
      \eta^2 y=2+2h\in E_4(k)=\mathrm{GW}(k)/(6h).
\end{equation}
At $m=3$, $\eta y+\rho$ splits the sequence by lifting the generator of $\underline{\Z/2}$. At $m=0,1,2$ there is no additive section.
\end{theorem}
\begin{proof}
\emph{Construction and polarisation.}
Let $G=\Loc\SL_2$ and let $i\colon\Sigma_s T_2\to G$ induce the identification used to define $c_*$ after localisation. Since localisation preserves products, $G$ is a group object in Nisnevich spaces. Form $\B G$ there, so that $G\simeq\Omega_s(\B G)$, and let $j\colon\Sigma_s G\to\B G$ be the counit. For the simplicial Hopf map $a\colon S^3_s\to S^2_s$, the adjoint of
\[
 \Sigma_s^3 T_2\xrightarrow{a\wedge 1}
 \Sigma_s^2 T_2\xrightarrow{\Sigma_s i}\Sigma_s G
                 \xrightarrow{j}\B G
\]
gives $y\in E_2(k)$. Precomposition by $a$ on sections, followed by sheafification, defines a quadratic operation
$q\colon K_2=\hpi_2^{\Nis}(\B G)\to\hpi_3^{\Nis}(\B G)=A_2$.
Choose the sign of $a$ so that its polarisation is the Samelson product in our commutator convention.

Indeed, for the inclusions $i_1,i_2$ into $S_s^2\vee S_s^2$, the difference $(i_1+i_2)a-i_1a-i_2a$ is zero on projection to the product. It is therefore a multiple of the attaching map \cite[Example~4.52]{Hatcher}. Folding gives $(4-2)a$, since postcomposition by degree two multiplies the Hopf invariant by four. The folded attaching map is $\pm2a$ \cite[p.~474, before Corollary~4J.4]{Hatcher}, so the multiple is $\pm1$. Adjunction turns this Whitehead product into the Samelson product. On symbols the latter is the commutator on $G$ evaluated on the two pairs of units. By bilinearity and symbol generation,
\[
       q(x+x')-q(x)-q(x')=c_*(xx'),\qquad q(2x)=4q(x).
\]
Let $Y\colon K_2\to A_2$ be the homomorphism determined by $y$ via the symbol property. We use the equality $Y(x)=q(x)$ only on pure symbols $x=[u][v]$, where it holds by construction. For this $x$ we get $2Y(x)=c_*(x^2)=c_*(\rho^2x)$ since $\varepsilon\rho=\rho$ and $[u]^2=[u]\rho$. This proves the first relation.

\emph{Detection after two differences.}
We show that $\eta^2 y$ is nonzero even over an algebraic closure. Work stably at the prime $2$. The cofibres of the skeletal bar filtration of $\B G$ are $\Sigma_s^n G^{\wedge n}\simeq S^{4n,2n}$ for $n\geqslant1$, since the degeneracies insert a unit. Its first stage is $j$. In stable degree $(5,2)$ the only possible kernel of $j_*$ comes from the attaching map of the second stage
$S^{7,4}\longrightarrow S^{4,2}$.
Indeed for $n\geqslant3$ the simplicial degree of $S^{4n-1,2n}$ is $2n-1>3$, so the corresponding groups vanish by stable connectivity \cite{MorelStable}. Motivic spheres are compact. The stable attaching map belongs to the stem $(3,2)$, generated at $2$ by $\nu$ and annihilated by $\eta$ \cite[Theorem~5.5 and Remarks~5.7--5.8]{RSO1}. Hence $\eta$ kills this kernel.

After identifying $\Sigma_s G$ by $\Sigma_s i$, the stabilised suspension of $y$ and the topological Hopf element $\eta_{\mathrm{top}}$ agree after $j$ by construction. Two differences stabilise to multiplication by $\eta^2$, since the mixed stable component of multiplication on $\Gm$ is its Hopf construction. Thus $\eta^2 y$ stabilises, up to orientation, to $\eta^2\eta_{\mathrm{top}}=12\nu\ne0$ by \cite[Remarks~5.7--5.8]{RSO1}. This use of the stable calculation is entirely at $2$ and includes characteristic $3$.

\emph{The rank and Witt class.}
Over $\overline k$ we have $D'_3(\overline k)=0$ by divisibility of $\overline k^\times$ and vanishing of $I(\overline k)$. Thus $\eta y$ generates $E_3(\overline k)=\Z/2$. Its next difference is nonzero of order two, so $w=\eta^2y$ has rank $6$ modulo $12$. To determine its Witt class we use the symplectic sequence.

Let $g_a$ denote conjugation by $\operatorname{diag}(a,1)$ on $G$ and put $l=\langle a\rangle$. On $K_2$ it acts by $l$ and on the subsheaf $\im\partial$ of $A_2$ it acts trivially \cite[Lemmas~4.6--4.8, Corollary~4.9 and the discussion before Proposition~6.3]{AFsp}. The two degrees come from $\operatorname{diag}(1,a^{-1})$ and $\operatorname{diag}(1,a^{-1},1,a^{-1})$ on the punctured affine spaces of dimensions $2$ and $4$, respectively. In particular the latter determinant is a square.

Take $x=[u][v]$. The symbol $[au][v]$ is $[a][v]+lx$. Applying the polarisation formula, naturality of $q$ under $g_a$ and additivity of $Y$ gives
$Y(lx)=g_aY(x)+c_*(l[a]\rho x)$.
For fixed $a$ this is an identity of homomorphisms in $x$, since it holds on symbols. Precompose with $\eta^2\colon K_4\to K_2$. The composite $Y\eta^2$ is represented by $w$ and equals $c_*(w\,\cdot\,)$. Thus
\[
 (l-1)w=l(l-1)(h-2)=2(l-1)
                         \quad\text{in }\mathbf{GW}/(6h).
\]
Here $\eta^2[a]\rho=(l-1)(h-2)$, $l^2=1$ and $(l-1)h=0$. We may do this on the split torus itself, so the identity holds with $a$ the universal unit. Passing to $\mathbf W(k(a))$ and taking the second residue at $a=0$ gives $w=2$ in $\mathbf W(k)$. Here the residue sends $\langle a\rangle$ times a constant form to that form and kills constants. Together the Witt class and rank modulo $12$ detect $\mathbf{GW}/(6h)$, giving $w=2+2h$.

\emph{Splitting.}
Since $Q'_3$ is constant, $\eta y$ maps to its generator already over $k$. The first relation and $\eta\rho^2=-2\rho$ give $2(\eta y+\rho)=0$, as required. A section at $m=2$ would contract to a section $Q'_3\to E_3$ whose values have zero next difference by naturality and $Q'_4=0$. Over $\overline k$ the only lift is $\eta y$, contradicting the second relation. A section at $m=0$ or $1$ would contract to one at $m=2$.
\end{proof}

\subsection{The two nonsplit middle terms}
\begin{theorem}\label{thm:middle}
For $m=1,2$ the class of $0\to D'_m\to E_m\to Q'_m\to0$ has order exactly $2$ in $\operatorname{Ext}^1_{\mathrm{Ab}_{\Nis}}(Q'_m,D'_m)$. The middle terms admit presentations
\[
\begin{aligned}
 E_1 &\simeq
 \frac{D'_1\oplus K_1}
 {\big\langle \big((2+2h)x+\rho^2 a,-\eta^2 x-2a\big) : x\in K_3,\ a\in K_1\big\rangle},\\[3pt]
 E_2 &\simeq
 \frac{D'_2\oplus(K_1/2)\oplus\underline{\Z}}
 {\big\langle \big(3h x+n\rho^2,-\eta x,-2n\big) : x\in K_2,\ n\in\underline{\Z}\big\rangle}.
\end{aligned}
\]
The first coordinate gives the inclusion of $D'_m$. If $-1$ is a square, both presentations reduce to
\[
 E_m\simeq(\underline{\Z/2})^{m-1}\oplus
 \frac{D'_m\oplus(K_1/2)}
      {\langle (3h x,-\eta^{3-m}x) : x\in K_{4-m}\rangle}.
\]
\end{theorem}
\begin{proof}
\emph{The quotients.}
Let $y\in E_2(k)$ be the Hopf class of Theorem~\ref{thm:hopfsplit} and let $\bar y$ denote its image in $Q'_2(k)$. We proved that $2\bar y=0$ and that $\eta\bar y$ generates $Q'_3(k)$. By Karoubi periodicity,
\[
 0\longrightarrow \kk_1^{\operatorname{M}}/2\xrightarrow{H_{1,0}} Q'_2
       \xrightarrow{\eta}\underline{\Z/2}\longrightarrow0 .
\]
Indeed $f_{1,3}$ has image the squares, as in \eqref{eq:orthogonal}. The class $\bar y$ splits this sequence. Forgetting kills $H_{1,0}$ since duality inverts units. On the constant quotient forgetting is injective, since the isometry $-1$ of the unit line maps to $-1$. A second use of periodicity gives
\[
 0\longrightarrow R\xrightarrow{H_{2,1}} Q'_1
       \xrightarrow{\eta} \kk_1^{\operatorname{M}}/2\longrightarrow0,\qquad
 R=\kk_2^{\operatorname{M}}/(2\kk_2^{\operatorname{M}}+\langle\{-1,-1\}\rangle).
\]
Identify $\kk_1^{\operatorname{M}}/2$ with its image in $Q'_2$. For $R$ use Lemma~\ref{lem:spmilnor} on $\im f_{2,0}$ and Matsumoto's theorem.

The class $\bar y$ determines a map $\xi\colon K_1\to Q'_1$ by the symbol property. Its composite to $\kk_1^{\operatorname{M}}/2$ is reduction. Indeed maps from $K_1$ are detected on the contracted generator, and there the composite is $\eta\bar y$. Thus $\xi\eta\colon K_2\to Q'_1$ takes values in $R$. As a map to $R$ it is again reduction. Its second contraction takes the universal generator to $\eta\bar y$ by naturality of the difference. The map $R_{-2}\to(Q'_1)_{-2}$ is an isomorphism since $(\kk_1^{\operatorname{M}}/2)_{-2}=0$, and $R_{-2}=\underline{\Z/2}$ since the extra symbol subgroup is an image of the constant sheaf. This proves the assertion. In particular $\xi$ is epic, so $2\bar y=0$ implies $2Q'_1=0$ as well. Both extension classes are therefore killed by $2$, and neither vanishes by Theorem~\ref{thm:hopfsplit}.

\emph{The two presentations.}
The class $y$ defines $\lambda_1\colon K_1\to E_1$ lifting $\xi$. Its double is multiplication by $\rho^2$ into $D'_1$, and $\lambda_1\eta^2$ is multiplication by $2+2h$, by the symbol property and \eqref{eq:normalhopf}. We claim that
$\ker\xi=2K_1+\eta^2K_3$.
Indeed testing in $\kk_1^{\operatorname{M}}/2$ reduces any relation modulo $2K_1$ to $\eta x$. Testing in $R$ places $x$ in $2K_2+\eta K_3+\underline{\Z}\rho^2$. The extra generator contributes only $\eta\rho^2=-2\rho$. Conversely both indicated summands lie in the kernel. This proves the first presentation.

For the second take $\delta=\eta y+\rho$. By \eqref{eq:normalhopf}, $2\delta=0$ and $\eta\delta=3h$. Thus $\delta$ defines $\lambda_2\colon K_1/2\to E_2$, lifting reduction to the summand $\kk_1^{\operatorname{M}}/2$ of $Q'_2$ by contraction. Its composite with $\eta\colon K_2\to K_1/2$ is multiplication by $3h$ into $D'_2$. Lift the generator of the constant summand of $Q'_2$ by $y$ itself. These lift all relations in the quotient and $D'_2$ injects, proving the formula. When $-1$ is a square, $h=2$ and $\rho^2=0$ as in Corollary~\ref{cor:shorter}.
\end{proof}

For example, over $\mathbb C$ the relation at $m=1$ on $x=[t_1][t_2][t_3]$ has first component of order $2$, detected by three successive Milnor residues giving $6$ modulo $12$.
\begin{corollary}\label{cor:squares}
For a field $F/k$, the sequence of Theorem~\ref{thm:zero-contraction} splits on $F$ as a sequence of abelian groups
\begin{enumerate}
\item at $m=1$ precisely when every element of $F$ is a sum of four squares,
\item at $m=2$ precisely when $-1$ is a sum of two squares in $F$.
\end{enumerate}
In particular the first sequence splits over $\mathbb Q_2$ and the second does not. Over a base containing a square root of $-1$ both sequences split on every field extension, although neither splits as a sequence of sheaves.
\end{corollary}
\begin{proof}
Since $Q'_m(F)$ is an $\mathbb F_2$-vector space, a section exists precisely when doubling lifts gives the zero map $Q'_m(F)\to D'_m(F)/2$. By Theorem~\ref{thm:middle} and $6hK_i\subseteq2K_i$, the obstructions are $\rho^2[u]\bmod2$ for all units $u$ at $m=1$, and $\rho^2\bmod2$ at $m=2$ since the $K_1^{\operatorname M}/2$ summand already lifts with exponent two. Apply Lemma~\ref{lem:rho}.

Each odd residue modulo $8$ is a sum of four squares. A unit congruent to $1$ modulo $8$ is a square in $\mathbb Q_2$, and multiplication by $2$ preserves the set of sums of four squares by pairing the variables. This treats all nonzero elements. But $x^2+y^2+z^2=0$ has no primitive solution modulo $4$, excluding two squares for $-1$.
\end{proof}

At $m=1$ the obstruction image is $F^\times/\operatorname{Nrd}((-1,-1)_F^\times)$ since $\eta\rho^2=-2\rho$ and the quaternion reduced norm $\operatorname{Nrd}$ is the four-square form. Thus the first sequence splits over $F(t)$ exactly when the second splits over $F$. A hyperbolic norm is universal, while nonzero anisotropic norm values have even $t$-adic order.

\subsection{Sections compatible with field embeddings}
\begin{theorem}\label{thm:equivariant}
For $m=0,1,2$ and any integer $d\geqslant1$, the sequence of Theorem~\ref{thm:zero-contraction} admits a natural additive section on fields of transcendence degree at most $d$ over $k$, with all $k$-embeddings, if and only if
\[
                     \operatorname{cd}_2 k+d\leqslant 3-m .
\]
Then sections are unique on each field for $m=1,2$. For $m=0$ even natural sections can vary.

The criterion is unchanged for additive sections chosen independently over $L(t_1,\ldots,t_d)$ for each finite extension $L/k$, equivariant under all $L$-automorphisms and, if $|L|<\infty$ and $d=1$, also under $t_1\mapsto t_1^2$.

If $d\geqslant4-m$, no additive section over $k(t_1,\ldots,t_d)$ is equivariant even under permutations of the variables and the substitutions $t_2\mapsto t_1t_2$ and $t_2\mapsto t_2+1$ fixing the other variables.
\end{theorem}
\begin{proof}
\emph{Low cohomological dimension.}
Put $n=4-m$. Assume $\operatorname{cd}_2 k+d\leqslant n-1$. As in the proof of Corollary~\ref{cor:threshold}, passage to filtered unions gives $\operatorname{cd}_2 F\leqslant\operatorname{cd}_2 k+d<n$. Thus $I^n(F)=0$ and $K_n^{\mathrm M}(F)$ is $2$-divisible. This identifies $D'_m(F)$ with $\mathbf k_n(3)(F)$. If $m=1,2$, the quotient is killed by $2$ by Theorem~\ref{thm:middle}. Taking three times any lift gives the unique additive section.

At $m=0$ in characteristic different from $3$, stabilisation followed by Proposition~\ref{prop:moore-three} retracts the kernel after scaling by a unit modulo $3$, since $c$ stabilises to $\pm2\nu$. In characteristic $3$ the kernel vanishes. Since $k$ is perfect, $\Omega^1_{F}\simeq\Omega^1_{F/k}$. Thus $\Omega_F^4=0$ as $\operatorname{trdeg}_k F\leqslant d\leqslant3$. Apply \cite[Proposition~3.1]{GL}.

\emph{One relation for all three sequences.}
Fix units $u_1,\ldots,u_n$. Write $s$ for a proposed section. Use the lifts $Y,\lambda_1,\lambda_2$ of the preceding proofs. For $B$ as indicated put
\[
 \Delta_j B=\sum_{\varnothing\ne J\subseteq\{1,\ldots,j\}}
          (-1)^{j-|J|}B\Big(\prod_{i\in J}u_i\Big).
\]
In the first row keep $u_4$ fixed. With $x=[u_1]\cdots[u_n]$ we have
\[
\begin{array}{c|c|c|c}
 m & B(v)\in E_m & j & \Delta_j B\in D'_m\\\hline
 0&Y([v][u_4])&3&(2+2h)x\\
 1&\lambda_1([v])&3&(2+2h)x\\
 2&\lambda_2([v])&2&3h x .
\end{array}
\]
Indeed $\Delta_j(v\mapsto[v])=\eta^{j-1}[u_1]\cdots[u_j]$, so the table follows from \eqref{eq:normalhopf} and Theorem~\ref{thm:middle}. Projecting to $Q'_m$ gives $\Delta_j\bar B=0$. Let $e(v)$ be the image of $s(\bar B(v))-B(v)$ under $D'_m\to\kk_n^{\operatorname M}/12$. Both coefficients have rank $6$, so $\Delta_j e=-6\{u_1,\ldots,u_n\}$ modulo $12$.

\emph{Automorphisms alone.}
For $d\geqslant n$ take $u_i=t_i$ and set $L=k(t_4)$ if $m=0$, $L=k$ otherwise. For each variable $t_i$ over $L$ other than $t_1$, the substitutions $t_i\mapsto t_1t_i$ and $t_i\mapsto t_i+1$ fix $e(t_1)$. Its residues on this affine line have finite support. Scaling leaves only zero as a possible point of support, and translation excludes zero. Milnor's split residue sequence \cite[III, Theorem~7.4]{Weibel} remains exact modulo $12$, so we can omit $t_i$. Thus $e(t_1)$ descends to $L(t_1)$ after all such variables are omitted.

Permutations and the substitutions $t_i\mapsto t_at_i$ for $a\ne i$ carry $t_1$ to every nonempty product in $\Delta_j$, hence $e(t_1)$ to its correction. At $t_1=0$ the Milnor residue vanishes for monomials omitting $t_1$ and comes from $L$ otherwise, since the ramification index is one. The next residue at $t_2=0$ kills it. Taking all $n$ residues in the formula for $\Delta_j e$ would give $0=6$ modulo $12$.

\emph{The contribution of the base field.}
Suppose $1\leqslant d<n$ and assume only the stated equivariance on rational fields. Put $r=n-d$. Over each finite extension $L/k$ containing $\iu$ take $t_1,\ldots,t_d$ followed by $a_1,\ldots,a_r\in L^\times$ as entries. For $d\geqslant2$ the preceding argument again reduces the nonconstant corrections to one variable, since scaling by constants is allowed. Their successive residues vanish. Corrections at constants are unramified at $t_1=0$ by the same support argument using scaling by $t_2$ and translation.

For $d=1$ take the residue at $t_1=0$ modulo $12$. A correction at a constant has zero residue by translation invariance if $L$ is infinite. For finite $L$ this residue equals twice itself by the extra substitution. Scaling gives all corrections at $ct_1$ the same residue, with signs summing to $(1-1)^{j-1}=0$. Thus in either case
$6\{a_1,\ldots,a_r\}=0\quad\text{in }K_r^{\operatorname{M}}(L)/12$.
It follows that $K_r^{\operatorname M}(L)/2=0$. Indeed the coefficient argument in Subsection~\ref{sec:detectors} gives $K_r^{\operatorname M}(L)[2]=\sigma K_{r-1}^{\operatorname M}(L)$, contained in $2K_r^{\operatorname M}(L)$ since $-1$ is a square. Thus $6x=12y$ implies $3x-6y\in2K_r^{\operatorname M}(L)$.

It remains to remove $\iu$. The existence of a section on the rational field forces $\sigma^n=0$ modulo $2$ over $k$. Indeed for $m=0,1,2$ respectively the elements $Y(\rho^2)$, $\lambda_1(\rho)$ and $y$ have double $\rho^n$ in the kernel, by \eqref{eq:normalhopf} and Theorem~\ref{thm:middle}. A section lets us replace each by a lift killed by $2$, so $\rho^n$ is a double in the kernel. Reduce to Milnor theory and specialise.

For finite $L/k$ with $\iu\notin L$, norm residue gives $H^i(L(\iu);\mathbb F_2)=0$ for $i\geqslant r$ since $K_r^{\mathrm M}(L(\iu))/2=0$ and symbols generate. Thus \eqref{eq:shapiro} makes cup product with $\sigma$ injective in these degrees. Its $n$-th power is zero, so $H^i(L;\mathbb F_2)=0$ for $i\geqslant r$. It follows that $\operatorname{cd}_2 k<r$, equivalently $\operatorname{cd}_2 k+d\leqslant3-m$. Indeed any finite $2$-primary module admits a filtration with trivial factors of order $2$ after an odd-degree extension, by passage to a Sylow subgroup of the action. Descend by restriction and corestriction and pass to filtered colimits.

\emph{Nonuniqueness at $m=0$.}
Take the perfect closure of the fixed field of a pro-$3$ Sylow subgroup of the absolute Galois group of $\mathbb F_7(t_1,t_2,t_3)$. This base has $2$-cohomological dimension zero. With $\zeta$ a primitive cube root in $\mathbb F_7$, one can add to a section the composite
\[
  \mathbf{GW}_3^2\longrightarrow\mathcal H^{1,2}
     \longrightarrow\mathcal H^{1,2}(\mathbb F_3)
     \xrightarrow{\,/\zeta\,}\mathbf k_1(3)
     \xrightarrow{\{t_1,t_2,t_3\}\cdot-}\mathbf k_4(3),
\]
where the first arrow may be taken after inverting the exponential characteristic by \cite[Theorem~2.33]{RSO2}. For a noncube $a\in\mathbb F_7^\times$, $\zeta\{a\}$ lifts to integral cohomology since $K_2^{\mathrm M}(\mathbb F_7)=0$, and then to $\mathrm{GW}_3^2(\mathbb F_7)[1/7]$ by the same theorem. Clearing the denominator does not alter its mod $3$ image. Successive residues detect $\{t_1,t_2,t_3,a\}$ on the original rational field. Every finite step to the chosen base has degree prime to three, so the class survives. This gives different natural sections for $1\leqslant d\leqslant3$.
\end{proof}

Over a finite field the additional substitution in the rational field test is essential at $m=2$.

\begin{proposition}\label{prop:finite-line}
Let $L=\mathbb F_q$ have odd order and $F=L(t)$. For $m=2$ there is an additive section over $F$ equivariant under $\operatorname{PGL}_2(L)$. No additive section commutes with the three substitutions $t\mapsto t^\ell,f,tf$, where $\ell=3$ \textup{(}or $7$ in characteristic $3$\textup{)} and $f$ is the minimal polynomial of a generator of $\mathbb F_{q^2}^\times$.
\end{proposition}
\begin{proof}
Since $I^3(F)=0$ and $K_2(L)=0$, we have $D'_2(F)=K_2^{\operatorname{M}}(F)/12$ and $y$ splits the constant summand. On $F^\times/F^{\times2}$ the lift $B(a)=\lambda_2([a])$ from the proof of Theorem~\ref{thm:middle} is killed by $2$ and has defect $B(ab)-B(a)-B(b)=6\{a,b\}$. It respects square classes since $6\{a,a\}=0$. We construct an equivariant correction with this polarisation.

For a closed point $P$ of $\PP^1_L$ write $L(P)$ for its residue field and $v_P$ for its valuation. Write residue groups additively. Tame symbols identify $K_2^{\operatorname{M}}(F)/12$ with the kernel of $\sum_P N_{L(P)/L}\colon\bigoplus_P L(P)^\times/12\to L^\times/12$, since the norm sum splits at infinity \cite[III, 6.5.2--6.5.3]{Weibel}. At $P$ write $z_P$ for $6$ times any nonsquare class. This is well defined, killed by $2$ and zero if $|L(P)|\equiv3\bmod4$. Where $z_P\ne0$, use square classes in the completion, with coordinates $(v,u)$ the parity of valuation and the square class of the unit part in $\mathbb F_2$. The polarisation of $vu$ is the mod $2$ tame symbol since $-1$ is a square locally.

At a rational point take $c_P=vu+v+u$, the indicator of a nontrivial square class. At a nonrational point take $c_P=vu$ using $s=(t-\alpha)/(\alpha^q-\alpha)$ at any geometric root $\alpha$ of the monic polynomial $f_P$. Conjugate roots give the same square classes. For $g(t)=(at+b)/(ct+d)$, the parameter at $g(\alpha)$ pulls back to $(c\alpha+d)^{q-1}s$ to first order, a square multiple. Thus $(z_P c_P)_P$ is equivariant with finite support and the desired polarisation. Take zero when $z_P=0$.

Norms send generators to generators, so the norm sum is zero for $q\equiv3\bmod4$. Otherwise each $z_P$ has the same nonzero norm. By reciprocity $S=\sum_P c_P$ is then linear. It kills constants since $q+1$ is even, and all linear polynomials since $S(t)=2+(q-1)/2=0$ modulo $2$. Hence $S=\sum_{\deg P>1}S(f_P)v_P$. The coefficients are invariant since a change of variable preserves $f_P$ up to transport of $P$, constants and linear factors. Replacing $c_P$ by $c_P+S(f_P)v_P$ at the nonrational points kills the sum and preserves equivariance and polarisation. Subtract the resulting correction from $B$.

Suppose a section commutes with the three stated substitutions. The correction at $t$ is fixed by $t\mapsto t^\ell$ since $\ell$ is odd. Above $P=(f)$ every iterate is unramified of odd residue degree. Indeed $q^2$ has odd order modulo $\ell$ and hence modulo $\ell^j$. Adjoining $\mu_{\ell^j}$ and then an $\ell^j$-th root therefore takes only odd extensions. Restriction thus preserves nonzero $2$-torsion by the norm, so a nonzero residue at $P$ would propagate to all $2\ell^j$ geometric roots of $f(t^{\ell^j})$, contradicting finite support. The corrections at $f$ and $tf$ have equal residues there, both pulled back from $0$ with index $1$. Yet $6\{t,f\}$ has residue $z_P\ne0$, a contradiction.
\end{proof}

\medskip\noindent\textbf{Acknowledgements.} I thank Zhejiang Normal University for the research start-up grant that supported this work.

\section*{AI methodology}
I used ChatGPT (OpenAI), in particular GPT-6 Astra Pro in earlier work, to help develop mathematical arguments, test potential counterexamples, search the literature, draft and revise the text, and write code for orbit counts and other finite checks. I take full responsibility for all mathematical claims and proofs.

\end{document}